\documentclass[11pt]{article}
\usepackage[a4paper,vmargin={3.5cm,3.5cm},hmargin={2.5cm,2.5cm}]{geometry}
\usepackage[T1]{fontenc}
\usepackage[utf8]{inputenc}

\usepackage{hyperref,dsfont}
\hypersetup{colorlinks=true}
\usepackage{mathtools}
\usepackage{graphicx}
\usepackage{framed}
\usepackage[normalem]{ulem}
\usepackage{amsmath,amsthm}
\usepackage{physics}
\usepackage{tikz}
\usepackage{mathdots}
\usepackage{yhmath}
\usepackage{cancel}
\usepackage{xcolor}
\usepackage{siunitx}
\usepackage{array}
\usepackage{multirow}
\usepackage{enumitem}   
\DeclareMathOperator*{\argmax}{argmax}

\usepackage{amsthm}
\usepackage{amssymb}
\usepackage{gensymb}
\usepackage{tabularx}
\usepackage{extarrows}
\usepackage{booktabs}
\usetikzlibrary{fadings}
\usetikzlibrary{patterns}
\usetikzlibrary{shadows.blur}
\usetikzlibrary{shapes}
\usepackage{bbm}
\usepackage{ulem}
\usepackage{mathtools}
\usepackage{forest}
\forestset{multiple directions/.style={for graph={#1}, phantom, for relative level=1{no edge, delay={!c.content/.pgfmath=content("!u")}, before computing xy={l=0,s=0}}},
    multiple directions/.default={},
    grow subgraph/.style={for graph={grow=#1}}, 
    grow' subgraph/.style={for graph={grow'=#1}}}
\usepackage{tikz}
\usepackage{capt-of}
\newtheorem{theorem}{Theorem}
\newtheorem{coro}{Corollary}
\newtheorem{prop}{Proposition}[section]
\newtheorem{lemma}[prop]{Lemma}

\newtheorem{claim}[prop]{Claim}
\newtheorem{definition}[prop]{Definition}
\newtheorem*{theorem*}{Theorem}
\newtheoremstyle{example}{}{}{}{}{\bfseries}{\smallskip}{\newline}{}
\newcommand{\eps}{\varepsilon}
\usepackage[maxbibnames=99,backend=biber,sorting=nyt]{biblatex}
\bibliography{References.bib}

\DeclareMathOperator{\perfV}{perf_V}

\begin{document}
\title{Disordered monomer-dimer ground states on bipartite graphs}
\author{Mihyun Kang, Mike Liu}

\theoremstyle{remark}
\newtheorem*{remark}{Remark}

\maketitle
\begin{abstract}
    It is well known that the ground state of disordered monomer-dimer configurations on weighted graphs can be solved in polynomial time. In the physics literature, this led to the conviction that this class of optimisation problems is replica symmetric, which itself finds its explanation in the fact that an underlying belief propagation procedure has a unique solution and can be locally approximated. For many classes of random graphs, a local limit can be constructed, representing the local shape around a specified vertex or edge. When rooted uniformly, this limit must satisfy a well-known generalisation of uniform rooting called unimodularity. In this paper, we first provide a local and almost sure construction of the unique unimodular ground state of the disordered monomer-dimer model on any random unimodular bipartite graph with i.i.d.~vertex weights and i.i.d.~edge weights under the assumption that the edge weights are continuous. We then prove that, under a convexity assumption on the weight distributions, the unimodular constraint can be safely removed. This proof relies on a loopy belief propagation procedure on the limiting object, and extends to $b$-matchings and related flow problems.
\end{abstract}

\paragraph{Keywords:} monomer-dimer model, ground state, convergence, unimodularity, belief propagation.

%\tableofcontents

\section{Introduction}

\subsection{Background} 
The study of solutions of weighted matching problems in random graphs dates back to the seminal paper by Karp and Sipser \cite{Karp} and has been explored in many directions since. In particular, in the dense setting called the \textit{random assignment problem}, a whole program has been started by the seminal work of Aldous \cite{Aldous1992AsymptoticsIT,aldous2000zeta2}. In this regime, the asymptotic behaviour of the random assignment problem for diverse parameters was studied in depth \cite{WastlundReplica,SalezCavitypseudo}. In the sparse regime, there has recently been significant progress since the original work of Gamarnik, Nowick and Swirscsz \cite{gamarnik2003maximum} establishing a criterion for the asymptotic size of the maximum weight matching problem in the case of i.i.d. weights on regular trees and the particular convergence for exponential weight distributions. In particular, a local weak universal limit established for unimodular Bienaymé-Galton-Watson (UBGW) trees was studied under general weight regime \cite{enriquez2024optimalunimodularmatching}, a local weak convergence was also established on torii approximations of $\mathbb{Z}^d$ under condition that the weights support admit Lebesgue measure on some $(-\infty, \beta)$ for $\beta>0$ \cite{KesavGourabCLTZd} \footnote{when putting vertex-weights to zero, the paper considers \textit{minimum} weight matchings, which can be reinterpreted as maximum weight matching through a sign flip}. The strong convergence was also established for an arbitrary countable graph with maximum degree $3$ in the exponential weight distribution \cite{correlationarnab}. In fact, this uniqueness is expected to hold for arbitrary graphs with continuous weights \cite[Question 1.1]{correlationarnab}.

A related generalisation, which can be thought of as assigning weights to the unmatched vertices, is the ground state of disordered monomer-dimer models. While it is known that this model exhibits a correlation decay phenomenon at finite temperatures \cite{ArnabmonomerDimer,AlbericiContucci}, the uniqueness of ground states is still mostly open. A remarkable recent result, where the uniqueness of weak limits on tori converging to $\mathbb{Z}^d$ under some weight distribution assumption has been achieved, is believed to be valid for arbitrary approximations under suitable averaging on correctly chosen amenable, unimodular and transitive graphs \cite{KesavGourabCLTZd}. Another recent progress in the case of locally tree-like graphs was made by the current authors, where strong convergence was established in the case of graphs converging locally to a UBGW tree \cite{UBGWmonomerdimer} under the condition that the edge and vertex weight distribution is lower bounded and not too singular. 

\subsection{Model and results} 
In this paper, we generalise both previous results \cite{KesavGourabCLTZd,UBGWmonomerdimer}. For any finite weighted graph $ (G, w, x) $, a monomer-dimer configuration on $G$  is a collection of vertices, called {\em monomers}, and non-overlapping (i.e., vertex-disjoint) edges, called {\em dimers}. The set of dimers can also be thought of as a matching. We call a ground state of the monomer-dimer model on $(G,w,x)$ to be any monomer-dimer configuration $\mathrm{MD}$  on $G$ maximising 
\begin{equation}\label{eq:mdweight}
   \sum_{v \text{ monomer in } \mathrm{MD}} x(v) + \sum_{e \text{ dimer in } \mathrm{MD}} w(e).  
\end{equation}
Let $(\mathbb{G},o)$ be a countable locally finite unimodular bipartite graph with root at $o$ and draw i.i.d. weights \[ (w(e))_{e \in E(\mathbb{G)}} \,\,\, (\text{resp. } (x(v))_{v \in V(\mathbb{G})})\] on the edges (resp. vertices) according to some integrable non-atomic distribution $\omega$ (resp. $\xi$). 

Let $(G_n,w_n,x_n,o_n)$ be a sequence of finite weighted rooted graphs and $\mathrm{MD}_{\mathrm{opt}}(G_n)$ be a ground state of the monomer-dimer model on $(G_n,w_n,x_n)$. 
In this paper, we establish the uniqueness and universality of 
\begin{enumerate}
    \item the Benjamini-Schramm limit of $(G_n,w_n,x_n,\mathrm{MD}_{\mathrm{opt}}(G_n))$  if $(G_n)$ converges in Benjamini-Schramm sense to $(\mathbb{G})$, and $w_n,x_n$ are chosen i.i.d. according to distribution $\omega,\xi$ on $G_n$;
    \item the strong local limit of $(G_n,w_n,x_n,o_n,\mathrm{MD}_{\mathrm{opt}})$ if $(G_n,w_n,x_n,o_n)$ converges locally strongly to $(\mathbb{G},w,x,o)$, under an additional convexity, lower boundedness, Lebesgue density assumption on the weight distributions $\omega,\xi$ and an inequality on the suprema and minima of $\omega,\xi$.
\end{enumerate}

This limiting object, in both cases, will be established as the only maximiser of the generalisation of the weight in finite graphs \eqref{eq:mdweight} to unimodular configurations:
\begin{equation}\label{def:perf_V}
    \perfV(\mathbb{G},w,x,o,\mathbb{MD}):= \left[ x(o)\mathbbm{1}_{o \text{ is a monomer in } \mathbb{MD}} + \frac{1}{2}\sum_{v \sim o} w(o,v)\mathbbm{1}_{\{o,v\} \text{ is a dimer in } \mathbb{MD}}    \right].
\end{equation}

The method in previous works relied on two mostly disjoint techniques. In \cite{KesavGourabCLTZd}, optimality was defined as the inability to increase the weight through finite modifications. The uniqueness was then established by adapting methods due to Newman and Stein \cite{NewmanStein}, which exploit the translation invariance of tori to obtain the translation invariance of any weak subsequent limit. The proof then heavily relies on ergodic arguments to rule out two different ground states by looking at their symmetric difference. In \cite{UBGWmonomerdimer}, the tree and recursive structure of UBGW trees was leveraged. By defining a belief propagation procedure that reconstructs ground states and showing that this belief propagation procedure has an almost surely unique solution on the tree through an analytical invariant, strong convergence follows by known folklore (see \cite{Aldous2004,Aldous_2005,gamarnik2003maximum}). 

Both methods seem, at first glance, to have major obstacles to adapting to general bipartite unimodular graphs. We lose the translation invariance and amenability of the graph and the lower bound on weights for the first, and we allow short girth for the second.

Nevertheless, it is the second method that we will choose to develop. The validity of loopy belief propagation for flow optimisation problems on bipartite finite graphs has been established in the past \cite{SalezShah,BayatiShah,Bayatibmatching}. Essentially, it has been shown that, despite the presence of short cycles, loopy belief propagation does find the correct solution to maximum weight matching on the condition that there is a unique solution. This gives hope to adapting the proofs of \cite{aldous2000zeta2,enriquez2024optimalunimodularmatching,UBGWmonomerdimer} to a bipartite graph $G$.
In the context of monomer-dimer ground states, the corresponding recursion corresponds to the following recursion on a family of real numbers $(Z(u,v))_{(u,v) \in \overset{\rightarrow}{E}(G)}$ indexed by directed edges:
\begin{equation}\label{eq:Zrecursion}
    Z(u,v)=\max \left( x(v),\ \max_{\substack{u' \sim v \\ u' \neq u}}\left( w(v,u')-Z(v,u')\right)\right).
\end{equation}
The corresponding criterion to reconstruct the ground state is 
\begin{equation}\label{eq:dimercriterion}
    \{u,v\} \in E(G) \quad \text{ is a dimer if and only if } \quad  Z(u,v)+Z(v,u)<w(u,v). 
\end{equation}

We are now ready to announce our first theorem.

\begin{theorem}\label{th:uniquenessMD}
    Let $(\mathbb{G},o)$ be a unimodular locally finite bipartite graph with integrable volume in the sense that the expectation of the size of any finite ball is finite.
    Let $\omega,\xi$ be any integrable law on $\mathbb{R}$, and draw $(w(e))_{e \in E(\mathbb{G})}$ and $(x(v))_{v \in V(\mathbb{G})}$ independently with respective distributions $\omega$ and $\xi$. Further assume that $\omega$ is continuous.
    Then there is only one unimodular optimal monomer-dimer configuration $\mathbb{MD}_{\mathrm{opt}}$ on $(\mathbb{G},w,x,o)$. Furthermore, this configuration $\mathbb{MD}_{\mathrm{opt}}$ can be constructed measurably from $(\mathbb{G},w,x,o)$ with extremal solutions of a belief propagation procedure on the universal cover of $(\mathbb{G},w,x,o)$
\end{theorem}

Once Theorem~\ref{th:uniquenessMD} is deduced, it is classical to deduce the weak convergence of monomer-dimer ground states, which we state below.

\begin{coro}\label{coro:bipartitweakcvg}
    Let $(\mathbb{G}_n)_{n \in \mathbb{N}}$ be a sequence of finite random bipartite graphs, and draw weights $(w_n(e))_{e \in E(\mathbb{G}_n)}$ and $(x_n(v))_{v \in V(\mathbb{G}_n)}$ independently of $\mathbb{G}_n$ for all $n \in \mathbb{N}$.
    Define $\mathbb{MD}_n$ to be the unique optimal monomer-dimer configuration on $\mathbb{G}_n$.
    Let $o_n$ be a uniformly picked vertex of $\mathbb{G}_n$, and further assume that $\deg(o_n)$ is uniformly bounded in $L^1$, that $(\mathbb{G}_n,o_n)$ converges locally weakly to $(\mathbb{G},o)$, and that $(\mathbb{G},o)$ has integrable volume.
    Then the random object
    \[ (\mathbb{G}_n,w_n,x_n,o_n,\mathbb{MD}_n)  \]
    converges in Benjamini-Schramm sense to
    \[ (\mathbb{G},w,x,o,\mathbb{MD}_{\mathrm{opt}}). \]
\end{coro}

The deduction of Corollary~\ref{coro:bipartitweakcvg} from Theorem~\ref{th:uniquenessMD} can be mostly adapted from \cite{Aldous1992AsymptoticsIT,enriquez2024optimalunimodularmatching} --- We will give a detailed outline in Section~\ref{sec:discussion}.
Note that local weak convergence implies convergence of all bounded local statistics. Using uniform integrability after localising the weights, this gives a law of large numbers on the expected weighted matching number, defined as the expectation of
\[ \frac{1}{|V(\mathbb{G}_n)|}  \left(\  \sum_{v \text{ monomer in } \mathbb{MD}_n} x_n(v) + \sum_{e \text{ dimer in }  \mathbb{MD}_n} w_n(e)\right) \]
which is the weighted equivalent of the main finding in \cite{bordenave2012matchings}.

Next, Theorem~\ref{th:uniquenessMD} does not imply uniqueness of solutions to Recursion~\eqref{eq:Zrecursion} on $(\mathbb{G},w,x,o)$.
Our second theorem states that this uniqueness does indeed hold, provided the supports of the weight distributions $\omega,\xi$ are convex and admit some lower bound condition.

\begin{theorem}\label{th:uniquenessZMD}
    Under the same conditions and notations as Theorem~\ref{th:uniquenessMD}, assume further that the weight distributions $\omega,\xi$ satisfy the following: 
     \begin{enumerate}[label=\arabic*.]
     \item The edge weight distribution $\omega$ has a positive Lebesgue density with convex support. The vertex weight distribution $\xi$ either has a positive Lebesgue density with convex support or is deterministically constant. In both cases, assume that $\xi$ is lower bounded.
     \item The extremities of the supports satisfy the inequality 
     $$\inf\left(\mathrm{supp}(\omega)\right) \leq \sup\big( \mathrm{supp}(\xi) \big)+ \min\big( \mathrm{supp}(\xi) \big).$$
     \end{enumerate}
     
    Then there almost surely exists a unique family of message variables $\mathbf{Z}$ satisfying Recursion~\eqref{eq:Zrecursion} on $(\mathbb{G},w,x,o)$.
\end{theorem}
Notice that in the case of maximum weight matchings, where $\xi=\delta_0$, the condition simplifies to the interior of the support of $\omega$ being some interval $(\beta_1,\beta_2)$ with $\beta_1 \leq 0$ and $\beta_2 \in (0,+\infty]$.
From Theorem~\ref{th:uniquenessZMD}, one deduces the strong convergence statement announced earlier.
\begin{coro}\label{coro:bipartitestrongcvg}
    Under the additional assumptions of Theorem~\ref{th:uniquenessZMD}, we can strengthen the weak convergence to the strong convergence. We do no longer assume that $o_n$ is a uniformly picked vertex of $\mathbb{G}_n$. If $(G_n,w_n,x_n,o_n)$ converges locally strongly to $(\mathbb{G},w,x,o)$, then \[(\mathbb{G}_n,w_n,x_n,o,\mathbb{MD}_n)\]
     converges locally strongly to
     \[ (\mathbb{G},w,x,o,\mathbb{MD}_{\mathrm{opt}})  .\]
\end{coro}

Once again, it is known folklore to deduce strong local convergence on sequences of finite graphs converging strongly to $(\mathbb{G},w,x,o)$ (see \cite{UBGWmonomerdimer} for an example). We will give a proof outline of Corollary~\ref{coro:bipartitestrongcvg} in Section~\ref{sec:discussion}.

The further conditions imposed in Theorem~\ref{th:uniquenessZMD} are purely technical and due to the fact that we use a variational argument when continuously modifying weights around a given vertex. We conjecture that they are in fact not required for the conclusion to hold.

\subsection{Previous techniques} 
The idea for {\em finite} graphs in \cite{BayatiShah} is that, under the assumption that there is a unique maximum weight matching, one can choose that iterating Recursion~\eqref{eq:Zrecursion} leads to a unique fixed point regardless of the initial condition. While instructive, this fails to adapt to {\em infinite} graphs since the hypothesis required is precisely what we want to prove to begin with. In infinite graphs, the reverse route is usually taken, where uniqueness of such variables is established first, then uniqueness of the underlying optimum matching is deduced right after (see, e.g. \cite{correlationarnab,UBGWmonomerdimer}).

A classical pathway to establish uniqueness of message variables is to show that a form of contraction occurs (see for instance \cite{SalezShah,correlationarnab,UBGWmonomerdimer}), while this has been highly fruitful in the finite temperature regime, it is already known that the corresponding recursion in the unweighted maximum matching exhibits long-range dependencies \cite{bordenave2012matchings}. Even though it is possible that such a proof can be found in general, such contraction has mostly only been possible under some restrictive parameter that allows one to simplify the recursion (for instance, \cite{correlationarnab,gamarnik2003maximum} with \emph{exponential} edge weights on graphs with maximum degree $3$ or regular graphs). Instead of specifying the weight distribution, another restriction that adds some integrability to the model is to consider self-similar networks, so that the recursive equation transforms into a recursive distributional equation. This has been carried out successfully \cite{aldous2000zeta2, WastlundReplica, SalezCavitypseudo, enriquez2024optimalunimodularmatching,UBGWmonomerdimer} in the dense regime on Poisson-weighted infinite trees (PWIT), and mostly limited to Bienaymé-Galton-Watson trees or regular trees in the sparse regime.

The overall structure of our proofs is based on Aldous' work \cite{aldous2000zeta2}, subsequently adapted in UBGW trees \cite{enriquez2024optimalunimodularmatching}. Let us first explain it in the case of a self-similar tree, which can be articulated around three major steps.
\begin{enumerate}[label=(s\arabic*)]
    \item Write down the recursive distributional equation corresponding to Recursion~\eqref{eq:Zrecursion}. This recursive distributional equation is of the form
    \[ Z\ \overset{\mathcal{L}}{=}\ \min_{i \geq 0}(W_i-Z_i)  \] 
    for minimum weight perfect matchings on PWIT and 
    \[Z\ \overset{\mathcal{L}}{=}\ \max\left(0,\ \max_{ 1 \leq i \leq N}(W_i-Z_i)\right) \] 
    for maximum weight partial matchings on UBGW trees. In both cases, $(Z,Z_i)$ are i.i.d. with the unknown law $\zeta$ that we are looking for, and the rest of the variables have some correlation structure inherited from the tree. The important part is that the $Z_i$ are independent on the right side, so this equation simply rewrites in terms of the law $\zeta$ alone. Compactness-based fixed point theorems then guarantee at least one solution, which can then be used to construct a unimodular family of variables on the tree using the Kolmogorov Extension Theorem.
    \item Use unimodular techniques to establish that the corresponding monomer-dimer configuration must be optimal (in the sense of average around the root like $\perfV$ defined in \eqref{def:perf_V}) and show that any other optimal unimodular configuration must satisfy some rigidity condition.
    \item From the rigidity condition deduced at the previous step, use unimodularity to show that any other optimal matching different from the previously constructed one must create a \lq\lq bad event\rq\rq\  with positive probability. Exploit the spatial Markov property and conditional independence on the trees to perform a local surgery to show that this bad event cannot occur, leading to a contradiction. This shows that the constructed matching is in fact the unique optimum, in the sense that any other optimum must agree almost surely with the one constructed by message variables.
\end{enumerate}

\subsection{Proof outline and novelties} 
We now explain the outline of our proofs, highlighting the difficulties and adaptations made at each step in comparison to the above steps (s1)--(s3). Let $(\mathbb{G},w,x,o)$ be as in Theorem~\ref{th:uniquenessMD} and let  $(\mathbb{T}_{\mathbb{G}},w_{\mathbb{T}},x_{\mathbb{T}},o)$  be its universal cover (to be introduced in Definition~\ref{def:universalcover}, which is weighted analogue of a path tree).
\begin{itemize}
    \item [(S1)] The adaptation of this step splits into two essential ingredients. The first is the construction of the messages themselves, and the second is to do so while preserving unimodularity.
    \item [(1a)] There is simply no recursive distributional equation, as we do not assume any structure on $\mathbb{G}$. If compactness theorems can give rise to (possibly non-measurable) solutions, without knowing their construction, obtaining unimodularity seems to be hardly possible. Instead, we will use the fact that the messages are decreasing with respect to their neighbouring messages to construct two families of measurable extremal variables on the weighted universal cover $(\mathbb{T}_{\mathbb{G}},w_{\mathbb{T}},x_{\mathbb{T}},o)$ of $(\mathbb{G},w,x,o)$, denoted by $\mathbf{Z}_{+}[o]$ and $\mathbf{Z}_-[o]$. Our consideration of extremal messages on trees is not new (see, for instance, \cite{UBGWmonomerdimer}). The first essential observation is that the {\em bipartiteness} of $\mathbb{G}$ renders extremal messages invariant under the covering map from $\mathbb{T}_{\mathbb{G}}$ to $\mathbb{G}$. This allows the extremal messages to be lifted back from $\mathbb{T}_{\mathbb{G}}$ to $\mathbb{G}$ without having to deal with multivalued messages in Recursion~\eqref{eq:Zrecursion}.
    However, without knowing that $\mathbf{Z}_+[o]=\mathbf{Z}_-[o]$, neither $\mathbf{Z}_+[o]$ nor $\mathbf{Z}_-[o]$ give rise to unimodular messages on $(\mathbb{G},w,x,o)$.
    \item [(1b)] To proceed with step (S2), we would like to \lq\lq unimodularise\rq\rq\ $\mathbf{Z}_+[o]$ and $\mathbf{Z}_-[o]$. The key is that, without assuming $\mathbf{Z}_+[o]=\mathbf{Z}_-[o]$, the {\em bipartiteness} of $\mathbb{G}$ forces $\mathbf{Z}_+[o]$ and $\mathbf{Z}_-[o]$ to alternate when sending $o$ through a random walk on $\mathbb{G}$. By drawing $S$ uniformly in $\{-,+\}$ and independently from $(\mathbb{G},w,x,o)$, this allows us to prove that 
    $(\mathbb{G},w,x,o,\mathbf{Z}_S[o])$ is unimodular.
    \item [(S2)] Surprisingly, once we managed to construct a unimodular family of messages, this step is fairly straightforward and proceeds similarly to  (s2) for the tree case.
    \item [(S3)] Since we are not in a tree anymore, talking about conditional independence through the branches of $\mathbb{G}$ or $\mathbb{T}_{\mathbb{G}}$ no longer makes any sense. Local surgeries are also very difficult to perform due to all the \lq\lq backpropagation\rq\rq\ issues when modifying weights and messages in the graph, which did not arise in a tree. Nevertheless, we can still construct a \lq\lq bad event\rq\rq, and we will avoid having to do a very precise surgery by using the extremality of $\mathbf{Z}_+[o]$ and $\mathbf{Z}_-[o]$ among any family of variables satisfying Recursion~\eqref{eq:Zrecursion}. As a conclusion, we obtain that the monomer-dimer configuration corresponding to $\mathbf{Z}_S[o]$ is the unique maximiser. Since $S\in \{-,+\}$ is drawn independently from everything else, this implies that $\mathbf{Z}_+[o]$ and $\mathbf{Z}_-[o]$ almost surely give rise to the same monomer-dimer configuration.
    \item [(S4)] The original method does not allow us to show that the messages are unique. As a matter of fact, in the case of the random assignment problem, this uniqueness was left as an open question in the original paper \cite{aldous2000zeta2} of Aldous and was only proven to be true later by Bandyopadhyay \cite{logisticendogeny}. Here, we will deduce the uniqueness of messages by showing that the partial derivative of a message $Z_+$ or $Z_-$ around any vertex $v$ with respect to finite weight changes around $v$ is measurable with respect to the monomer-dimer configurations, which are known to be equal from the previous step. The support condition then guarantees that we can continuously modify the weights to a state where we are guaranteed to have $Z_+=Z_-$ around $v$. 
\end{itemize}

\paragraph{Paper organisation.} 
In the rest of the paper, we will begin with some notations and definitions. We will carry out the step (S1) in Section~\ref{sec:messagepassing}. Section~\ref{sec:finitecorrespondence}, which can be skipped for experienced readers, undertakes the step (S2) in the case of finite bipartite graphs and serves as a warm-up to the general case. Finally, we execute the steps (S2), (S3) and (S4) in full generality in Section~\ref{sec:infinitecorrespondence}.

\section{Preliminaries}
\subsection{Rooted graphs and local convergence}
Following \cite{enriquez2024optimalunimodularmatching}, we will work on weighted rooted graphs defined as follows.
\begin{definition}[Weighted rooted graphs]
     Let $G=(V,E)$ be a (locally finite) countable graph. Pick $o \in V$ (as root), let $w$ be a function from $E$ to $\mathbb{R}$ and $x$ a function from $V$ to $\mathbb{R}$.
     We call the pair $(G,o)$ a {\em rooted graph}, the triplet $(G,w,x)$ a {\em weighted graph}, and the quadruplet $(G,w,x,o)$ a {\em weighted rooted graph}. 
     \end{definition}
     
  \begin{definition}[$H$-neighbourhood and $H$-Balls]   
  Let $(G,o)$ be a rooted graph.  Let $ d_{gr}$ denote the graph distance between vertices of $G$. For $H\in \mathbb N$, denote by $B_H(G,o)$ the subgraph induced on the vertex set $\{v\in V: d_{gr}(v,o)\leq H\}$ and call it the $H$-neighbourhood of the root $o$ or the $H$-ball around $o$.
\end{definition}
Given a graph $G=(V,E)$, we denote by $\overset{\rightarrow }{E}=\{(u,v),(v,u): \{u,v\}\in E\}$ the set of oriented edges of $G$. It will be useful to add graph decorations, namely functions that map  $\overset{\rightarrow }{E}$ to $\mathbb{R}$. Given $\ell \in \mathbb{N}$ let $[\ell]=\{1,\ldots,\ell\}$. Throughout this section, fix $I\in \mathbb{N}$. 

\begin{definition}[Decorated weighted rooted graph] \label{def:decograph}
    Let $(G,w,x,o)$ be a weighted rooted graph. Fix $(f_i)_{i \in[I]}$, a sequence of some functions from $\overset{\rightarrow}{E}$ to $\mathbb{R}$. We say that
    $\left(G,w,x,o,(f_i)_{i \in[I]}\right)$ is a \emph{decorated weighted rooted graph}.  If $f_i$ is symmetrical, i.e., $f_i(u,v)=f_i(v,u)$,  then we will identify it with a map from $E$ to $\mathbb{R}$.
\end{definition}

Since we are not interested in the labels of the vertices, we will work up to graph isomorphism.
We will say that $\left(G,w,o,(f_i)_{i \in[I]}\right) \simeq \left(G',w',o',(f_i')_{i \in[I]}\right)$ if there exists some one-to-one function $g$ called a graph isomorphism from $V$ to $V'$ such that if $g(o)=o'$ and $w'(g(u),g(v))=w(u,v)$ and $f'_i(g(u),g(v))=f_i(u,v)$ for all $\{u,v\} \in E$ and for all $ i \in[I]$.

\begin{definition}
Let $\mathcal{G}^{\star}$ be the space of locally finite decorated weighted rooted graphs up to isomorphism.
We will write $\mathcal{L}(\mathcal{G}^{\star})$ for the space of laws on this space.
\end{definition}
When we do not need to keep track of the weights, root, or some decorations of the graphs, we will denote elements of 
$\mathcal{G}^{\star}$ indifferently by $G$, $(G,o)$, $(G,w,o)$, $\left(G,w,o,(f_i)_{i \in[I]}\right)$, ..., keeping only the quantities we are currently interested in.
\bigskip

The topology of local convergence on $\mathcal{G}^{\star}$ was first introduced by Benjamini-Schramm~\cite{BenjaminiSchramm1} and independently by Aldous-Steele \cite{Aldous2004}.  For any $H\in \mathbb{N}$ and any decorated weighted rooted graph $\left(G,w,x,o,(f_i)_{i \in [I]}\right)$ with $G=(V,E)$, the $H$-neighbourhood $B_H\left(\left(G,w,x,o,(f_i)_{i \in[I]}\right), o\right)$ of the root $o$ is the decorated weighted rooted graph $\left(G_H,w_H,x_H,o,(f_{i,H})_{i \in[I]}\right)$ with $G_H :=(V_H,E_H)$ with vertex and edge sets
\begin{align*}
V_H &=\{v \in V: d_{gr}(o,v)\leq H\}\\
E_H &=\{ \{u,v\} \in E: (u,v)\in V_H^2 \} \setminus \{ \{u,v\} \in E : d_{gr}(o,u)=d_{gr}(o,v)=H\},
\end{align*} 
where
$w_H$ are the weights of edges in $E_H$, $x_H$ are the weights of the vertices in $V_H$, and for each $i \in[I]$, the decoration $f_{i,H}$ is the decoration $f_{i}$ restricted to $\overset{\rightarrow}{E}_H$. (Note that the edges on the boundary of the $H$-ball  are not contained in $E_H$ to avoid (possible) odd cycles in general not-necessarily bipartite graphs.) 

It will also be useful to introduce balls centred around a directed edge. Since such an edge defines a \lq\lq forward\rq\rq\ and \lq\lq backward\rq\rq\ direction, we will be more precise when using the two-sided ball notation $B_{H,H'}(G,w,x,\overset{\rightarrow}{o})$: If $\overset{\rightarrow}{o}=(o_-,o_+)$, this ball will be formed by the weighted subgraph at distance $H$ on the left side of $o_-$ and at distance $H'$ on the right side of $o_+$. To be precise, its vertex set $V_{H,H'}$ can be defined as
\begin{align*} V_{H,H'}=&\left\{ v \in V:\ \exists \text{ path } v_0,v_1, \dots ,v_l \text{ with } v_0=o_-, v_1 \neq o_+, v_l=v, l \leq H \right\} \\
& \cup \ \left\{ v\in V:\  \exists \text{ path } v_0,v_1, \dots, v_{l'} \text{ with }  v_0=o_+, v_1 \neq o_-, v_{l'}=v, l' \leq H' \right\}.
\end{align*}

Let $\left(G,w,x,o,(f_{i})_{i \in[I]} \right)$ and $\left(G',w',x',o',(f_i')_{i \in[I]}\right)$ be two decorated weighted rooted graphs. For any $H \geq 0$, define the supremum norm of the weights and decorations at depth $H$, denoted by $\Delta_{\infty,H}$, to be the smallest value $\Delta$ such that there is an isomorphism $g$ between $B_H\left(G,w,x,o,(f_i)_{i \in [I]}\right)$ and $B_H\left(G',w',x',o',(f_i')_{i \in [I]}\right)$ such that  $\| w'_{H}\circ g - w_{H} \|_{\infty,H} \leq  \Delta$, $\| x_{H}' \circ g - x_{H}\|_{\infty}<\Delta$ and $\| f'_{i,H} \circ g - f_{i,H} \|_{\infty} \leq \Delta$ for all $i \in [I]$ and set $\Delta_{\infty,H}=+\infty$ otherwise. Formally, letting $\mathrm{Iso}_H$ be the set of graph isomorphisms between the two $H$-balls, define
\[ \Delta_{H,\infty} = \sup_{g \in \mathrm{Iso}_H } \left( \max\left( \|w_H'\circ g-w_H  \|_\infty,\ \|x_H' \circ g - x_H\|_\infty,\ {\max_{i \in [I]}\|(f_{i,H}' \circ g )-(f_{i,H}) \|_{\infty}} \right) \right)   .\]
In addition, set $H^{\star}$ to be the smallest integer $H$ such that $\mathrm{Iso}_{H}$ is non-empty.
We can then define a local distance as
\begin{equation} \label{eq:dloc}
   d_{\mathrm{loc}} \left( \left(G,w,x,o,(f_{i})_{i \in[I]}\right),\  \left(G',w',x',o',(f_i')_{i \in[I]} \right)\right) := \min\left(1,\ \frac{1}{1+H^{\star}} +  \inf_{H \geq 0} \Delta_{\infty,H}\right).
\end{equation}
The function $ d_{\mathrm{loc}}$ is a distance on $\mathcal G^\star$ and the space $(\mathcal{G}^{\star},d_\mathrm
{loc})$ is a Polish space. The topology induced by  $ d_{\mathrm{loc}}$ is called the {\em local topology} on $\mathcal{G}^{\star}$. Weak convergence on $\mathcal{L}(\mathcal{G}^{\star})$ for the local topology is called {\em local weak convergence}.
Similar definitions can be given for the edge-rooted versions.

\subsection{Unimodularity}

We now introduce the notion of unimodularity for (possibly decorated) random graphs. In the following, all graphs can be weighted and decorated, but we absorb the weights and decorations in the notation.
To this end, we define the space $\mathcal{G}^{\star\star}$ of doubly rooted graphs up to isomorphism similarly as before, but with two distinguished roots.
 We refer to Aldous-Lyons \cite{aldous2018processes} for a comprehensive exposition on the topic.

\begin{definition}[Unimodularity]\label{def:unimodular}
We say that a probability measure $\mu$ on decorated rooted graphs is unimodular if the following holds for every measurable $f : \mathcal{G}^{\star\star} \mapsto \mathbb{R}_+$:
     
    \[
    \int_{\mathcal G^{\star}} \left( \sum_{v \in V(G)} f(G,o,v)  \right) \, 
    \mathrm{d} \mu (G,o)
     = \int_{\mathcal G^{\star}} \left( \sum_{v \in V(G)} f(G,v,o)  \right) \, 
    \mathrm{d} \mu (G,o)   .\]
    The subspace of unimodular laws on rooted graphs will be denoted by $\mathcal{L}_U(\mathcal{G}^{\star})$.
\end{definition}
Note that Definition \ref{def:unimodular} can be written alternatively as 
\[ \mathbb{E}_{(\mathbb{G},\mathbf{o}) \sim \mu  } \left[\sum_{v \in V(G)} f(\mathbb{G},\mathbf{o},v)\right]=\mathbb{E}_{(\mathbb{G},\mathbf{o}) \sim \mu }\left[\sum_{v \in V(G)} f(\mathbb{G},v,\mathbf{o})\right].    \]

To simplify notation, we will say that a random rooted graph (as a random variable) is unimodular when its corresponding law is. 

\begin{remark}
    Fix a finite deterministic graph $G$, and let $\mathbf o$ be a random vertex. It is straightforward to check that $(G,\mathbf o)$ is unimodular iff $\mathbf o$ is a uniform vertex. Hence, unimodular graphs can be viewed as generalisations of uniformly rooted graphs, which is one of the fundamental findings of \cite{BenjaminiSchramm1}. 
\end{remark}

Next, we formally state an essential property of unimodular graphs. Since the root represents a typical vertex, any event that is almost sure at the root is almost sure everywhere.

\begin{prop}
    Let $f$ be a map from $\mathcal{G}^{\star}$ to $\{0,1\}$ and $(\mathbb{G},o) \in \mathcal{L}_{U}(\mathcal{G}^{\star})$ be a unimodular decorated graph.
    Assume that $f(\mathbb{G},o)=0$ almost surely, then $f(\mathbb{G},v)=0$ almost surely for all $v\in V(\mathbb{G})$.
\end{prop}
This can be shown by considering the transport function $\tilde{f}(G,a,b)=f(G,a)$ and applying mass transport.

\subsection{Monomer-dimer configurations, optimality, and unimodularity}
We start with the definition of a monomer-dimer configuration on a graph.
\begin{definition}
 For any graph $G=(V,E)$, a monomer-dimer configuration on $G$ is the collection $\mathrm{MD}$  of vertices and edges, called {\em monomers} and {\em dimers}, respectively,  covering every vertex of $G$ such that for every monomer $v \in \mathrm{MD}$ and every dimer $\{u,v\} \in \mathrm{MD}$,  {there are no other} monomers or dimers in $\mathrm{MD}$ containing $v$ or $u$.
 Equivalently, the dimer set in $\mathrm{MD}$ can be identified as a matching, that is, a collection $\mathrm{M}$ of edges such that $\{u,v\} \in \mathrm{M}$ implies that there are no other edges in $\mathrm{M}$ with $u$ or $v$ as an endpoint; and the monomer set in $\mathrm{MD}$ is equal to $V\setminus V(M)$. We call the edges in $M$ and the vertices in $V(M)$ {\em matched}, but the edges in $E\setminus M$ and the vertices in $V\setminus V(M)$ {\em unmatched}. We call $(G,\mathrm{MD})$ a {\em matched graph}.
\end{definition}
As such, we will use matching and monomer-dimer configuration interchangeably.

We can extend the notion of unimodularity for random graphs to random matched graphs by transforming a matching into a canonical decoration. If $\mathrm{MD}$ is a monomer-dimer configuration on $G$, then we can define the associated (symmetric) decoration $\mathbbm{1}_{\mathrm{MD}}:E\to\{0,1\}$ such that  $\mathbbm{1}_{\mathrm{MD}}(u,v)=1$ if and only if $\{u,v\} \in \mathrm{MD}$.
\begin{definition}
Let $(\mathbb{G},\mathbf{o},\mathbb {MD})$ be a random rooted matched graph. 
    We say that $(\mathbb{G},\mathbf{o},\mathbb{MD})$ is unimodular iff $(\mathbb{G},\mathbf{o},\mathbbm{1}_{\mathbb{MD}})$ is unimodular.
\end{definition}

When $G$ is infinite, the corresponding quantity to \eqref{eq:mdweight} is ill-defined. However, in the case of a unimodular random weighted rooted graph, since the root vertex represents a typical vertex, we can define the corresponding quantity through its expected contribution to the total weight. This leads to the following definition:
\begin{definition}\label{def:performance}
    Let $(\mathbb{G}, w,x, \mathbf{o}, \mathbb{MD})$ be a {\em unimodular} random weighted rooted matched graph. We define the performance of $(\mathbb{G}, w,x, \mathbf{o}, \mathbb{MD})$ as:
    \begin{align*}
    \perfV(\mathbb{G}, w,x, \mathbf{o}, \mathbb{MD}) &:=\mathbb{E}\left[  x(\mathbf{o})\mathbbm{1}_{\mathbf{o} \text{ is unmatched}} +  \frac{1}{2} \sum_{v \sim o}w(\mathbf{o},v)\mathbbm{1}_{(\mathbf{o},v) \in \mathbb{MD}} \right].
    \end{align*}
\end{definition}
Naturally, when $\mathbb{G}$ is a deterministic finite graph and $\mathbf{o}$ is chosen uniformly at random, then this performance is simply the total weight  (as in \eqref{eq:mdweight}) divided by the number of vertices in $\mathbb{G}$.

\section{Message passing and universal cover}\label{sec:messagepassing}
In this section, we carry out the step (S1).  Our primary goal is to define what our message-passing procedure is. We will also investigate some basic properties that will be useful in Sections~\ref{sec:finitecorrespondence} and~\ref{sec:infinitecorrespondence}.

\subsection{Universal cover}
Since belief propagation procedures are exact on trees, it is not immediate to apply them to graphs containing cycles.
A typical approach is to initialise messages at some arbitrary value, and then to define an iterative process $\mathbf{Z}_t$ in the hope that it converges to some family that satisfies Recursion~\eqref{eq:Zrecursion} as $t \rightarrow +\infty$. 

In this paper, we provide a different approach. We instead aim to study the corresponding problem on the weighted {\em universal cover} of a weighted graph that we define below, also known as the {\em path tree} in the unweighted context.
\begin{definition}[Universal cover]\label{def:universalcover}
    Let $(G,w,x)$ be a weighted graph. Fix $o \in V(G)$. 
    
    We define the weighted {\em universal cover} $(T_G,w_T,x_T,o)$ of $(G,w,x,o)$ as a tree, whose vertex set $V(T_G)$ is the set of all non-backtracking paths of $G$ originating from $o$, and whose edge set $E(T_G)$ is the set of a pair of two paths of the form $\{(o,v_1,\dots,v_k), (o,v_1,\dots, v_k,v_{k+1}) \}$. Furthermore, if $v \in V(T_G)$ is the path $(o,v_1, \dots, v_{l-1} ,v_l)$ in $G$, then we set the weight $x_T(v):=x(v_l)$ and if $v'\sim v$ is of the form $v'=(o,v_1,\dots, v_{l-1})$, then we set the weight $w_T(\{v',v\}):=w(v_{l-1},v_l)$.

    For $v \in V(T_G)$  representing a path $(o,v_1, \dots ,v_l)$ in $G$,  we will write $\mathrm{rep}(v):=v_l$ to be the endpoint of the path in $G$. Inversely, if $u \in V(G)$, we will write $\mathrm{class}(u)$ to be the set of vertices in $T_G$ whose endpoints are $u$.  
    We similarly extend $\mathrm{rep}(e)$ and $\mathrm{class}(e)$ to edges $e\in E(G)$.
\end{definition}

\begin{remark}
    Typically, message passing is defined on the \textit{Godsil} path tree \cite{Godsil}, which is formed by the set of self-avoiding paths starting from the root. This choice is natural as it transforms a finite graph into a finite tree, whereas the universal cover transforms a finite graph with cycles into an infinite tree. However, for our purpose, Godsil path trees are inconvenient as the local geometry changes depending on where the root is set. Even in finite graphs, this procedure thus yields multi-valued messages depending on the choice of the root.
\end{remark}

\begin{figure}[t!]
    \centering
    \includegraphics[width=0.13\linewidth]{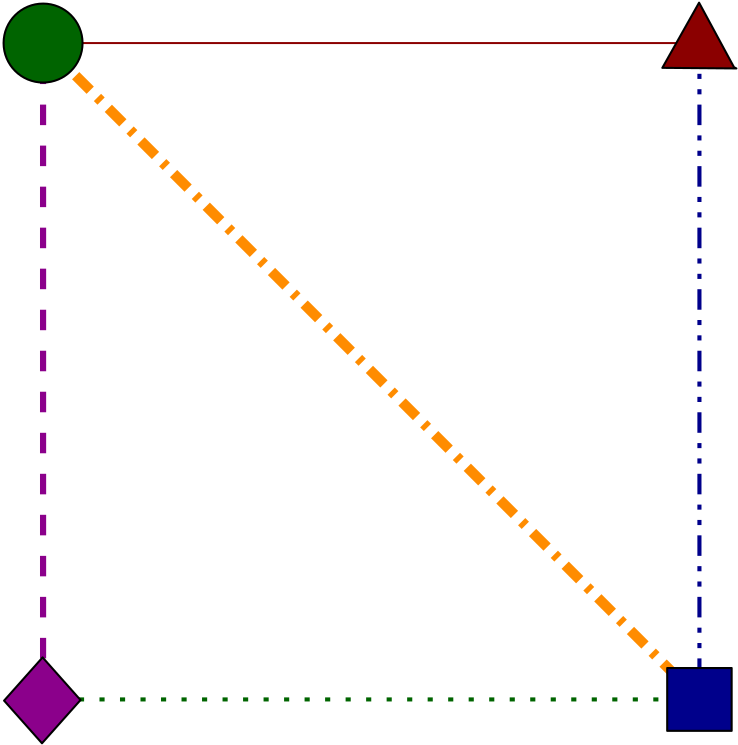}
    \caption{Example of a graph with corresponding colour and symbols for vertices and edges.}
    \label{fig:GraphExample}
    \includegraphics[width=0.33\linewidth]{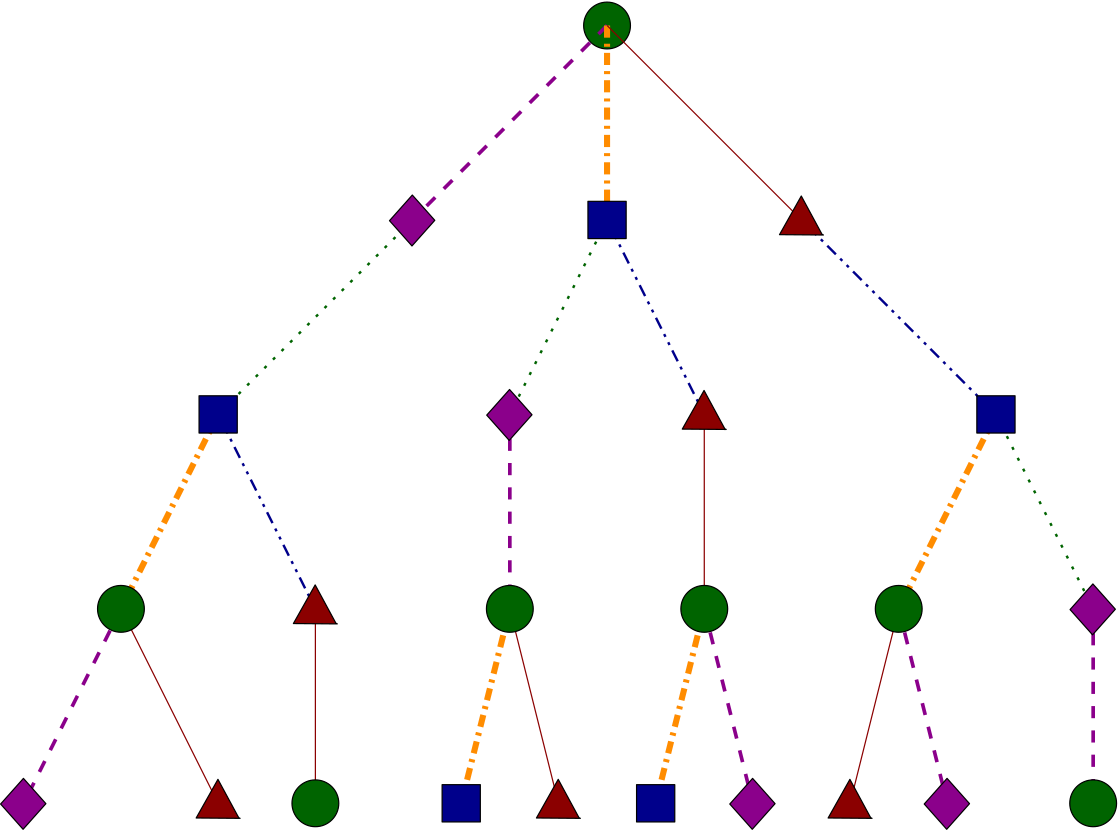}
    \caption{ $4-$Neighbourhood of the root of the corresponding weighted universal cover with the green circle chosen as the root, with matching symbols and colours for the class of each vertex and edge in the original graph. Note that the universal cover is finite if and only if the original graph is a finite tree.}
    \label{fig:CoverExample}
\end{figure}

Similar definitions can be given when rooting on a directed edge; refer to Figures~\ref{fig:GraphExample}--\ref{fig:CoverExample} for an illustration of this definition.

\subsection{Ferromagnetic construction of unimodular messages on the universal cover}

We give a quick heuristic behind the message passing rationale and expression. The presentation is drawn from \cite{UBGWmonomerdimer}.

Let $(T,w,x)$ be a finite weighted tree, and assume that there is a unique optimal monomer-dimer configuration on $(T,w,x)$.
Let us consider an edge $e=\{u,v\}\in E(T)$. The principle is to look at the difference between the unique optimal monomer-dimer configuration on $(T,w,x)$ and the optimal monomer-dimer configuration under the constraint that $e$ is a {\em dimer}. Let us write $\mathrm{OPT}(T')$ for the weight of the optimal monomer-dimer configuration on a subtree $T'\subset T$ with weights inherited from $T$.

Let us write $T_{(v,u)}$ and $T_{(u,v)}$ to be the two connected components of $T\setminus {e}$ containing $u$ and $v$, respectively. The key is that the total weight of the optimal configuration \textbf{forcing} $e$ to be a dimer can be written as
\[ w(e)+ \mathrm{OPT}( T_{(v,u)}\setminus \{u\})+\mathrm{OPT}(T_{(u,v)} \setminus \{v\}) .\]

\noindent
The total weight of the optimal configuration of $T\setminus e$ can simply be written as:
\[ \mathrm{OPT}(T_{(v,u)}) + \mathrm{OPT}(T_{(u,v)}).\]
From this, we deduce that $e$ is a dimer in the optimal configuration $\mathrm{MD}_{\mathrm{opt}}(T,w,x)$ if and only if the first quantity is bigger than the second one, in other words,
\[ w(e)+ \mathrm{OPT}( T_{(v,u)}\setminus \{u\})+\mathrm{OPT}(T_{(u,v)} \setminus \{v\}) > \mathrm{OPT}(T_{(v,u)}) + \mathrm{OPT}(T_{(u,v)})\]
which can be rearranged into contributions of the left and right parts:
\begin{align}\label{dimer-criterion1}
w(e)>  \bigg(\mathrm{OPT}(T_{(v,u)})- \mathrm{OPT}( T_{(v,u)}\setminus \{u\})\bigg)+\bigg(\mathrm{OPT}(T_{(u,v)})-\mathrm{OPT}(T_{(u,v)} \setminus \{v\})\bigg). 
\end{align}

\begin{figure}
    \centering
    \includegraphics[width=0.45\linewidth]{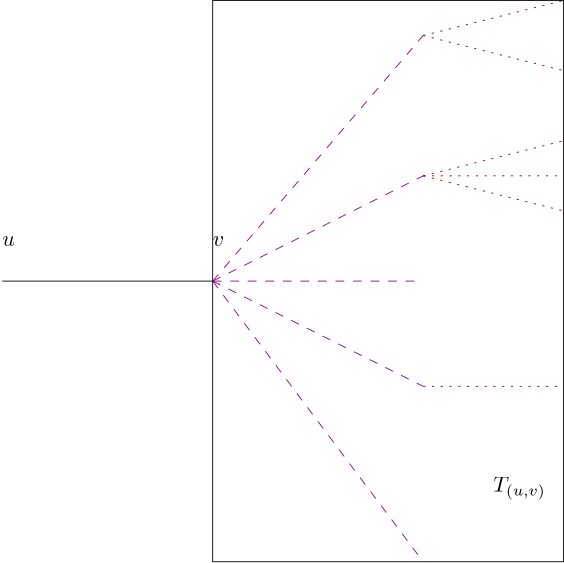}
    \caption{The message $Z(u,v)$ is defined as the difference between the weight of the optimal configuration in the tree in the box and that of the dotted tree, which is equivalent to the gain of attaching $v$ to the dotted forest through the dashed edges.}
    \label{fig:Zdef}
\end{figure}

We thus set the messages on the directed edges $(v,u)$ and $(u,v)$ as follows (refer to Figure~\ref{fig:Zdef} for an illustration):
\begin{align}
     Z(v,u)&= \bigg(\mathrm{OPT}(T_{(v,u)})- \mathrm{OPT}( T_{(v,u)}\setminus \{u\})\bigg),\label{dimer-criterion2}\\
    Z(u,v)&=\bigg(\mathrm{OPT}(T_{(u,v)})-\mathrm{OPT}(T_{(u,v)} \setminus \{v\})\bigg).\label{dimer-criterion3}
\end{align}

From \eqref{dimer-criterion1}--\eqref{dimer-criterion3} we indeed rediscover Criterion~\eqref{eq:dimercriterion}:
\begin{equation*}
w(u,v)>Z(u,v)+Z(v,u).
\end{equation*}

\begin{figure}
    \centering
    \includegraphics[width=0.7\linewidth]{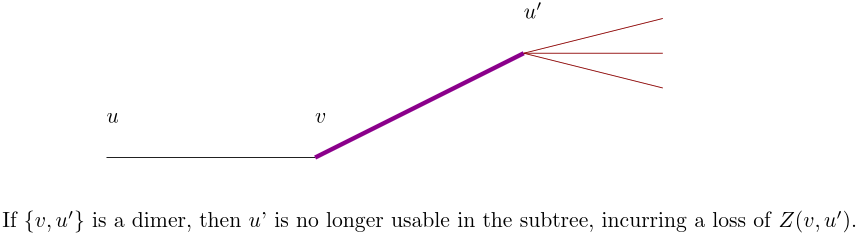}
    \caption{Deduction of the recursion satisfied by the messages.}
    \label{fig:Zrecursion}
\end{figure}

The message $Z(u,v)$ is exactly the gain of attaching $v$ to the forest $T_{(u,v)} \setminus \{v\}$, which allows us to compute its values recursively on the tree (refer to Figure~\ref{fig:Zrecursion} for an illustration of this derivation).

First, if $v$ is a monomer in $\mathrm{MD}_{\mathrm{opt}}(T_{(u,v)},w,x)$, then the gain is exactly $x(v)$.

Next, assuming that $\{v,u'\}$ is a dimer in the optimal configuration $\mathrm{MD}_{\mathrm{opt}}(T_{(u,v)},w,x)$ for some $u' \sim v$, $u'\neq u$, we gain from the dimer the weight $w(v,u')$, but we have lost the ability to use $u'$ in the subtree $T_{(v,u')}$ instead. The optimal configuration has thus gained $w(v,u')$ and lost $Z(v,u')$ from attaching $\{v\}$, so the total gain is $w(v,u')-Z(v,u')$. 

Finally, the optimal configuration has to optimise among all the possibilities above. Using the convention that the maximum of an empty list is $-\infty$, we thus recover Recursion~\eqref{eq:Zrecursion}
\begin{equation*}
     Z(u,v)=\max\left(x(v),\max_{\substack{u' \sim v \\ u' \neq u}}\Big(w(v,u')-Z(v,u')\Big)\right) .  
\end{equation*}

These messages can thus be computed recursively starting from leaves, where they evaluate to the weight of the leaf vertex, and they construct the optimal monomer-dimer configuration in at most $2|E(T)|$ iterations through Criterion~\eqref{eq:dimercriterion}.
\subsubsection{Extremal messages}

We will use (bold) $\mathbf{Z}$ to indicate the family of messages but (regular) $Z$ when talking about a specific message.

Let $(T,w,x,o)$ be some (deterministic and possibly infinite) weighted rooted tree. We will define a canonical way to define two \lq\lq extremal\rq\rq\ families of messages on $(T,w,x,o)$. 
\begin{definition}
For $H\in \mathbb{N}$, let $T_H:=B_H(T,o)$  and define $\mathbf{Z}_{+\infty}^{H}[T,o]$ to be the family of messages defined on $T_H$ as follows:
\begin{itemize}
    \item Set $Z_{+\infty}^H(u,v)=+\infty$ if $d(u,o)=H-1$ and $d(v,o)=H$.
    \item Recursively compute  $Z_{+\infty}^H(u,v)$ using Recursion~\eqref{eq:Zrecursion} for $d(u,o)=H-2$ and $d(v,o)=H-1$, and so on.
    \item Once the messages defined for every directed edge pointing away in $T_H$ are defined, recursively compute the messages on the directed edges pointing inwards with increasing depth.
\end{itemize}
We can similarly define a family $\mathbf{Z}_{-\infty}^{H}[T,o]$ by initialising the outward messages on the boundary by $Z(u,v):=x(v)$ instead of $+\infty$.
\end{definition}
For the edge-centric version, we can have more flexibility by setting different depths on the left or the right of the root. We thus define $\mathbf{Z}_{+\infty}^{H,H'}[T,\overset{\rightarrow}{o}]$ in a similar fashion on $T_{H,H'}:=B_{H,H'}(T,\overset{\rightarrow}{o})$. A similar construction holds to define $\mathbf{Z}_{-\infty}^{H,H'}[T,\overset{\rightarrow}{o}]$. We will usually drop the dependency on $[T,\overset{\rightarrow}{o}]$ when it is not relevant in order to alleviate notation. Since we usually reason on the same tree, when the root from which we define the messages is relevant, we will write $\mathbf{Z}_{-\infty}^{H,H'}[\overset{\rightarrow}{o}]$ instead of $\mathbf{Z}_{-\infty}^{H,H'}[T,\overset{\rightarrow}{o}]$ and so on.

Our next goal is to show the following proposition:

\begin{prop}\label{prop:extZprop}
 (1)   In the vertex-centric setting, we have:
    \begin{itemize}
        \item For any $(u,v)\in \overset{\rightarrow}{E}(T)$, the following limits exist and satisfy: 
        \begin{align*}
        \lim_{H \rightarrow +\infty} Z_{+\infty}^{2H}[o](u,v)&=\lim_{H \rightarrow +\infty} Z_{-\infty}^{2H+1}[o](u,v)  ,\\
        \lim_{H \rightarrow +\infty} Z_{+\infty}^{2H+1}[o](u,v)&=\lim_{H \rightarrow +\infty} Z_{-\infty}^{2H}[o](u,v).  
        \end{align*}
        We shorten the first family of variables to $\mathbf{Z}_+[o]$ and the second family of variables to $\mathbf{Z}_-[o]$ (as they depend on the root used for their construction).
        \item Furthermore, for any family of variables $\mathbf{Z}$ satisfying Recursion~\eqref{eq:Zrecursion} on $(T,w,x,o)$, one must have:
        \begin{equation}\label{eq:Zextremalbound}
       \begin{aligned}
    &\forall (u,v) \in \overset{\rightarrow}{E}(T),\\
      & \min\Big( Z_+[o](u,v),Z_-[o](u,v)  \Big) \, \leq \, Z(u,v) \, \leq \,\max\Big( Z_-[o](u,v),Z_+[o](u,v)\Big),
      \end{aligned}
      \end{equation}
        where the order between $Z_+[o](u,v)$ and $Z_-[o](u,v)$ only depends on the parity of $d(o,u)$ and $d(o,v)$.
    \end{itemize}

(2)    In the edge-centric setting, we have similar conclusions:
    \begin{itemize}
        \item For any $(u,v) \in \overset{\rightarrow}{E}(T)$, take $(a_H)_{H \geq 0}$ to be any sequence of {\em even} integers non-decreasing to $\infty$ and $(b_H)_{H \geq 0}$ be any sequence of {\em odd} integers non-decreasing to $\infty$.
        The following limits exist, do not depend on the choice of the sequences $(a_H)_{H \geq 0},(b_H)_{H \geq 0}$, and satisfy:
        \begin{align*}
            \lim_{H \rightarrow \infty} Z_{+\infty}^{a_H,b_H}[\overset{\rightarrow}{o}](u,v)&=\lim_{H \rightarrow +\infty} Z_{-\infty}^{b_H,a_H}[\overset{\rightarrow}{o}](u,v), \\
            \lim_{H \rightarrow \infty} Z_{+\infty}^{b_H,a_H}[\overset{\rightarrow}{o}](u,v)&=\lim_{H \rightarrow +\infty} Z_{-\infty}^{a_H,b_H}[\overset{\rightarrow}{o}](u,v).
        \end{align*}
        We call $\mathbf{Z}_{+,-}[\overset{\rightarrow}{o}]$  the first family and $\mathbf{Z}_{-,+}[\overset{\rightarrow}{o}]$  the second family.
        \item For any family of variables $\mathbf{Z}$ satisfying Recursion~\eqref{eq:Zrecursion} on $(T,w,x,\overset{\rightarrow}{o})$, one must have:
        \begin{align*}
    &\forall (u,v) \in \overset{\rightarrow}{E}(T),\\
      &  \min \left( Z_{+,-}[\overset{\rightarrow}{o}](u,v),Z_{-,+}[\overset{\rightarrow}{o}](u,v) \right) \, \leq \, Z(u,v) \, \leq \, \max \left( Z_{+,-}[\overset{\rightarrow}{o}](u,v),Z_{-,+}[\overset{\rightarrow}{o}](u,v) \right). 
        \end{align*}
        Furthermore, the order between $Z_{+,-}[\overset{\rightarrow}{o}](u,v)$ and $Z_{-,+}[\overset{\rightarrow}{o}](u,v)$ only depends on $(u,v)$ being on the left or right side of $\overset{\rightarrow}{o}$ and the parity of $d(e,\{u,v\})$.
    \end{itemize}
\end{prop}
We also give a change of root formula for the two extremal families:
\begin{prop}\label{prop:rootchange}
    \begin{enumerate}[label={(\roman*)}]
    \item Take any $(o,o') \in V(T)^2$. Then for every $(u,v) \in \overset{\rightarrow}{E}(T)$:
    \begin{align*}
        &Z_+[o](u,v)=Z_+[o'](u,v)  &&\text{if } d(o,o') \text{ is even} ,\\
        &Z_+[o](u,v)=Z_-[o'](u,v) &&\text{if } d(o,o') \text{ is odd}.
    \end{align*}
    \item Take $(\overset{\rightarrow}{o},\overset{\rightarrow}{o}')\in \overset{\rightarrow}{E}(T)^2 $. Then for every $(u,v) \in \overset{\rightarrow}{E}(T)$:
        \[Z_{+,-}[\overset{\rightarrow}{o}](u,v)=Z_{+,-}[\overset{\rightarrow}{o}'](u,v) \] if  $d(\overset{\rightarrow}{o},\overset{\rightarrow}{o}')$ is even and  $\overset{\rightarrow}{o},\overset{\rightarrow}{o}'$ point in the same direction or if  $d(\overset{\rightarrow}{o},\overset{\rightarrow}{o}')$ is odd and $\overset{\rightarrow}{o},\overset{\rightarrow}{o}'$ point in the opposite direction. In every other case, we have
        \[Z_{+,-}[\overset{\rightarrow}{o}](u,v)=Z_{-,+}[\overset{\rightarrow}{o}'](u,v).\]
    \end{enumerate}
\end{prop}
An essential application of the previous results is the following corollary, stating that if $(G,w,x,o)$ is {\em bipartite}, then the values of $Z_+[o]$ and $Z_-[o]$ are consistent across $\mathrm{class}((u,v))$ of an edge  $(u,v)\in E(G)$,  so that $\mathbf{Z}_+[o]$ and $\mathbf{Z}_-[o]$ can be lifted back from the weighted universal cover $(T_G,w_T,x_T,o)$ back to the weighted bipartite rooted graph $(G,w,x,o)$ with the same recursion being satisfied.
\begin{coro}\label{coro:rootchange}
    If $(G,w,x,o)$ is a {\em bipartite} weighted  rooted graph, then for every $(u,v) \in \overset{\rightarrow}{E}(G)$, for all $(u_1,v_1),(u_2,v_2) \in \mathrm{class}((u,v))$, we have \[\mathbf{Z}_+[o](u_1,v_1)=\mathbf{Z}_+[o](u_2,v_2)\] and \[\mathbf{Z}_-[o](u_1,v_1)=\mathbf{Z}_-[o](u_2,v_2).\]
\end{coro}
The proof of Proposition~\ref{prop:rootchange} will be postponed to Appendix B as it is mostly technical and similar in spirit as the following proof of Proposition~\ref{prop:extZprop}.

\begin{proof}[Proof of Proposition~\ref{prop:extZprop}]
    Since the edge-rooted version contains the vertex-rooted one, we will limit ourselves to proving the edge-rooted version to avoid repetitions. 

    The main observation, drawn from \cite{gamarnik2003maximum}, is that if $\mathbf{Z}$ is any family verifying Recursion~\eqref{eq:Zrecursion} on $T_{H,H'}:=B_{H,H'}(T,\overset{\rightarrow}{o})$, then $Z(u,v)$ is non-increasing with respect to outward messages in the direction of $(u,v)$ at even depth and non-increasing at odd depth. Indeed, Recursion~\eqref{eq:Zrecursion} implies that
    \[ Z(u,v)=\max\left(x(v),\max_{\substack{u' \sim v \\ u' \neq u}}  \left( w(v,u')-Z(v,u')\right) \right). \]
    So, for $ u' \sim v , u' \neq u$,  with $x(v)$ and $w(v,u')$ fixed, treating $Z(v,u')$ as variables, we obtain that $Z(u,v)$ is non-decreasing in $Z(v,u') $ for each $ u' \sim v, u' \neq u$. Repeating the argument gives non-decreasing behaviour at even depth and non-increasing behaviour at odd depth.
    
    Assume $\mathbf{Z}$ to be any family of variables satisfying Recursion~\eqref{eq:Zrecursion} on $(T,w,x,\overset{\rightarrow}{o})$. 
    For any $H,H'\geq 0$, we have that $\mathbf{Z}_{+\infty}^{H,H'}[o],\mathbf{Z},\mathbf{Z}_{-\infty}^{H,H'}[o]$ all verify Recursion~\eqref{eq:Zrecursion} inside $T_{H,H'}$ by construction. We will discard the dependency on the root in the notations $\mathbf{Z}_{+\infty}^{H,H'}[o],\mathbf{Z}_{-\infty}^{H,H'}[o]$ in the remainder of this proof, since in the proposition, everything is stated with the same base point.

    Let us start with the root $\overset{\rightarrow}{o}=(o_l,o_r)$. By looking at depth $H'$ on the right, since $\mathbf{Z}$ must attribute some real value to each $Z(u,v) \in [x(v),+\infty)$ for $d(u,o_r)=H-1,d(v,o_r)=H, (u,v)$ in the same direction as $\overset{\rightarrow}{o}$, one must have that:
    \begin{align*}
        &Z_{-\infty}^{H,H'}(o_l,o_r) \, \leq \,  Z(o_l,o_r) \, \leq \,  Z_{+\infty}^{H,H'}(o_l,o_r) &&\text{if }H' \text{ is even}, \\
        &Z_{+\infty}^{H,H'}(o_l,o_r) \, \leq \, Z(o_l,o_r) \, \leq \, Z_{-\infty}^{H,H'}(o_l,o_r) &&\text{if }H' \text{ is odd}.
    \end{align*}

    Furthermore, the families $\mathbf{Z}_{+\infty}^{H,H'+1}$ and $\mathbf{Z}_{-\infty}^{H,H'+1}$ also verify Recursion~\eqref{eq:Zrecursion} on $T_{H,H'+1}$. We can first apply the same argument as before to obtain:
    \begin{align*}
        &Z_{-\infty}^{H,H'+1}(o_l,o_r)\, \leq \,  Z(o_l,o_r) \, \leq \,  Z_{+\infty}^{H,H'+1}(o_l,o_r) &&\text{if }H'+1 \text{ is even}, \\
        &Z_{+\infty}^{H,H'+1}(o_l,o_r) \, \leq \, Z(o_l,o_r) \, \leq \, Z_{-\infty}^{H,H'+1}(o_l,o_r) &&\text{if }H'+1 \text{ is odd}.
    \end{align*}
    Then, use the fact that at depth $H'$ on the right, the value of an outward message $Z_{\pm \infty}^{H,H'+1}(u,v)$ in families $\mathbf{Z}_{-\infty}^{H,H'+1}$ and $\mathbf{Z}_{+\infty}^{H,H'+1}$ must once again belong in $[x(v),+\infty)$ so the comparison with the values of $\mathbf{Z}_{-\infty}^{H,H'}$ and $ \mathbf{Z}_{+\infty}^{H,H'}$ gives:
    \begin{align*}
        & Z_{+\infty}^{H,H'}(o_l,o_r) \leq Z_{-\infty}^{H,H'+1}(o_l,o_r) \leq Z(o_l,o_r) \leq Z_{+\infty}^{H,H'+1}(o_l,o_r) \leq Z_{-\infty}^{H,H'}(o_l,o_r) &&\text{if }H'+1 \text{ is even}, \\
        &Z_{-\infty}^{H,H'}(o_l,o_r) \leq Z_{+\infty}^{H,H'+1}(o_l,o_r) \leq Z(o_l,o_r) \leq Z_{-\infty}^{H,H'+1}(o_l,o_r)\leq Z_{+\infty}^{H,H'}(o_l,o_r) &&\text{if }H'+1 \text{ is odd}.
    \end{align*}
Before taking $H'$ to $+\infty$, let us notice that the value of any of the aforementioned variables evaluated at $(o_l,o_r)$ does not depend on the value of $H$ since it is entirely determined by the outward variables on the right side.
Repeating this argument, we see that for every fixed $H$, the sequence
\[ Z_{-\infty}^{H,0}(o_l,o_r), Z_{+\infty}^{H,1}(o_l,o_r) , Z_{-\infty}^{H,2}(o_l,o_r) , \dots \] 
is non-decreasing and upper bounded by $\max \left( w(o_r),\max_{u' \sim o_r, u' \neq o_l} \left(w(o_r,u')-x(u')\right)\right)$, and it converges to some limit that does not depend on $H$ that we thus call $Z_{-}[\overset{\rightarrow}{o}](o_l,o_r)$, and that we must have $Z_-[\overset{\rightarrow}{o}](o_l,o_r)\leq Z(o_l,o_r)$.

Similarly, for every fixed $H$, the sequence
\[ Z_{+\infty}^{H,0}(o_l,o_r),Z_{-\infty}^{H,1}(o_l,o_r), Z_{+\infty}^{H,2}(o_l,o_r)   \]
is non-increasing and lower bounded by $x(o_r)$, and it converges to some limit that does not depend on $H$ and that we call $Z_+[\overset{\rightarrow}{o}](o_l,o_r)$. We naturally also have $Z_+[\overset{\rightarrow}{o}](o_l,o_r) \geq Z(o_l,o_r)$.

A symmetric argument holds when flipping the orientation and evaluating at $(o_r,o_l)$, fixing $H'$ and sending $H$ to infinity.

Now we need to argue the same while evaluating every message at some given $(u,v)$ instead of the root $(o_l,o_r)$. The main idea is that the parity conditions on the sequences $(a_H)_{H\geq 0}$ and $(b_H)_{H \geq 0}$ of even and odd integers guarantee that the boundary conditions are consistent parity-wise to the left and right of any oriented edge $(u,v)$. In short, take $(u,v)$ in the same direction as the root on the right side. Taking $H' \rightarrow +\infty$ in, say, $Z_{+\infty}^{2H,2H'+1}(u,v)$ amounts to setting a $+\infty$ at depth $2H'+1-d((u,v),\overset{\rightarrow}{o})$ on the right side of $v$, setting $+\infty$ at depth $2H'+d((u,v),\overset{\rightarrow}{o})$ on the subset of the left side of $u$ that does not go through the root, and sending $H'$ to $+\infty$. For the remaining paths that go through the root, we see that we set $+\infty$ at distance $2H+d((u,v),\overset{\rightarrow}{o})$. (For illustration, see Figure~\ref{fig:Distanceroot}.)

\begin{figure}
    \centering
    \includegraphics[width=0.5\linewidth]{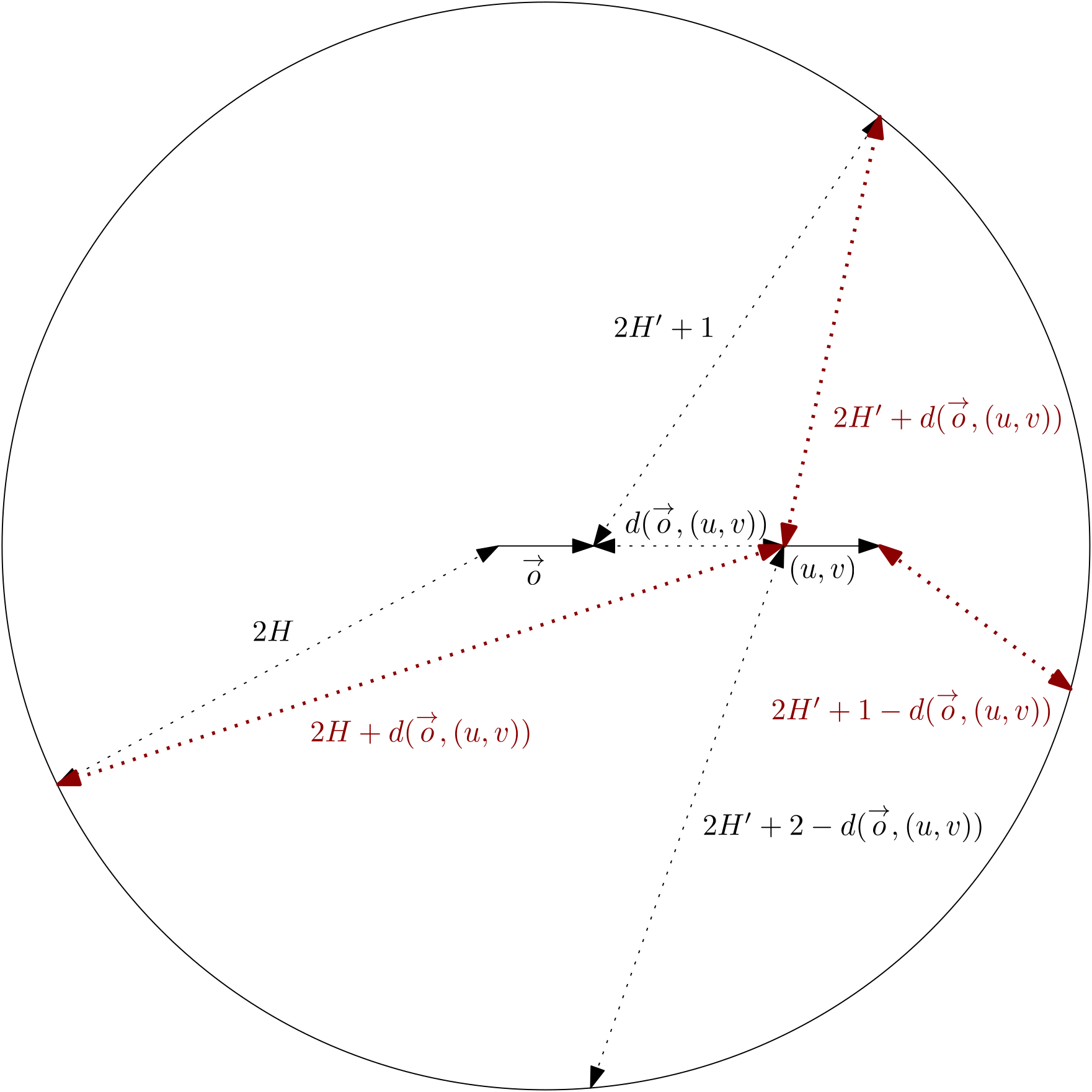}
    \caption{An illustration of the distances seen from another edge $(u,v)$ rather than $\overset{\rightarrow}{o}$.}
    \label{fig:Distanceroot}
\end{figure}

We then check that changing the point of view to $(u,v)$ does not mess up the parity to the boundary on the left and right of $(u,v)$ --- see Figure~\ref{fig:Distancerootmod2} for an illustration of what follows.
We then see that no matter the parity of $d((u,v),\overset{\rightarrow}{o})$, the parity of every path on the left of $(u,v)$ to the corresponding boundary where we set $+\infty$, which is either the parity of $2H+d((u,v),\overset{\rightarrow}{o})$ or $2H'+d((u,v),\overset{\rightarrow}{o})$ is always the opposite parity of $2H'+1-d((u,v),\overset{\rightarrow}{o})$, which guarantees consistency. Similar arguments as in the case of the root thus hold. 
\begin{figure}
    \centering
    \includegraphics[width=0.5\linewidth]{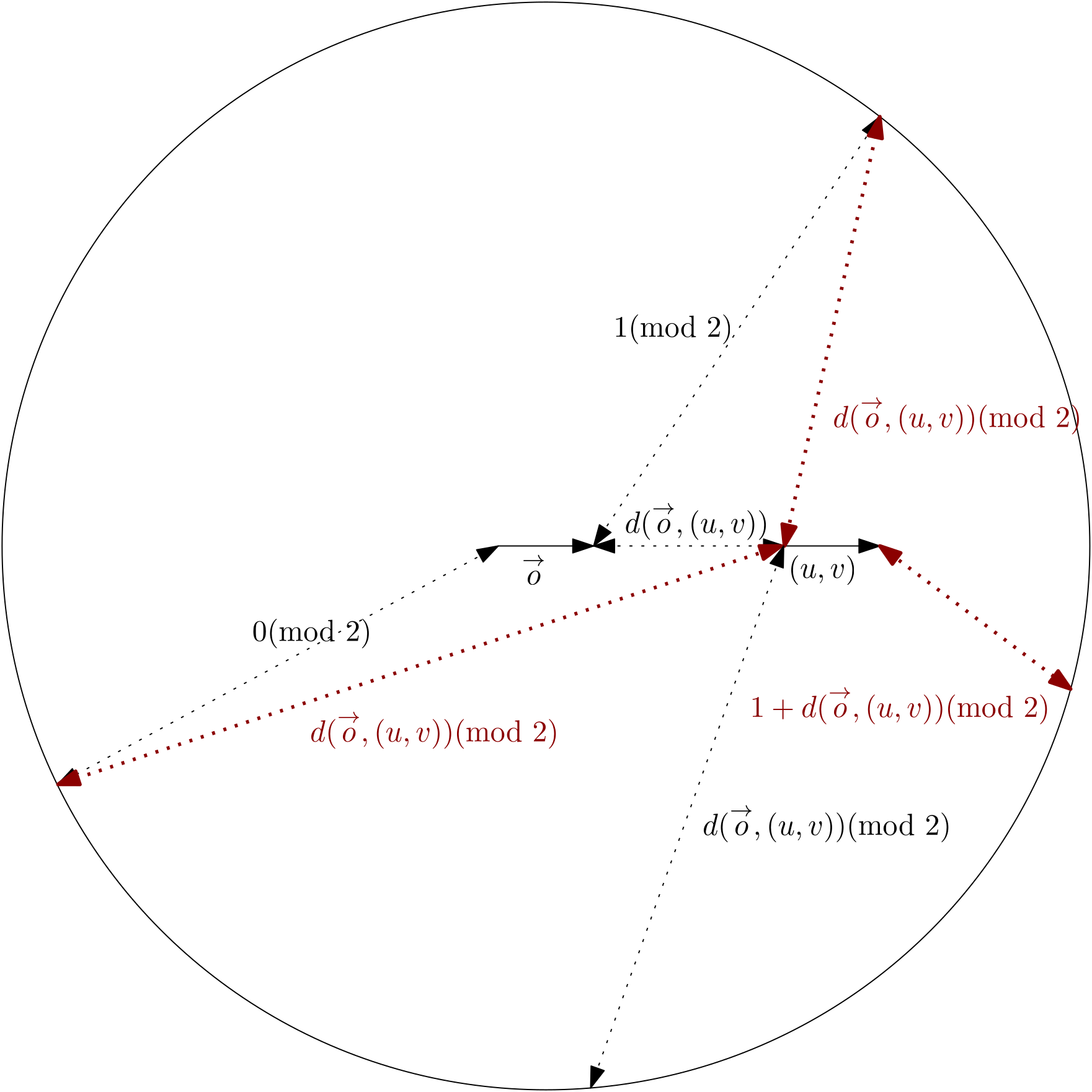}
    \caption{Distances from $(u,v)$ once taken modulo 2.}
    \label{fig:Distancerootmod2}
\end{figure}

The only difference where we need to be careful is to verify that the double limit is well defined. Assume that $(u,v)$ is pointing outwards from $\overset{\rightarrow}{o}$. Then $Z_{+\infty}^{2H,2H'+1}(u,v)$ only depends on $H'$ (once again, see Figure~\ref{fig:Distanceroot}) and we can proceed similarly as before.
However, if $(u,v)$ is pointing inwards, then the value of $Z_{+\infty}^{2H,2H'+1}(u,v)$ depends on both $H$ and $H'$, and we need to verify that the limiting value does not depend on how $H$ and $H'$ approach infinity.
To this end, we will show that the limit along any subsequence is always equal to the canonical limit $ \lim_{H \rightarrow +\infty} Z_{+\infty}^{2H,2H+1}(u,v).$

Let us assume that $d((u,v),\overset{\rightarrow}{o})$ is even and that $(u,v)$ is on the right side of $\overset{\rightarrow}{o}$. By using the fact that both $Z_{+\infty}^{2H,2H'+1}$ and $Z_{+\infty}^{2 \max(H,H'), 2\max(H,H')+1}$ satisfy the recursion inside $T_{2H,2H'+1}$, and that $Z_{+\infty}^{2 \max(H,H'),2\max(H,H')+1}(u',v')$ attributes some value to the boundary outward messages $(u',v')$ of $T_{H,H'}$ that belongs to $[x(v'),+\infty)$, we once again have, by the consistency of the parity conditions, that:
\[  Z_{+\infty}^{2H,2H'+1}(u,v)  \geq Z_{+\infty}^{2 \max(H,H'),2\max(H,H')+1}(u,v) .  \]
A similar argument yields
\[ Z_{+\infty}^{2 \min(H,H'),2\min(H,H')+1}(u,v)\geq Z_{+\infty}^{2H,2H'+1}(u,v). \]
Taking $H$ and $H'$ to infinity, we see that
\[ \lim_{H,H' \rightarrow +\infty} Z_{+\infty}^{2H,2H'+1}(u,v) = \lim_{H''  \rightarrow +\infty} Z_{+\infty}^{2H'', 2H''+1} (u,v).   \]

The case where $d((u,v),\overset{\rightarrow}{o})$ is odd or $(u,v)$ is on the left side is written similarly, so we omit it here.
\end{proof}

\begin{proof}[Proof of Corollary~\ref{coro:rootchange}]
    Let us treat a single case, as the other ones are symmetrical. By the change of root formula, we have that
    $Z_+[o](u_1,v_1)=Z_-[u_1](u_1,v_1) \text{ or } Z_+[u_1](u_1,v_1)$.
    Since $G$ is bipartite, the distance between two representations $u_1,u_2 \in \mathrm{rep}(u)$ is always even. The change of variable formula allows us to state that, in either case
    \begin{align*}
     &Z_+[o](u_2,v_2)=Z_+[u_2](u_2,v_2) \text{ and } Z_+[o](u_1,v_1)=Z_+[u_1](u_1,v_1) \quad \text{ or }  \\
     &Z_+[o](u_2,v_2)=Z_-[u_2](u_2,v_2) \text{ and } Z_+[o](u_1,v_1)=Z_-[u_1](u_1,v_1).
    \end{align*}
    Now, since $(u_1,v_1)$ and $(u_2,v_2)$ are in the same class, we must have that for all $H \geq 0$,  the balls and edges $B_{H}(T_G,u_1), (u_1,v_1)$ and $B_{H}(T_G,u_2), (u_2,v_2)$  are isomorphic, and  hence 
    \begin{align*}
        Z_{+\infty}^{2H}[u_1](u_1,v_1)&=Z_{+\infty}^{2H}[u_2](u_2,v_2) \\
        Z_{+\infty}^{2H+1}[u_1](u_1,v_1)&=Z_{+\infty}^{2H+1}[u_2](u_2,v_2). \\
    \end{align*}
    Taking $H \to \infty$ thus yields
    \[ Z_+[u_1](u_1,v_1)=Z_+[u_2](u_2,v_2), Z_-[u_1](u_1,v_1)=Z_-[u_2](u_2,v_2)   \]
    and consequently,
    \[ Z_+[o](u_1,v_1)=Z_+[o](u_2,v_2) .\]
\end{proof}

\subsubsection{Ferromagnetic extremal messages and unimodularity}

We now draw $S$ to be a random variable uniformly chosen in $\{-,+\}$ independent of all other random objects that we will define in the future. Let us place ourselves in the setting of a unimodular weighted bipartite rooted graph $(\mathbb{G},w,x,o)$ and its weighted universal cover $(\mathbb{T}_{\mathbb{G}},w_{\mathbb{G}},x_{\mathbb{G}},o)$. Since $\mathbf{Z}_+[o]$ and $\mathbf{Z}_-[o]$, defined measurably over $(\mathbb{T}_{\mathbb{G}},w_{\mathbb{G}},x_{\mathbb{G}},o)$, are invariant over the classes of directed edges from the original graph $\mathbb{G}$ (see Corollary~\ref{coro:rootchange}), we can lift $\mathbf{Z}_S[o]$ back on $(\mathbb{G},w,x,o)$ to form $(\mathbb{G},w,x,o,\mathbf{Z}_S[o])$.

The next essential property, which is a consequence of Proposition~\ref{prop:rootchange}, is that despite the construction of $\mathbf{Z}_+$ and $\mathbf{Z}_-$ requiring the choice of root $o$, the re-rooting formula states that, in a {\em bipartite} graph, this reduces to a {\em single binary choice}. If one envisions a bipartite decomposition $V(G)=V_0 \sqcup V_1$ of the vertices, then the information of $o$ in $Z_+[o]$ only reduces to whether $o \in V_0$ or $o \in V_1$. More formally, there is a well-defined map on locally finite bipartite graphs that takes $(G,w,x)$ and returns the unordered set $\{ \mathbf{Z}_+[v],\mathbf{Z}_-[v]\}$ where $v$ is any vertex of $G$, and changing the colour of $v$ in the bipartition of $V(G)$ induces a permutation between $\mathbf{Z}_+[v]$ and $\mathbf{Z}_-[v]$, which we state in the next proposition.
\begin{prop}
    The map on locally finite {bipartite}  weighted rooted graphs
    \begin{align*}
    \mathcal{Z} : 
    (G,w,x,o) & \longmapsto \big\{ \mathbf{Z}_+[o],\mathbf{Z}_-[o] \big\}
  \end{align*}
  lifts into a map on locally finite bipartite  weighted graphs
  \begin{align*}
    \mathcal{Z}_{\pm} : 
    (G,w,x) & \longmapsto \big\{ \mathbf{Z}_+[v],\mathbf{Z}_-[v] \big\}, \text{ with an arbitrarily chosen }v \in V(G).
  \end{align*}
\end{prop}
As a corollary, we obtain the unimodularity of $(\mathbb{G},w,x,o,\mathbf{Z}_S[o])$.
\begin{coro}\label{coro:unimod}
    If $(\mathbb{G},w,x,o)$ is a   {unimodular}  {\em bipartite} weighted  graph, then $(\mathbb{G},w,x,o,\mathbf{Z}_S[o])$ is unimodular.
\end{coro}

Indeed, let $f$ be any transport function acting on weighted rooted graphs with some decoration $Z$. The map $\mathcal{Z}_{\pm}$ is measurable and does not depend on the root. We can lift the transportation through the map $f$ by using the transport map $g_f$ defined as:
\[ g_f(G,w,x,a,b)= \frac{1}{2} \sum_{\mathbf{Z} \in \mathcal{Z}_{\pm}(G,w,x)} \left(f((G,w,x,\mathbf{Z},a,b))\mathbbm{1}_{{\mathbf{Z}_+ \neq \mathbf{Z_-}}} +  2 f(G,w,x,\mathbf{Z}_+[o],a,b)\mathbbm{1}_{\mathbf{Z}_+=\mathbf{Z_-}} \right)\]
that is measurable. We can thus write that
\begin{align*}
    &\mathbb{E}\left[ \sum_{v \in V(\mathbb{G})} f(\mathbb{G},w,x,\mathbf{Z}_S[o],o,v) \right]= 
    \mathbb{E}\left[ \sum_{v \in V(\mathbb{G}) } g_f(\mathbb{G},w,x,o,v) \right]
     \\
     =\, &\mathbb{E}\left[ \sum_{v \in V(\mathbb{G}) } g_f(\mathbb{G},w,x,v,o) \right]
     =\mathbb{E}\left[ \sum_{v \in V(\mathbb{G})} f(\mathbb{G},w,x,\mathbf{Z}_S[o],v,o) \right],
\end{align*}
where the second equality follows from unimodularity of $(\mathbb{G},w,x,o)$.

\subsection{Finite representation}\label{subsec:finiterep}
    In this subsection, we provide some more technical lemmas on $\mathbf{Z}_+[o]$ and $\mathbf{Z}_-[o]$.
    To transfer statements on finite graphs to the infinite case, it will be useful to have at least one sequence of finite graphs whose extremal messages converge to the one on $(G,w,x,o)$ when $G$ is infinite. 
    \begin{prop}\label{prop:finiteapproximations}
        For all bipartite weighted rooted graph $(G,w,x,o)$ and $s \in \{-,+\}$, there exists a sequence of {\em finite} bipartite weighted rooted graphs $G_{s,H}$ $(G_{s,H},w_H,x_H,o_H)$  so that \[(G_{s,H},w_H,x_H,o_H,\mathbf{Z}_s[G_{s,H},o_n])\] converges locally to \[(G,w,x,o,\mathbf{Z}_s[G,o]). \]
    \end{prop} 
    \begin{proof}[Proof of Proposition~\ref{prop:finiteapproximations}]
        Let $G_{-,H}=B_{2{H}}(G,o) $ and $G_{+,H}=B_{2{H}+1}(G,o)$. Consider $\mathbf{Z}_{+,H}^{\mathrm{approx}}=\mathbf{Z}_+[\mathbb{G}_{+,H},o]$, and $\mathbf{Z}_{-,H}^{\mathrm{approx}}=\mathbf{Z}_-[\mathbb{G}_{-,H},o]$.  
        We claim that $\mathbf{Z}_{+,H}^{\mathrm{approx}}$ converges almost surely to $\mathbf{Z}_+$ and $\mathbf{Z}_{-,H}^{\mathrm{approx}}$ converges almost surely to $\mathbf{Z}_-$.
        We will prove it for $\mathbf{Z}_{+,H}^{\mathrm{approx}}$ as the other case is symmetric. 
        
        Define the operator $\mathcal{H}_{w,x,G}$ on $\mathbf{Z}$ that iterates the belief propagation procedure as follows:
    \begin{equation*}
        \forall (u,v) \in \overset{\rightarrow}{E}(G), \mathcal{H}_{w,x,G}(\mathbf{Z})(u,v) = \max \left(x(v),\max_{\substack{u' \sim v \\ u' \neq u}} \left( w(v,u')-Z(v,u')\right) \right).
    \end{equation*}
    Fix $V_0 \sqcup V_1$ to be the bipartition of $V(G)$ with $o \in V_0$, define the partial order $\mathbf{Z}_1 \preceq \mathbf{Z}_2$ on functions from $\overset{\rightarrow}{E} \to \mathbb{R}$ to indicate that 
    \begin{align*}
    &\forall u \in V_0, \forall v \in V_1, \, \, Z_1(u,v) \leq Z_2(u,v) \text{ and } Z_2(v,u) \leq Z_1(v,u).
    \end{align*}
    Then a simple case distinction proves that $\mathcal{H}_{w,x,G}$ is increasing with respect to the $\preceq$ order, in the sense that if $\mathbf{Z}_1 \preceq \mathbf{Z}_2$, then $\mathcal{H}_{w,x,G}(\mathbf{Z}_1) \preceq \mathcal{H}_{w,x,G}(\mathbf{Z}_2)$.

    In order to compare $\mathbf{Z}_{+,H}^{\mathrm{approx}}$ with $\mathbf{Z}_+$, we will see how both evolve through the operator $\mathcal{H}_{w,x, G_{+,H}}$ (if we want to be precise, we need to restrict $w,x$ to $G_{+,H}$, we allow a slight abuse of notation here to avoid cluttering). By Comparison~\eqref{eq:Zextremalbound} we have that $\mathbf{Z}_{+,H}^{\mathrm{approx}}$ is the minimal fixed point of $\mathcal{H}_{w,x,G_{+,H}}$. Now let us compare the effect of $\mathcal{H}_{w,x,G_{+,H}}$ on $\mathbf{Z}_+$ restricted to $G_{+,H}$.
    On one hand, if $v$ does not lie on the boundary of $B_{2H+1}(G,o)$, then the fact that $\mathbf{Z}_+$ verified the recursion on the original graph yields that
    \[\mathcal{H}_{w,x,G_{+,H}}(\mathbf{Z}_{+|B_{2H+1}(G,o)})(u,v)=Z_+(u,v).\]
    On the other hand, if $v$ lies at the boundary, then the edges that pointed outwards into $G \setminus B_{2H+1}(G,o)$ are removed from the recursion. So, we obtain that
    \[\mathcal{H}_{w,x,G_{+,H}}(\mathbf{Z}_{+|B_{2H+1}(G,o)})(u,v)\leq Z_+(u,v),\]
    where the equality case roughly corresponds to the case where the recursion of $\mathbf{Z}_+$ is evaluated inside the ball.
    In terms of the $\preceq$ order, because we chose the boundary of the ball to be odd, this leads to 
    \[ \mathcal{H}_{w,x,G_{+,H}}(\mathbf{Z}_{+|B_{2H+1}(G,o)}) \preceq \mathbf{Z}_{+|B_{2H+1}(G,o)} .\]
    Since $\mathcal{H}_{w,x,G_{+,H}}$ is monotone and the message values are lower bounded by the monomer weight of the target vertex at each directed edge, iterating the operator leads to some limit that is a fixed point of Recursion~\eqref{eq:Zrecursion} inside the ball, and further satisfies
    \[ \lim_{t \to \infty}  \mathcal{H}_{w,x,G_{+,H}}^t (\mathbf{Z}_{+|B_{2H+1}(G,o)}) \preceq \mathbf{Z}_{+|B_{2H+1}(G,o)} .\]
    Since $\mathbf{Z}_{+,H}^{\mathrm{approx}}$ is the smallest solution to this restricted recursion on the ball, it must be smaller than the left-hand side; we obtain the desired inequality
    \[ \mathbf{Z}_{+,H}^{\mathrm{approx}} \preceq \mathbf{Z}_+   \]
    valid on $B_{2H+1}(G,o)$.

    A similar argument comparing $\mathbf{Z}_{+,H+1}$ and $\mathbf{Z}_{+,H}$ leads to $\mathbf{Z}_{+,H}$ being increasing in $H$. Furthermore, all messages on $(u,v)$ always lie in $\left[x(v),\max\left(x(v),\max_{u \sim v}(w(v,u)-x(u))\right)\right]$ after two iterations. Taking $H \to \infty$ yields by monotone convergence a family of message $\mathbf{Z}_{+,\infty}^{\mathrm{approx}}$ that verifies Recursion~\eqref{eq:Zrecursion} on $(G,w,x,o)$ that is smaller than $\mathbf{Z}_+$ in the $\preceq$ order. By minimality of $\mathbf{Z}_+$, one deduces that $\mathbf{Z}_{+,\infty}^{\mathrm{approx}}=\mathbf{Z}_+$.
    \end{proof}

\section{The finite bipartite graph case}\label{sec:finitecorrespondence}
In this section, we carry out the step (S2) for {\em finite} bipartite graphs as a warm-up before proceeding to the infinite case.
The goal is to establish a correspondence between extremal families of messages and the optimal configuration on finite bipartite weighted graphs.
\begin{prop}\label{prop:finitemessageoptimal}
Let $(G,w,x)$ be a {\em finite bipartite} weighted graph, where the vertex weights $x$ are arbitrary, and the edge weights $w$ are i.i.d. according to some continuous distribution. Pick $o \in V(G)$. Let $(T_G,w_T,x_T,o)$  be the weighted universal cover of $(G,w,x,o)$. Since $(T_G,w_T,x_T,o)$ is a tree, we can define $\mathbf{Z}_+[o]$ and $\mathbf{Z}_-[o]$ on $(T_G,w_T,x_T,o)$ accordingly. Then we almost surely have the equality of the two sets
    \[ \bigg\{ \{u,v\} \in E(T_G):  Z_+[o](u,v)+Z_+[o](v,u)<w(u,v) \bigg\}  \] and 
    \[\bigg\{ \{u,v\} \in E(T_G) :   Z_-[o](u,v)+Z_-[o](v,u)<w(u,v)\bigg\}   \]
in the universal cover.
    Furthermore, this set lifts back on $(G,w,x)$ into the set of dimers of the unique optimal monomer-dimer configuration on $(G,w,x)$.
\end{prop}

Let us recall the definition of the weight of a finite weighted matched graph.
\begin{definition}
  Let $(G,w,x)$ be a finite weighted graph and $\mathrm{MD}$  a monomer-dimer configuration on $(G,w,x)$. We define the weight of the matched graph $(G,w,x,\mathrm{MD})$ as:
    \[ \mathrm{w} (G,w,x,\mathrm{MD}):= \frac{1}{|V(G)|} \left(\ \sum_{x \text{ monomer in } \mathrm{MD}}x(v)  + \sum_{e \text{ dimer in } \mathrm{MD} }w(e)  \right).\]
\end{definition}
This weight corresponds to the performance (see Definition~\ref{def:performance}) when $o$ is chosen uniformly among the vertices of $G$.

\subsection{Dimer set in an optimal monomer-dimer configuration}
In this section we will prove Proposition~\ref{prop:finitemessageoptimal}, beginning with Corollary~\ref{coro:rootchange} and relying on the following proposition and a lemma, each of which gives more precise information on the behaviour of the messages in finite graphs.  

\begin{prop}\label{prop:finitegraphintermediate1}
    Let $(G,w,x)$ be a (not necessarily bipartite) finite weighted graph. Assume that there exist a family of variables $\big(Z(u,v)\big)_{(u,v) \in \overset{\rightarrow}{E}(G)}$ satisfying Recursion~\eqref{eq:Zrecursion} and a map $n: V(G) \to V(G)$, called a {\em neighbour function},  satisfying the following conditions:    \begin{enumerate}
        \item[(a)] The map $n$ is involutive.
        \item[(b)] For every vertex $v \in V(G)$, 
        \[
        n(v) \begin{cases} \in \argmax_{u \sim v}\left( w(v,u)-Z(v,u) \right) & \text{if } x(v) < \max_{u \sim v}( w(v,u)-Z(v,u)) \\
        \in \argmax_{u \sim v}\left( w(v,u)-Z(v,u) \right) \cup \{v\}  &\text{if } x(v)=\max_{u \sim v}(w(v,u)-Z(v,u)) \\
        =v &\text{if } x(v)>\max_{u \sim v}(w(v,u)-Z(v,u)).
        \end{cases} \]
    \end{enumerate}
    Then the set \[  M:=\bigg\{ \{v,n(v)\}: v \in V(G)\bigg\} \] is the dimer set in an optimal monomer-dimer configuration on $(G,w,x)$.
\end{prop}

For a family of messages $\mathbf{Z}$, we will say that $\mathbf{Z}$ presents a {\em tie} if there exists any $v \in V(G)$ such that either $\argmax_{u \sim v}(w(v,u)-Z(v,u))$ has more than two elements or $x(v)=\max_{u \sim v} (w(v,u)-Z(v,u))$. If a family of messages presents no tie, then there is automatically a uniquely defined neighbour function associated. 
In the following lemma, whose proof is deferred to Appendix C, we show the absence of ties in any family of message variables in the case where the weights are random. 
\begin{lemma}\label{lem:finitenoties}
    Let $G$ be a finite bipartite graph with arbitrary vertex weights $x$. Equip $G$ with edge weights $w$ that are chosen independently and continuously.
    Then, almost surely, no family of message variables on $(G,w,x)$ has ties.
\end{lemma}

Now we are ready to prove Proposition~\ref{prop:finitemessageoptimal}.
\begin{proof}[Proof of Proposition~\ref{prop:finitemessageoptimal}]

Using Corollary~\ref{coro:rootchange}, we can lift $\mathbf{Z}_+[o]$ and $\mathbf{Z}_{-}[o]$ back on $(G,w,x)$.
Using Lemma~\ref{lem:finitenoties}, since each extremal family of messages lifted back from the universal cover satisfy the recursion, neither $\mathbf{Z}_+[o]$ nor $\mathbf{Z}_{-}[o]$ can have a tie, so that they automatically give rise to uniquely defined neighbour functions $n_+$ and $n_-$ since the $\argmax_{u \sim v}(w(v,u)-Z(v,u))$ is always reduced to a single element for all $v \in V(G)$. Each of the corresponding subsets 
\[ \bigg\{ \{u,v\} \in E(G) \colon Z_\pm[o](u,v)+Z_\pm[o](v,u)<w(u,v) \bigg\}  \]
forms the set of dimers corresponding to $n_{\pm}$. By Proposition~\ref{prop:finitegraphintermediate1}, both sets form the dimer set of an optimal monomer-dimer configuration. Since the weights are chosen to be i.i.d. and continuous, there is only one optimal monomer-dimer configuration, hence establishing that both dimer sets corresponding to $n_+$ and $n_-$ are equal and in fact equal to the optimal monomer-dimer configuration.
\end{proof}

In the next proposition, we show that such a neighbour function $n$ exists at least for {\em bipartite} graphs and that the condition of the $\argmax$ in Proposition~\ref{prop:finitegraphintermediate1} being not unique corresponds exactly to the case where there are multiple optimal monomer-dimer configurations. 

\begin{prop}\label{prop:finitegraphintermediate2}
   For every finite {\em bipartite} weighted graph $(G,w,x)$, there exist a family of variables $\big(Z(u,v)\big)_{(u,v) \in \overset{\rightarrow}{E}(G)}$ satisfying Equation~\eqref{eq:Zrecursion} and a neighbour function $n: V(G) \to V(G)$ satisfying Conditions (a) and (b) of Proposition~\ref{prop:finitegraphintermediate1}.
   Furthermore, for the same family of messages and the same map $n$, if there exists some $v$ such that
    \begin{enumerate}[label=(\arabic*)]
        \item $x(v) =\max_{u \sim v}(w(v,u)-Z(v,u)) $, or
        \item $x(v)<\max_{u\sim v}(w(v,u)-Z(v,u))$ and $\argmax_{u \sim v} (w(v,u)-Z(v,u))$ has more than one element,
    \end{enumerate}
    then there are at least two distinct optimal monomer-dimer configurations.
\end{prop}
Since the proof of Proposition~\ref{prop:finitegraphintermediate2} is long and weaker than the results of the next section, we defer it to Appendix D. The proof is nevertheless still instructive for the reader in order to understand how one envisions evaluations along the messages.

\subsection{Optimality of any compatible decision function}

\begin{proof}[Proof of Proposition~\ref{prop:finitegraphintermediate1}]
Assume we are given message variables $(Z(u,v))_{(u,v) \in \overset{\rightarrow}{E}(G)}$ and a neighbour function $n: V(G) \to V(G)$ as in the proposition.

    For every $v \in V(G)$, define the loopy weights and messages by
    \begin{align*}
    Z^L(v,v)&:= \max_{u \sim v} \big(w(v,u)-Z(v,u)\big), \\
    w^L(v,v)&:= x(v)+Z^L(v,v).
    \end{align*}
    Similarly extend by simply keeping the value $Z^L(u,v):=Z(u,v)$ and $w^L(u,v):=w(u,v)$ whenever $\{u,v\} \in E(G)$.  

    Define the loopy graph $G^L$ by adding loops $\{v,v\}$ to $E(G)$ for each $v \in V(G)$. The map $n$ is still well-defined on $V(G^L)$ as the vertex set did not change.

    Then we assert that on the loopy (edge-)weighted decorated graph $(G^L, w^L, \mathbf{Z}^L)$, the perfect matching (i.e., pure dimers) on $G^L$ given by the neighbour function $n: V(G) \to V(G)$ maximises
        \[  \sum_{v \in V(G^L)}w^L(v,n(v)). \]

    First, denote by $ u \sim_L v $ to mean that $\{u,v\}$ is an edge in $G^L$. Notice that by the choice of $Z^L$ and $w^L$:
    \begin{enumerate}
        \item We have that $x(v)=w^L(v,v)-Z^L(v,v)$, so that for any $u \neq v, u \sim v$,
        \begin{align*}
         Z(u,v)&=\max \left(x(v), \max_{u' \sim v, u' \neq u} \big(w(v,u')-Z(v,u')\big) \right) \\
         &= \max \left( w^L(v,v)-Z^L(v,v), \max_{u' \sim v, u' \neq u} \big(w(v,u')-Z(v,u')\big)\right) \\
         &= \max_{u' \sim_L v, u' \neq u} \big(w^L(v,u')-Z^L(v,u')\big).
         \end{align*}
         \item Similarly, by definition, we have that for any $v \in V(G)$,
         \[ Z^L(v,v) = \max_{u' \sim v, u' \neq v } \big(w^L(v,u')-Z^L(v,u') \big). \]
    \end{enumerate}
    So the new recursive equation verified by $Z^L$ is
    \begin{equation}\label{eq:ZLmatchingequation}
       \forall \{u,v\} \in E(G^L), \, Z(u,v)=\max_{u' \sim_L v, u' \neq u} \big(w^L(v,u')-Z^L(v,u')\big).
    \end{equation}

    Next, let $\widetilde{M}$ be some arbitrary perfect matching on $G^L$ and $\tilde{n}$ be its associated neighbour function. The goal will be to bound 
    \[  w^L(v,\tilde{n}(v))-w^L(v, n(v))   \]
    by some telescopic expression that sums to zero over $v \in V(G)$.

    For this purpose, remembering that $x(v)=w^L(v,v)-Z^L(v,v)$, we can rewrite the condition on $n(v)$ into the loopy messages and weights so that
        \[
        n(v) \begin{cases} \in \argmax_{u \sim v}\left( w(v,u)-Z(v,u) \right) & \text{if } x(v) < \max_{u \sim v}( w(v,u)-Z(v,u)) \\
        \in \argmax_{u \sim v}\left( w(v,u)-Z(v,u) \right) \cup \{v\}  &\text{if } x(v)=\max_{u \sim v}(w(v,u)-Z(v,u)) \\
        =v &\text{if } x(v)>\max_{u \sim v}(w(v,u)-Z(v,u))
        \end{cases} \]
    can be rewritten as
        \begin{align*}
        &w^L(v,v)-Z^L(v,v) < \max_{u \sim v}( w(v,u)-Z(v,u)) \\
        &w^L(v,v)-Z^L(v,v)=\max_{u \sim v}(w(v,u)-Z(v,u)) \\
        &w^L(v,v)-Z^L(v,v)>\max_{u \sim v}(w(v,u)-Z(v,u))
        \end{align*}
    which can be condensed into
    \[ n(v) \in \argmax_{u \sim_L v} \left(w^L(v,u)-Z^L(v,u)\right) . \]
    Assume that $\tilde{n}(v) \neq n(v)$,  let us use the recursion of $Z^L$ evaluated on $(\tilde{n}(n(v)),n(v))$:
    \[ Z^L(\tilde{n}(n(v)),n(v))=\max_{\substack{u' \sim n(v)\\ u' \neq \tilde{n}(n(v))}} \left(w^L(n(v),u')-Z^L(n(v),u') \right) .\]
    However, we just saw that 
    \[ v= \max_{ \substack{ u' \sim v }}\left(w^L(n(v),u')-Z^L(n(v),u')\right) \]
    by using the fact that $n(n(v))=v$. Furthermore, we have that $\tilde{n}(n(v)) \neq v$, or we can just invert on the left to obtain $\tilde{n}(v)=n(v)$. So the maximum in the expression of $Z^L(\tilde{n})$ has its value unchanged by removing the condition $u' \neq \tilde{n}(n(v))$, leading to
    \[ Z^L(\tilde{n}(n(v)),n(v))= w^L(n(v),v)-Z^L(n(v),v)  . \]
    Next, evaluating Recursion~\eqref{eq:ZLmatchingequation} leads to
    \[ Z^L(n(v),v)=\max_{\substack{u' \sim v \\ u' \neq n(v)}} \left(  w^L(v,u')-Z^L(v,u')  \right)  \geq w^L(v, \tilde{n}(v))-Z^L(v, \tilde{n}(v)).  \]
    Combining both gives that
    \begin{align*}
     w^L(n(v),v) &= Z^L(n(v),v)+Z^L(\tilde{n}(n(v)),n(v))  \\
     &\geq w^L(v, \tilde{n}(v))-Z^L(v, \tilde{n}(v))+Z^L(\tilde{n}(n(v)),n(v)).
    \end{align*}
    Note that this expression, which we obtained in the case that $n(v) \neq \tilde{n}(v)$, is immediately true if $n(v)=\tilde{n}(v)$, as both sides evaluate to $w^L(n(v),v)=w^L(v,n(v))$.
    We can then sum over $v\in V(G)$:
    \[ \sum_{v \in V(G)}w^L(n(v),v) \geq \sum_{v \in V(G)} w^L(v, \tilde{n}(v))- \sum_{v \in V(G)}Z^L(v, \tilde{n}(v))+\sum_{v \in V(G)}Z^L(\tilde{n}(n(v)),n(v))  .\]
    Now, we can use that the map  $v \to \tilde{n}(n(v))$ is a bijection from $V(G)$ onto $V(G)$ as a composition of bijections, and that $\tilde{n}(\tilde{n}(v))=v$ for all $v$ as $\tilde{n}$ is an involution to obtain that:
    \[ \sum_{v \in V(G)} Z^L(v, \tilde{n}(v)) = \sum_{v \in V(G)} Z^L(\tilde{n}(n(v)),\tilde{n}(\tilde{n}(n(v)))) = \sum_{v \in V(G)} Z^L(\tilde{n}(n(v)),n(v)) .\]
    We have thus shown that
    \[ \sum_{v \in V(G)}w^L(n(v),v) \geq \sum_{v \in V(G)} w^L(v, \tilde{n}(v)).\]
    Now we need to link this quantity back to the monomer-dimer weight in the original graph.  To this end, we can argue that, depending on whether $n(v)=v$, the left-hand side can be decomposed as:
    \[ \sum_{\substack{v \in V(G) \\ n(v)\neq v}} w(v,n(v))  +\sum_{\substack{v \in V(G) \\ n(v)=v}} \left( x(v) + Z^L(v,v) \right).    \]
    Dimers are counted twice in this expression. Recall that $M=\{\{v,n(v)\},v \in V(G)\}$, so that it becomes
    \[ 2 \left(\, \sum_{e \text{ dimer in }M } w(e) + \sum_{v \text{ monomer in }M} x(v) \right) + \sum_{\substack{v \in V(G) \\ v \text{ monomer in } M}}\left( Z^L(v,v)-x(v)\right)  .\]
    Similarly, the perfect matching $\widetilde{M}$ on $G^L$ represents any arbitrary monomer-dimer configuration on $G$, so that the right-hand side can also be rewritten as
    
    \[  2 \left(\sum_{e \text{ dimer in }\widetilde{M} } w(e) + \sum_{v \text{ monomer in }\widetilde{M}} x(v) \right) + \sum_{\substack{v \in V(G) \\ v \text{ monomer in } \widetilde{M}}}\left( Z^L(v,v)-x(v)\right). \]

    We have thus obtained that 
    \begin{align*}
    &\mathrm{w}(G,w,x,M)\geq \mathrm{w}(G,w,x,\widetilde{M}) \\ + &\,\frac{1}{2|V(G)|}\left(\sum_{\substack{v \in V(G) \\ v \text{ monomer in } \widetilde{M}}}\left( Z^L(v,v)-x(v)\right)- \sum_{\substack{v \in V(G) \\ v \text{ monomer in } M}}\left( Z^L(v,v)-x(v)\right) \right) .
    \end{align*}

    We will now argue that
    \[ \Sigma:=\left(\sum_{\substack{v \in V(G) \\ v \text{ monomer in } \widetilde{M}}}\left( Z^L(v,v)-x(v)\right)- \sum_{\substack{v \in V(G) \\ v \text{ monomer in } M}}\left( Z^L(v,v)-x(v)\right) \right) \]
    is positive or zero due to the condition satisfied by the neighbour function $n$. We have that $n(v)=v$ implies that $x(v) \geq Z^L(v,v)$. We also have the reverse implication that $x(v) < Z^L(v,v) $ implies that $n(v)=v$, with no particular rules in case of equality.
    Due to this, we can simply make a case distinction over every $v \in V(G)$ by rewriting the difference  as \[\Sigma=  \sum_{v \in V(G)} \left( Z^L(v,v)-x(v)   \right) \left(\mathbbm{1}_{v \text{ monomer in }\widetilde{M}}-\mathbbm{1}_{v \text{ monomer in }M} \right) \colon \] 
    \begin{enumerate}
        \item If $Z^L(v,v)-x(v) >0$, then $v$ can never be a monomer in $M$, so the contribution of $v$ to the difference of sums is either $0$ if it is not a monomer in $\widetilde{M}$, or positive if it is.
        \item If $Z^L(v,v)-x(v)=0$, then regardless of the status of $v$ in either $M$ or $\widetilde{M}$, the contribution to the difference of sums is always zero.
        \item If $Z^L(v,v)-x(v)<0$, then $v$ is always a monomer in $M$, so that the contribution to the sums is either $0$ if it is a monomer in $\widetilde{M}$, or positive if it is not.
    \end{enumerate}
    In every case, the contribution from each vertex $v$ is positive or zero, so the sum $\Sigma$ is positive or zero, hence
    \[ \mathrm{w}(G,w,x,M) \geq \mathrm{w}(G,w,x,\widetilde{M}) + \frac{\Sigma}{2|V(G)|} \geq \mathrm{w}(G,w,x,\widetilde{M}).  \]
    
\end{proof}

\begin{remark}
    Proposition~\ref{prop:finitegraphintermediate1}  does not require the graph to be bipartite, as long as such a neighbour function $n: V(G) \to V(G)$  can be constructed.
    The issue in graphs with {\em odd cycles} is that such a function may simply not exist. See Appendix E for an example.
\end{remark}

\section{The general (possibly infinite) bipartite graph case}\label{sec:infinitecorrespondence}
In this section we execute the steps (S2), (S3) and (S4) in full generality. 
Throughout this section, let $S$ be drawn uniformly from $\{-,+\}$, and independent of all other random variables that will be defined in the future. Let $(\mathbb{G},w,x,o)$ be a  (not necessarily finite) unimodular bipartite weighted rooted graph and $(\mathbb{T}_{\mathbb{G}},w_{\mathbb{G}},x_{\mathbb{G}},o)$ be its weighted universal cover.

We will first show that $\mathbf{Z}_S$ constructs the unique optimal unimodular monomer-dimer configuration on $(\mathbb{G},w,x,o)$. Under the convexity assumption on the weight support, we will then enhance this uniqueness to an almost sure uniqueness of the family of messages verifying Recursion~\eqref{eq:Zrecursion} on $(\mathbb{T}_{\mathbb{G}},w_{\mathbb{G}},x_{\mathbb{G}},o)$, which will be enough to conclude that the ground state is almost surely unique.

Define $\mathbf{Z}_{S}[\mathbb{T}_{\mathbb{G}},o]$ on $(\mathbb{T}_{\mathbb{G}},w_{\mathbb{G}},x_{\mathbb{G}},o)$. Due to the bipartiteness of $\mathbb{G}$ and Corollary~\ref{coro:rootchange}, we know that each $\mathbf{Z}_+[\mathbb{T}_{\mathbb{G}},o]$ and $\mathbf{Z}_-[\mathbb{T}_{\mathbb{G}},o]$ are invariant over the class of each edge of $G$ in $\mathbb{T}_{\mathbb{G}}$ and hence give rise to two families $\mathbf{Z}_+[o]$ and $\mathbf{Z}_-[o]$ in $\mathbb{G}$. Furthermore, thanks to Proposition~\ref{prop:rootchange}, this construction has the same values when rooting at some $o'$ at even distance from $o$ and flips between plus and minus when rooting at some $o'$ at odd distance from o. We will thus shorten the notation to $\mathbf{Z}_+$ and $\mathbf{Z}_-$ which are implicitly rooted at $o$. Recall $\perfV$ from Definition~\ref{def:performance}.
    Our main objective is then the following:
\begin{prop}\label{prop:optimalitybipartite}
    The monomer-dimer configuration corresponding to messages $\mathbf{Z}_S$ is the unique maximiser $\perfV$ among all random monomer-dimer configurations $\mathbb{MD}$ on $(\mathbb{G},w,x,o)$. To be precise, almost surely, for every $v \in V(\mathbb{G})$, one has that either
    \begin{align*}
        &\max_{u \sim v} \left(w(v,u)-Z_S(v,u) \right) < x(v) && \text{ or} \\
         \exists!\ u^{\star} \sim v, &\max_{u \sim v}\left( w(v,u)-Z_S(v,u)\right)= w(v,u^\star)-Z_S(v,u^\star) > x(v).
    \end{align*}
    In the first case, take $v$ to be a monomer. In the second case, take $\{v,u^\star\}$ to be a dimer to form $\mathbb{MD}_S$. Then for every monomer dimer configuration $\mathbb{MD}$ rendering $(\mathbb{G},w,x,o,\mathbb{MD})$ {\em unimodular}, one has 
    \[ \perfV(\mathbb{G},w,x,o,\mathbb{MD}_S) \geq \perfV(\mathbb{G},w,x,o,\mathbb{MD})  \]
    with equality if and only if $\mathbb{MD}_S=\mathbb{MD}$ almost surely.
    \end{prop}

Note that Corollary~\ref{coro:unimod} already implies that $\mathbf{Z}_S[o]$ gives rise to a unimodular object on $(\mathbb{G},w,x,o)$.
 The proof of this statement is substantially similar to that of Proposition~\ref{prop:finitegraphintermediate1}, with finite sums replaced by expectations and the vertex bijections replaced with mass transport. Some technical limitations must nevertheless be overcome due to the graph being infinite.  It will thus be useful for the reader to have the proof of Proposition~\ref{prop:finitegraphintermediate1} in mind before embarking on this one. 
For readability, we will split Proposition~\ref{prop:optimalitybipartite} into two separate sub-propositions in Section~\ref{sec:optimality}: one for the well-posedness of the monomer-dimer configuration corresponding to $\mathbf{Z}_S$; the other for the optimality claim. We defer the uniqueness claim to Section~\ref{sec:uniqueness}. We will also enrich the optimality proposition enough with the intermediary step required to prove uniqueness.

\subsection{Optimality of the ferromagnetic messages on bipartite graphs}\label{sec:optimality}
    The goal of this subsection is thus to show the following two propositions.
\begin{prop}\label{prop:optimalitybipartite1}
    Almost surely, for every $v \in V(\mathbb{G})$, one either has
    \begin{align*}
        &(i) &&\max_{u \sim v} w(v,u)-Z_S(v,u) < x(v) &&& \text{ or} \\
        &(ii) \quad \exists! u^{\star} \sim v, &&\max_{u \sim v} w(v,u)-Z_S(v,u)= w(v,u^\star)-Z_S(v,u^\star)>x(v).
    \end{align*}
    Furthermore, by defining the neighbour function $n_S \colon V(\mathbb{G}) \to V(\mathbb{G})$ as $n_S(v)=v$ in case $(i)$ and $n_S(v)=\argmax_{u \sim v} \left(w(v,u)-Z_S(v,u)\right)$ in the other case $(ii)$, $n_S$ is an involution on $V(\mathbb{G})$ and thus defines the monomer-dimer configuration $\mathbb{MD}_S$ associated with $\mathbf{Z}_S$. 
\end{prop}

\begin{prop}\label{prop:optimalitybipartite2}
    The monomer-dimer configuration $\mathbb{MD}_S$ is an optimiser of $\perfV$. Furthermore, let $(\mathbb{G},w,x,o,\mathbb{MD})$ be any optimiser of $\perfV$. Since $\mathbb{MD}_S$ is constructed measurably as a function of $(\mathbb{G},w,x,o)$ and $S$, this naturally forms a coupling $(\mathbb{G},w,x,o,\mathbb{MD},\mathbb{MD}_S)$. Let $n$ be the corresponding neighbour function coming from $\mathbb{MD}$. 
    Define $n_S^2$ to be the map $V(\mathbb{G}) \to \mathcal{P}(V(\mathbb{G}))$ that maps $v$ to 
    \begin{align*}
    &\argmax_{u \sim v, u \neq n_S(v)} \left(w(v,u)-Z_S(v,u) \right) && \text{if} \max_{u \sim v, u \neq n_S(v)} \left(w(v,u)-Z_S(v,u) \right)>x(v),\\ &\{v\} \cup \{u \sim v, w(v,u)-Z_S(v,u)=x(v) \} &&\text{ otherwise}.
    \end{align*}
    Then almost surely, one has the following two alternatives at the root:
    \begin{align*}
        n(o)=n_S(o) \quad  \text{ or } \quad n(o) \in n_S^2(o).
    \end{align*}
    Moreover, the monomer sets of $\mathbb{MD}$ and $\mathbb{MD}_S$ are almost surely equal.
\end{prop}
The extra condition essentially states that any other optimal monomer-dimer configuration must either follow the \lq\lq maximum rule\rq\rq\ of $\mathbf{Z}_S$ or follow the \lq\lq second maximum rule\rq\rq\  of $\mathbf{Z}_S$. The statement is a bit technical because we only show uniqueness of the neighbour achieving the maximum and not of the neighbours achieving the second largest value in Proposition~\ref{prop:optimalitybipartite1}. We choose not to add another technical lemma to establish the absence of ties of the second maximiser as it is not required in the proof.
\begin{proof}[Proof of Proposition~\ref{prop:optimalitybipartite1}]
    Once again, we extend the messages $\mathbf{Z}_S$ on $(\mathbb{G},w,x,o)$   by setting, for all $v \in V(\mathbb{G})$: 
    \begin{align*}
        Z^L_S(v,v)&:= \max_{u \sim v} (w(v,u)-Z_{S}(v,u)) ,\\
        w^L_S(v,v)&:= x(v)+Z_S^L(v,v).
    \end{align*}
We keep the values of $Z^L_S=Z_S$ and $w^L_S=w$ on $\overset{\rightarrow}{E}(\mathbb{G})$ and $E(\mathbb{G})$, extend the graph $\mathbb{G}$ to the loopy graph $\mathbb{G}^L$ by adding the loops $\{v,v\}$ for each $v \in V(\mathbb{G})$ and denote by $ u \sim_L v$ to mean $\{u,v\} \in E(\mathbb{G})$ or $u=v$.
The loopy messages then verify the loopy recursion
\begin{equation}\label{eq:Zsrecursion}
    Z_S^L(u,v)=\max_{\substack{u' \sim_L v \\ u' \neq u}} \left( w_S^L(v,u')-Z_S^L(v,u') \right).
\end{equation}

Our first task is to show that for any $v \in V(\mathbb{G})$, the set
\[ \argmax_{u \sim_L v} (w^L_S(v,u)-Z^L_S(v,u))   \]
is almost surely reduced to a single element so that the map $n_S: v \mapsto \argmax_{u \sim_L v} (w^L_S(v,u)-Z^L_S(v,u))$ is well defined.

\begin{lemma}\label{lem:notiesbipartite}
    Almost surely, for every $v \in V(\mathbb{G})$, there exists a unique $u^{\star} \sim_L v$ such that for every $u' \sim_L v$ with $u' \neq u^\star$, we have
    \[ w_S^L(v,u^{\star})-Z_S^L(v,u^{\star}) > w_S^L(v,u')-Z_S^L(v,u') .    \]
\end{lemma}

\begin{proof}[Proof of Lemma~\ref{lem:notiesbipartite}]
    A mirror proof of the finite case from Section~\ref{sec:finitecorrespondence} could be used to rule out the case where two $u^\star_1, u^\star_2$ are tied with finite evaluation paths. One could then finish by arguing that infinite evaluation paths cannot occur. We will, however, proceed differently using finite approximations.

    By unimodularity, it suffices to show that there are no ties around the root. We thus aim to establish that
    \begin{equation}\label{eq:notiesroot}
    \mathbb{P} \left( \Big|\argmax_{u \sim_L o} \left(w_S^L(o,u)-Z_S^L(o,u) \right)\Big| \geq 2 \right)=0.
    \end{equation}

    As announced, we will prove a uniform bound only depending on the weight distributions $\omega,\xi$ on the finite approximations, then pass this bound to the limit. 
    We first rewrite this event as a criterion on edges instead of vertices. Notice that two edges $\{o,u_1\}$ and $\{o,u_2\}$ being tied at the maximum around $o$ induces that $Z_S^L(u_1,o)=w_S^L(o,u_2)-Z_S^L(o,u_2)$ and $Z_S^L(u_2,o)=w_S^L(o,u_1)-Z_S^L(o,u_1)$. One must thus have 
    \begin{equation*}    Z_S^L(o,u_1)+Z_S^L(u_1,o)=w_S^L(o,u_1) \quad \text{ and } \quad Z_S^L(o,u_2)+Z_S^L(u_2,o)=w_S^L(o,u_2).
    \end{equation*}
    We will thus aim to bound the probability that the gap between $Z_S^L(u,v)+Z_S^L(v,u)$ and $w(u,v)$ is less than some $\eps$ instead.
    \begin{lemma}\label{lem:tieboundfinite}
        Let $(G,o)$ be a bipartite rooted graph. Draw i.i.d. weights $w$ and $x$ on edges and vertices according to $\omega$ and $\xi$, respectively. For $\eps>0$, define the modulus of continuity of $\omega$ as
        \[ Q_\omega(\eps)= \sup_{x \in \mathbb{R}} \mathbb{P}_{W \sim \omega}\left(  W \in [x,x+\eps]  \right). \]
        Then we have the uniform anticoncentration bound, valid for any edge $\{u,v\} \in E(G)$:
        \begin{equation}\label{eq:tieboundfinite}
            \mathbb{P}\left( \big|w(u,v)-Z_S(u,v)-Z_S(v,u) \big| \leq \eps \right) \leq  2 Q_\omega(2\eps).
        \end{equation}
    \end{lemma}
    \begin{proof}[Proof of Lemma~\ref{lem:tieboundfinite}]
        Let us refer to the interpretation of the quantities $Z_S(u,v)+Z_S(v,u)$ in the case where $G$ is a tree. In this case, one has that $Z_S(u,v)$ and $Z_S(v,u)$ are completely independent of $w(u,v)$, so the inequality can be immediately deduced. 

        If $G$ is no longer a tree, the weight $w(u,v)$ will be infinitely repeated in the universal cover, so $Z_S(u,v)$ and $Z_S(v,u)$ are no longer independent of $(u,v)$. Nevertheless, we affirm that conditioning on all other weights of the graph except $w(u,v)$ turns the condition 
        \[ |Z_S(u,v)+Z_S(v,u)- w(u,v)| \leq \eps\]
        into two intervals of length at most $2\eps$ on $w(u,v)$. We will first prove that this holds on finite graphs, then pass it to the infinite limit through Proposition~\ref{prop:finiteapproximations}. 
        By fixing all other weights in $G$ except $w(u,v)$, there is an induced map $w(u,v) \mapsto \mathbf{Z}_S(u,v)$. To simplify notations, we will write $t\in \mathbb{R}$ and $Z_{S,t}(u,v):= Z_S(u,v)$ under $w(u,v)=t$ and $Z_{S,t}(v,u):=Z_S(v,u)$ under $w(u,v)=t$.
        The intuition that we already explored in the previous section is that messages in a finite graph cannot go through loopy evaluations (see the proof of Lemma~\ref{lem:finitenoties} in the Appendix). One still needs to be precise with modifications as $t$ varies. 
        The simple idea is that the effect of $t$ on the optimum matching (not messages) is binary. On a finite graph, modifying $t$ from $-\infty$ to $+\infty$ induces a single threshold $\eta$ below which $(u,v)$ is unmatched, and above which $(u,v)$ is matched. We assert that modifying $t$ below $\eta$ and above $\eta$ has no effect on $Z_{S,t}(u,v), Z_{S,t}(v,u)$, with a potential jump at $\eta$ that does not matter.

        We know by Lemma~\ref{lem:finitenoties} and Proposition~\ref{prop:finitegraphintermediate1} that, since the optimum monomer-dimer configuration is unique, the optimum configuration is uniquely defined by a well-defined neighbour function that assigns \[\argmax_{u \sim_L v} \left( w_S^L(v,u)-Z_S^L(v,u)\right).\]
        Now, the evaluation of $Z_{S,t}(u,v)$ would return to $\{u,v\}$ either through $u$ or $v$.
        \begin{enumerate}
            \item If it returns through $u$, then this creates an alternating sum of weights that evaluates to zero (see the proof of Lemma~\ref{lem:finitenoties}), which cannot happen as the weights are i.i.d. and continuous.
            \item If it returns through $v$, then following the decisions of the optimum configuration through the message criterion leads to a tie around $v$, which cannot happen.
        \end{enumerate}
        However, it remains possible that the value of $t$ can modify which path is selected, by influencing the values of the messages along the path. To exclude this, consider the cases $t<\eta$ or $t>\eta$ so that the corresponding decision on the finite graph does not depend on the value of $t$.
        By the correspondence in finite graphs between optimal monomer-dimer configurations and messages, we know that:
        \begin{enumerate}
            \item If $t < \eta$, then $Z_{S,t}(u,v)$ evaluates to the maximum around $v$, entirely determined by the optimal configuration.
            \item If $t >\eta$, then $Z_{S,t}(u,v)$ evaluates to the second maximum around $v$, which a priori is not determined by the optimal configuration alone. 
        \end{enumerate}
        This claim allows us to deduce that at least \lq\lq half\rq\rq\ the decisions of the evaluations are completely fixed by the stationarity of the optimal configuration. Let $n$ be the neighbour function corresponding to the unique optimal monomer-dimer configuration. The previous remark allows us to notice that the second maximum value around some matched vertex $v^*$, defined as $U_{S,t}^{[2]}(v^*):=Z_{S,t}(n(v^*),v^*)$, simplifies into a recursion that only depends on the family $U_{S,t}$. By repeating the recursion twice, one obtains that $U^{[2]}_{S,t}(v^*)$ is equal to
        \[  \max\bigg(x(v^*), \max_{\substack{u' \sim v^* \\ n(u')=u'}  } \left( w(v^*,u')-x(u')\right), \max_{ \substack{ u' \sim v^* \\ n(u') \neq u' \\ u' \neq n(v^*) }} \left( w(v^*,u')- w(u',n(u'))+U_{S,t}^{[2]}(n(u')) \right)  \bigg). \]
        Starting either at $u$ or $v$, this expression is entirely determined by the matching, and cannot evaluate into a loop for the same reason as the messages. This recursion must thus almost surely terminate at some value where $U_{s,t}^{[2]}$ evaluates to a monomer. It thus only depends on weights excluding $t$, establishing the lack of dependency. Note that this also deciphers the dependency at $\eta$, where the evaluation of $Z_{S,\eta}(u,v)$ and $Z_{S,\eta}(v,u)$ flips between first-best and second-best options around $u$ and $v$, but we do not need such precision.
        As such, the value of $Z_{S,t}(u,v)$ and $Z_{S,t}(v,u)$ can be inferred purely from simple paths starting from $u$ or $v$ that do not go through $\{u,v\}$ and the knowledge of the optimal neighbour function $n$, and thus only depends on whether $t < \eta$ or $t> \eta$.
        In either case, the evaluation path does not depend on $\{u,v\}$. Thus, this shows that the only change of $Z_{S,t}(u,v)$ and $Z_{S,t}(v,u)$ can occur at $t=\eta$.
        As a conclusion, the set
        \[ \bigg\{t\in \mathbb{R}: \Big|t-Z_{S,t}(u,v)-Z_{S,t}(v,u)\Big|\leq \varepsilon  \bigg\}\] 
        is thus the union of two intervals of individual length at most $2\eps$, one below $\eta$ and another above $\eta$, establishing the lemma on finite graphs.
        Since this bound is uniform on any arbitrary finite graph, passing it to the limit through Proposition~\ref{prop:finiteapproximations} yields the result in full generality.
    \end{proof}
    To finish the proof of Lemma~\ref{lem:notiesbipartite}, in fact to prove \eqref{eq:notiesroot},  we observe that the event \[\left\{\Big|\argmax_{u \sim_L o} \left(w_S^L(o,u)-Z_S^L(o,u)\right) \Big| \geq 2 \right\}\] implies that there is at least one (non-loopy) edge $u \sim o$ so that $Z_S(o,u)+Z_S(u,o)=w(o,u)$. Using union bound over all the neighbours of $o$, we have that
    \begin{align*}
        &\mathbb{P}\left(  \Big|\argmax_{u \sim_L o} w_S^L(o,u)-Z_S^L(o,u) \Big| \geq 2  \right) \leq \mathbb{P}\left( \bigcup_{u \sim o} \Big\{ w(o,u)=Z_S(o,u)+Z_S(u,o)\Big\}\right) \\
        &\leq \mathbb{P}\left( \bigcup_{u \sim o} \bigcap_{k > 0} \left\{ \big|w(o,u)-Z_S(o,u)-Z_S(u,o)\big|\leq \frac{1}{k}\right\}\right) \ \leq 2 \mathbb{E} [\deg(o)]\ \lim_{k \to \infty} Q_{\omega}(2/k)
        = 0.
    \end{align*}
\end{proof}
Lemma~\ref{lem:notiesbipartite} thus implies that the neighbour function 
\[n \colon v \mapsto \argmax_{u \sim v} \left( w_S^L(v,u)-Z_S^L(v,u) \right)  \] is well defined. To show that it defines a monomer-dimer configuration, it remains to show that it is an involution.
This can be seen by writing out the inequalities and seeing that the dimer and monomer sets correspond to 
\[ \bigg\{ \{u,v\} \in E^L(\mathbb{G}), w_S^L(u,v)>Z_S^L(u,v)+Z_S^L(v,u) \bigg\} .  \]
Indeed, one has \[Z_S^L(n(v),v)=\max_{u \sim_L v, u\ \neq n(v)} \left(w_S^L(v,u)-Z_S^L(v,u)\right) < w_S^L(v,n(v))-Z_S^L(v,n(v))\] since the true (unique, by Lemma~\ref{lem:notiesbipartite}) maximiser is achieved by $(v,n(v))$. This condition, being symmetrical, guarantees that $n$ is a well-defined involutive map on $V(\mathbb{G})$, completing the proof of Proposition~\ref{prop:optimalitybipartite1}.
\end{proof}

We can now move on to Proposition~\ref{prop:optimalitybipartite2}. The main body of this proof follows the spirit of Aldous' original paper \cite{aldous2000zeta2} in the dense regime, and is readapted in sparse trees in \cite{enriquez2024optimalunimodularmatching}. If both of those proofs were settled in trees, the main, perhaps surprising, observation is that the middle body of the proof in both cases does not require the graph to be a tree but follows purely from algebraic and unimodular considerations. In fact, we carried out the finite graph version of this proof in the proof of Proposition~\ref{prop:finitegraphintermediate1}. The main difference in the infinite graph case will be that finite averaged sums will be replaced by expectations, and bijection steps will be handled through unimodularity.
Nonetheless, we will have to significantly adapt the final step of \cite{aldous2000zeta2,enriquez2024optimalunimodularmatching} to establish uniqueness, as we do not enjoy independence between branches as we did in PWIT or UBGW trees.

\begin{proof}[Proof of Proposition~\ref{prop:optimalitybipartite2}]
    Assume that $n_S(o) \neq n(o)$. 
    By the loopy recursion, we have that:
    \[ Z_S^L( n ( n_S(o),n_S(o))=\max_{\substack{u ' \sim_L n(o) \\ u' \neq n(n_S(o))}} \left(w^L_S(n_S(o),u')-Z_S^L(n_S(o),u')\right). \]
    And by definition of the neighbour function $n_S$, one has that
    \[ o=\max_{u' \sim_L v} \left( w_S^L(n_S(o),u')-Z_S^L(n_s(o),u')\right).\]
    Naturally, both the neighbour functions $n$ and $n_S$ are involutions. So that the condition $n_S(o)\neq n(o)$ implies that $n(n_S(o)) \neq o$, so the $u'\neq n(n_S(o))$ condition did not remove the true maximum, leading to
    \begin{equation}\label{eq:optimalitybipartiteformula}
    Z_S^L(n(n_S(o)),n_S(o))=w_S^L(n_S(o),o)-Z_S^L(n_S(o),o) .
    \end{equation}
    Next, Recursion~\eqref{eq:Zsrecursion} yields
    \begin{equation}\label{eq:optimalitybipartiteinequality}
    Z_S^L(n_S(o),o)=\max_{\substack{u' \sim_L o \\ u' \neq n_S(o)}} \left( w_S^L(o,u')-Z_S^L(o,u') \right) \geq w^L(o,n(o))-Z_S^L(o,n(o))  .
    \end{equation}
    Since $n_S(o)$ is the maximiser of this expression, this inequality is an equality if and only if $n(o)$ achieves the second largest value among \[ \{ w_S^L(o,u')-Z_S^L(o,u'): u' \sim_L o \} . \]
    Combining \eqref{eq:optimalitybipartiteformula} and \eqref{eq:optimalitybipartiteinequality} gives
    \begin{equation}\label{eq:optimalitybipartiteperfS}
        \begin{aligned}w_S^L(n_S(o),o)&=Z_S^L(n_S(o),o)+Z_S^L(n(n_S(o)),n_S(o)) \\
        &\geq w_S^L(o,n(o))-Z_S^L(o,n(o))+Z_S^L(n(n_S(o)),n_S(o)).
        \end{aligned}
    \end{equation}
    We deduced this equation under the assumption that $n_S(o)\neq n(o)$. However, this inequality is also verified if $n_S(o)=o$ since both sides simply evaluate to $w_S^L(n_S(o),o)=w_S^L(o,n(o))$, it is thus unconditionally true.
    In a finite graph, one could just sum over Equation~\eqref{eq:optimalitybipartiteperfS} and use that $n$ and $n_S$ are both bijections. Here, we will use unimodularity instead to establish that $Z_S^L(o,n(o))$ and $Z_S^L(n(n_S(o),n_S(o))$ both have the same law, then take expectation to obtain
    \begin{equation}\label{eq:perfSoptimal}
        \mathbb{E}\left[w_S^L(n_S(o),o))\right] \geq \mathbb{E} \left[ w_S^L(o,n(o)) \right]
    \end{equation}
    with equality implying that almost surely, $n_S(o)=o$ or $n(o)$  achieves the second largest value among \[ \{ w_S^L(o,u')-Z_S^L(o,u'): u' \sim_L o \}. \]
    Note that this alone would not establish Proposition~\ref{prop:optimalitybipartite2}, as we are not taking weights with respect to the original weights in the graph. 
    We will thus proceed with the following lemma. 
    \begin{lemma}\label{lem:rerootlaw}
        The two random variables $Z_S^L(o,n(o))$ and $Z_S^L(n(n_S(o),n_S(o))$ have the same law.
    \end{lemma}
    \begin{proof}[Proof of Lemma~\ref{lem:rerootlaw}.]
        Since $(\mathbb{G},w,x,o,\mathbb{MD})$ is unimodular, one can follow the proof of Corollary~\ref{coro:unimod} to obtain that $(\mathbb{G},w,x,o,\mathbb{MD},\mathbf{Z}_S)$ is unimodular.
        Since $\mathbf{Z}_S^L$ is defined measurably and in invariant fashion  from $(\mathbb{G},w,x,\mathbf{Z}_S)$ without modifying the vertex set, we have that $(\mathbb{G},w,x,o,\mathbb{MD},\mathbf{Z}_S^L)$ is unimodular.
        We will prove the equality in probability 
\begin{align}\label{eq:mass-transport-goal}
    \mathbb{P}\left( Z_S^L(o,n(o)) \in B  \right)=\mathbb{P}\left( Z_S^L(n(n_S(o)),n_S(o)) \in B  \right)
 \end{align}    
        by taking appropriate mass-transport functions.
        First, define the transport function (where $a,b$ designate the two distinguished vertices) 
        \[f(G,w,x,M,Z,a,b)= \mathbbm{1}_{Z(a,b) \in B,b=n(a)}. \]
        On one hand:
        \begin{align*}
         \mathbb{E}\left[ \sum_{v \in V(\mathbb{G})} f(\mathbb{G},w,x,\mathbb{MD},\mathbf{Z}_S^L,o,v)
         \right] &= \mathbb{E}\left[ \sum_{v \colon v = n(o)} \mathbbm{1}_{Z_S^L(o,v) \in B} \right]=\mathbb{P}\left(Z_S^L\left((o,n(o) \right) \in B \right).
        \end{align*}
    On the other hand:
    \begin{align*}
         \mathbb{E}\left[ \sum_{v \in V(\mathbb{G})} f(\mathbb{G},w,x,\mathbb{MD},\mathbf{Z}_S^L,v,o)
         \right] &= \mathbb{E}\left[ \sum_{v \colon n(v) = o} \mathbbm{1}_{Z_S^L(v,o) \in B} \right]=\mathbb{P}\left(Z_S^L\left(n(o),o\right) \in B \right).
        \end{align*}
    Applying mass-transport to $f$ thus gives
       \begin{align}\label{eq:mass-transportf}
       \mathbb{P}\left( Z_S^L(o,n(o)) \in B\right)=\mathbb{P}\left( Z_S^L(n(o),o) \in B\right).  
    \end{align}
    Define another mass-transport function
    \[\tilde{f}(G,w,x,M,Z,a,b)=\mathbbm{1}_{Z(n(a),a) \in B,b=n_S(a)}. \]
    \begin{align*}
         \mathbb{E}\left[ \sum_{v \in V(\mathbb{G})} \tilde{f}(\mathbb{G},w,x,\mathbb{MD},\mathbf{Z}_S^L,o,v)
         \right] &= \mathbb{E}\left[ \sum_{v \colon v = n_S(o)} \mathbbm{1}_{Z_S^L(n(o),o) \in B} \right]=\mathbb{P}\left(Z_S^L(n(o),o) \in B \right).
    \end{align*}
    On the other hand:
    \begin{align*}
         &\mathbb{E}\left[ \sum_{v \in V(\mathbb{G})} \tilde{f}(\mathbb{G},w,x,\mathbb{MD},\mathbf{Z}_S^L,v,o)
         \right] = \mathbb{E}\left[ \sum_{v\colon o=n_S(v)} \mathbbm{1}_{Z_S^L(n(v),v) \in B} \right] \\ 
         =\, &\mathbb{E}\left[ \sum_{v \colon v=n_S(o)} \mathbbm{1}_{Z_S^L(n(v),v) \in B} \right] =\mathbb{P}\left(Z_S^L(n(n_S(o)),n_S(o)) \in B \right).
    \end{align*}
Applying mass-transport to $\tilde{f}$ thus gives 
      \begin{align}\label{eq:mass-transportf-tilde}
 \mathbb{P}\left(Z_S^L(n(o),o) \in B \right)=\mathbb{P}\left(Z_S^L(n(n_S(o)),n_S(o)) \in B \right).      
    \end{align} 
Combining \eqref{eq:mass-transportf} and \eqref{eq:mass-transportf-tilde} completes the required equality \eqref{eq:mass-transport-goal}.
    \end{proof}

    Next, we decompose Inequality~\eqref{eq:perfSoptimal} depending on whether the root is a monomer or a dimer for each monomer-dimer configuration. We obtain
    \begin{equation}\label{eq:perfSdecomp1}
    \begin{aligned}
        &\mathbb{E}\left[ w(o,n_S(o))\mathbbm{1}_{n_S(o) \neq o} \right] + \mathbb{E}\left[( x(o)+Z_S^L(o,o)) \mathbbm{1}_{n_S(o)=o} \right] \\
        \geq \,&\mathbb{E}\left[ w(o,n(o))\mathbbm{1}_{n(o)\neq o} \right] + \mathbb{E}\left[ (x(o)+Z_S^L(o,o))\mathbbm{1}_{o=n(o)}\right].
    \end{aligned}
    \end{equation}
    Recall that the original performance has a $\frac{1}{2}$ factor in front of dimer contributions to account for double counting from the point of view of vertices. Multiplying each side by $\frac{1}{2}$, we can rearrange Inequality~\eqref{eq:perfSdecomp1} into
    \begin{equation}\label{eq:perfSdecomp2}
    \begin{aligned}
       &\perfV(\mathbb{G},w,x,o,\mathbb{MD}_S)+ \frac{1}{2}\mathbb{E}\left[ (Z_S^L(o,o)-x(o))\mathbbm{1}_{n_S(o)=o} \right]  \\
       \geq \, &\perfV(\mathbb{G},w,x,o,\mathbb{MD}) +\frac{1}{2}\mathbb{E}\left[ (Z_S^L(o,o)-x(o))\mathbbm{1}_{n(o)=o} \right].
    \end{aligned}
    \end{equation}
    The main observation that allows us to reconnect to the proper notion of optimality is to notice that the criterion $n_S(o)=o$ is exactly equivalent to $Z_S^L(o,o) < x(o)$.
    Indeed, monomers were taken at a vertex $v$ in $\mathbb{MD}_S$ if and only if 
    \[ \max_{u \sim v} \left(w(v,u)-Z_S(v,u)\right) < x(v). \]
    We recognise the expression of $Z_S^L(o,o)$ on the left. This implies that in Inequality~\eqref{eq:perfSdecomp2}, the monomer-dimer configuration $\mathbb{MD}_S$ is actually the most penalised monomer-dimer configuration of all, as it includes all monomers $v$ such that $Z_S^L(v,v)-x(v)$ is negative. One automatically has
    \begin{equation}\label{eq:perfSdecomp3}
        \mathbb{E}\left[( Z_S^L(o,o)-x(o))\mathbbm{1}_{n_S(o)=o}   \right] \leq \mathbb{E}\left[ (Z_S^L(o,o)-x(o))\mathbbm{1}_{n(o)=o} \right]
    \end{equation}
    with equality if and only if $\mathbb{MD}$ and $\mathbb{MD}_S$ almost surely includes $o$ as a monomer at the same time.

    We can now conclude, combining Inequalities~\eqref{eq:perfSdecomp2}--\eqref{eq:perfSdecomp3} yields that 
    \[ \perfV(\mathbb{G},w,x,o,\mathbb{MD}_S) \geq \perfV(\mathbb{G},w,x,o,\mathbb{MD})  \]
    with equality implying that the equality conditions of both Inequalities~\eqref{eq:perfSoptimal} and \eqref{eq:perfSdecomp1}--\eqref{eq:perfSdecomp3}. This is precisely the equality conditions of Proposition~\ref{prop:optimalitybipartite2}.
    \end{proof}

\subsection{Uniqueness of the ferromagnetic monomer-dimer configuration on bipartite graphs}\label{sec:uniqueness}
    This subsection, as announced, is dedicated to the uniqueness component of Proposition~\ref{prop:optimalitybipartite}. As such, we will take an optimal unimodular monomer-dimer configuration $\mathbb{MD}$ on $(\mathbb{G},w,x,o)$ and measurably construct $\mathbf{Z}_S$ on top as we did in the previous section to form $(\mathbb{G},w,x,o,\mathbb{MD},\mathbb{MD}_S)$. 
    Proposition~\ref{prop:optimalitybipartite2}, combined with unimodularity, which gives that almost sure events at the root are almost sure everywhere, leads us to conclude that $\mathbb{MD}$ has almost surely the same monomer set as $\mathbb{MD}_S$, and that whenever $\mathbb{MD}$ disagrees on the remaining dimer set with $\mathbb{MD}_S$, it has to follow the choice of the second largest value $n_S^2$ instead of $n_S$.

    It remains to show that these conditions are simply too rigid without almost surely having $\mathbb{MD}=\mathbb{MD}_S$.

    Let us inspect the consequence of having $n_S(o)\neq n(o)$. This immediately implies that $o$ cannot be a monomer for neither $\mathbb{MD}_S$ nor $\mathbb{MD}$. 
    The observation, already present in \cite{aldous2000zeta2}, is that this generates an infinite alternating path between $\mathbb{MD}$ and $\mathbb{MD}_S$ passing through $o$. Recursively define $v_1=n(o), v_2= n_S(v_1), \dots$ and $v_{-1}=n_S(o), v_{-2}=n(v_{-1}), \dots$. The double path $(v_k)_{k \in \mathbb{Z}}$ forms an alternating path such that for all $k \in \mathbb{Z}$, $\{v_{2k},v_{2k+1}\}$ is a dimer in $\mathbb{MD}$, and $\{v_{2k+1},v_{2k+2}\}$ is a dimer in $\mathbb{MD}_S$.
    Since we have that $n_S(v_k) \neq n(v_k)$ for every $k \in \mathbb{Z}$, we have by the equality condition of Proposition~\ref{prop:optimalitybipartite2} that $n(v_k)\in n_S^2(v_k)$ for all $k \in \mathbb{Z}$. It would be very natural to exclude that $(v_k)_{k \in \mathbb{Z}}$ forms a finite cycle immediately, but the next argument is agnostic to that fact.
    \begin{prop}\label{prop:extremalnoalternate}
        Almost surely, there exist neither infinite paths nor finite cycles $(v_k)_{k \in \mathbb{Z}}$ in $(\mathbb{G},w,x,o,\mathbf{Z}_S)$ such that for all $k \in \mathbb{Z}$, $ n_S(v_{2k})=v_{2k-1}$, and $v_{2k+1} \in n_S^2(v_{2k}), v_{2k} \in n_S^2(v_{2k+1})$.
    \end{prop}
    In previous work (see, e.g. \cite{aldous2000zeta2,enriquez2024optimalunimodularmatching}), this step could be done through conditional independence on a tree. One would essentially use the spatial Markov property and say that two sides of a tree are conditionally independent if one fixes the weight and messages going through the edge separating the two sides. Here we do not enjoy such a luxury. As it turns out, we have not used the extremality of the messages in the proof yet (a careful inspection suggests that any procedure producing unimodular messages satisfying Recursion~\eqref{eq:Zrecursion} would have led to this point). We will use extremality in an essential way in the next proof instead of relying on conditional independence.
    
    \begin{proof}[Proof of Proposition~\ref{prop:extremalnoalternate}]
        This proof is essentially deterministic, so we will condition on the value of $(\mathbb{G},w,x,o)$ and $S$. We will treat the case where $S=-$, as the plus case will be symmetrical.
        Assume that such a path exists. We will produce another family of messages $\mathbf{Z}$ verifying Recursion~\eqref{eq:Zrecursion} on $\mathbb{G}$. This family can be lifted into $(T_{\mathbb{G}},w_{\mathbb{G}},x_{\mathbb{G}},o)$ and will contradict the extremality of $\mathbf{Z}_-$ (Equation~\eqref{eq:Zextremalbound}) by being strictly larger than $\mathbf{Z}_-$ around $o$.

        The first idea is that the gap between the first and second largest values around each vertex of $(v_k)_{k \in \mathbb{Z}}$ is constant, as it is propagated by the recursion.
        Define the second largest value around $v$ to be \[Z_-^{L,(2)}(v,v) \coloneqq \max_{ \substack{u \sim v  \\ u \neq n_-(v)}} \left( w(v,u)-Z_-(v,u)   \right) \]
        (note that, if one mirrored the definition of $Z_-^L(v,v)$, it would be more natural to consider loopy weights and messages as well. However, we already excluded the presence of monomers in the path, so we can avoid such complications) and the corresponding gap as
        \[ \alpha_-(v) :=Z_-^L(v,v)-Z_-^{L,(2)}(v,v) \geq 0. \]
        We will first establish
        \begin{equation}\label{eq:constantgap}
            \forall k \in \mathbb{Z} \, , \alpha_-(v_k)=\alpha_-(v_0).
        \end{equation}
        Fix some $k \in \mathbb{Z}$, by definition, one has:
        \[\alpha_-(v_{2k+1})= w(v_{2k+1},v_{2k+2})-Z_-(v_{2k+1},v_{2k+2}) - w(v_{2k+1},v_{2k})+Z_-(v_{2k+1},v_{2k})\]
        and similarly,
        \[ \alpha_-(v_{2k})=w(v_{2k},v_{2k-1})-Z_-(v_{2k},v_{2k-1})-w(v_{2k},v_{2k+1})+Z_-(v_{2k},v_{2k+1}). \]
        
        Evaluating $Z_-(v_{2k},v_{2k+1})$ yields $w(v_{2k+1},v_{2k+2})-Z_-(v_{2k+1},v_{2k+2})$ by definition. Similarly, evaluating $Z_-(v_{2k+1},v_{2k})$ yields $w(v_{2k},v_{2k-1})-Z_-(v_{2k},v_{2k-1})$.
        Hence 
        \begin{align*}
            \alpha_-(v_{2k+1})&=Z_-(v_{2k},v_{2k+1})-w(v_{2k+1},v_{2k})+Z_-(v_{2k+1},v_{2k}), \\
            \alpha_-(v_{2k})&=Z_-(v_{2k+1},v_{2k})-w(v_{2k},v_{2k+1})+Z_-(v_{2k},v_{2k+1}) .
        \end{align*}
        We thus recognise that $\alpha_-(v_{2k+1})=\alpha_-(v_{2k})$.

        To complete the recursion, write
        \[ \alpha_-(v_{2k-1})=w(v_{2k-1},v_{2k})-Z_-(v_{2k-1},v_{2k})-w(v_{2k-1},v_{2k-2})+Z_-(v_{2k-1},v_{2k-2}). \]
        Using similar evaluations as before, write 
        \begin{align*}
        Z_-(v_{2k},v_{2k-1})&=w(v_{2k-1},v_{2k-2})-Z_-(v_{2k-1},v_{2k-2}) ,\\
        Z_-(v_{2k-1},v_{2k}) &=w(v_{2k},w_{2k+1})-Z_-(v_{2k},v_{2k+1}).
        \end{align*}
        We can then write
        \begin{align*}
            \alpha_-(v_{2k-1})&=w(v_{2k-1},v_{2k})-Z_-(v_{2k-1},v_{2k})-Z_-(v_{2k},v_{2k-1}) \\
            \alpha_-(v_{2k})&=w(v_{2k},v_{2k-1})-Z_-(v_{2k},v_{2k-1})-Z_-(v_{2k-1},v_{2k}).\\
        \end{align*}
        We have thus obtained $\alpha_-(v_{2k-1})=\alpha_-(v_{2k})$, completing the chain
        \[ \alpha_-(v_{2k-1})=\alpha_-(v_{2k})=\alpha_-(v_{2k+1}) .\]
        Let us thus denote this common value $\gamma:=\alpha_-(v_0)$. 
        \textit{A priori}, there is no reason for $\gamma$ to be non-zero. However, we already showed in Proposition~\ref{prop:optimalitybipartite1} that there are almost surely no ties for the maximiser of values around any vertex in $(\mathbb{G},w,x,o)$. In particular, this implies that $(\mathbb{G},w,x,o)-$almost surely, one has $\alpha_-(o)>0$. We will thus assume as such in the remainder of the proof.
        An intuitive way to view $\alpha$ is the total amount of weight one is allowed to modify before potentially affecting the path. There is, however, a dual point of view that is more fruitful: it is to view $\gamma$ as how much one could locally modify the messages in the path without affecting the inner coherence of Recursion~\eqref{eq:Zrecursion} within the path. 
        \begin{figure}
            \centering
            \includegraphics[width=0.9\linewidth]{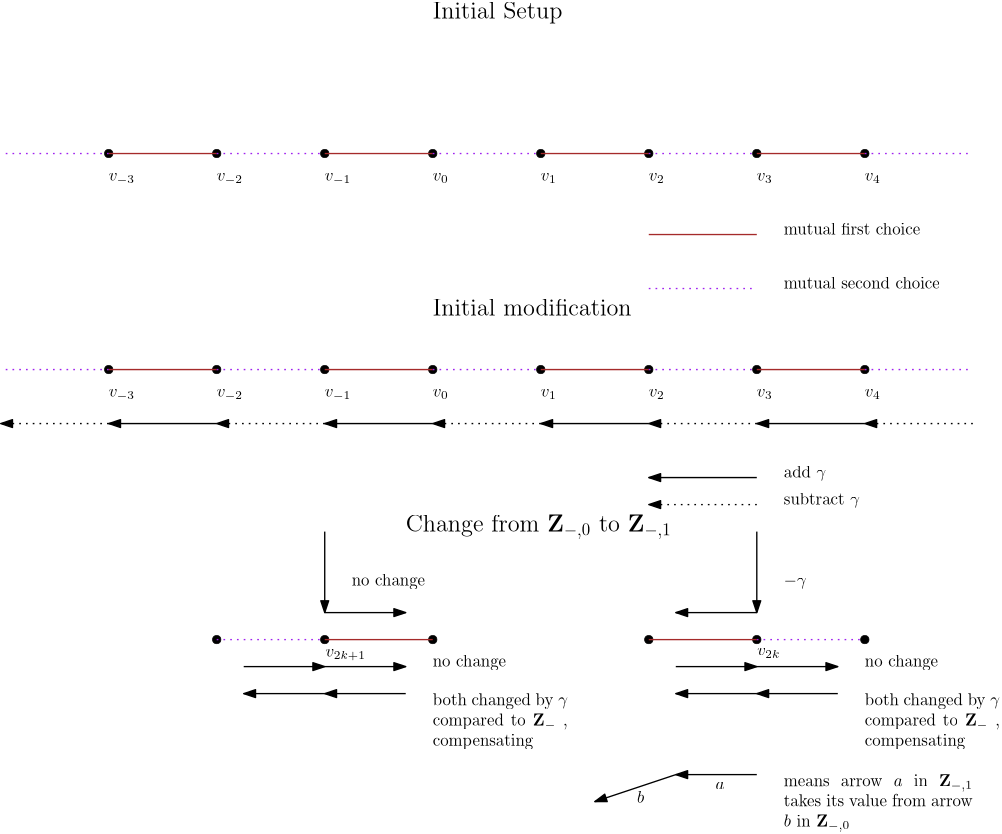}
            \caption{Illustration of the message modification and its effect through operator $\mathcal{H}_{w,x,G}$ after one step.}
            \label{fig:surgery}
        \end{figure}

        Let us define $\mathbf{Z}_{-,0}$. For all $k \in \mathbb{Z}$ set
        \begin{align*}
           &Z_{-,0}(v_{2k},v_{2k-1}) \coloneqq Z_-(v_{2k},v_{2k-1}) + \gamma, \\
            &Z_{-,0}(v_{2k+1},v_{2k}) \coloneqq Z_-(v_{2k+1},v_{2k}) - \gamma  .
        \end{align*}
        For every other directed edge, set $Z_{-,0}(u,v) \coloneqq Z_-(u,v)$.
    Essentially, one modifies by $ \pm \gamma$ the messages on the path pointing from $+\infty$ to $-\infty$, and leaves everything untouched.
    It is simple to check that $\mathbf{Z}_{-,0}$ verifies Recursion~\eqref{eq:Zrecursion} on the path, but not everywhere else. The key is to iterate the belief propagation procedure by defining the discrete process $(\mathbf{Z}_{-,t})_{ t \in \mathbb{N}_0}$ as
    \begin{equation*}
        \forall t \in \mathbb{N}, Z_{-,t}(u,v)= \max\left( x(v), \max_{\substack{u' \sim v \\ u' \neq u}} \left(w(v,u')- Z_{-,t-1}(v,u')\right)\right).
    \end{equation*}
    The inner stability within the path $(v_k)_{k \in \mathbb{Z}}$ will allow the process to converge as $t \to \infty$, and also prevent the process from producing a solution to Recursion~\eqref{eq:Zrecursion} that is smaller than $\mathbf{Z}_- + \gamma$ at $(v_0,v_{-1})$ as $t \to \infty$.
    Before we proceed with the proof of Proposition~\ref{prop:extremalnoalternate}, let us prove the following lemma, whose proof relies on the operator $\mathcal{H}_{w,x,G}$ (recalled below) introduced in Section~\ref{subsec:finiterep}.

    \begin{lemma}\label{lem:monotoneiterates}
        Write the bipartition of the vertex set of $G$ as $V(G)=V_0 \sqcup V_1$ with $o \in V_0$.
        For all directed edges $(u,v)\in \overset{\rightarrow}{E}(G)$, we have the following. 
        \begin{itemize}
            \item The process $(Z_{-,t}(u,v))_{t \in \mathbb{N}_0}$ is increasing if $u \in V_0$ and $v \in V_1$.
            \item The process $(Z_{-,t}(u,v))_{t \in \mathbb{N}_0}$ is decreasing if $u \in V_1$ and $v \in V_0$.
        \end{itemize}
    \end{lemma}
    \begin{proof}
    (A full illustration of the proof lies in Figure~\ref{fig:surgery}.) We will begin by recalling the operator $\mathcal{H}_{w,x,G}$: one can write that $\mathbf{Z}_{-,t+1}= \mathcal{H}_{w,x,G}(\mathbf{Z}_{-,t})$, where $\mathcal{H}_{w,x,G}$ is an operator on functions $\mathbf{Z}$ from $\overset{\rightarrow}{E}(G)$ to $\mathbb{R}$, such that
    \begin{equation*}
        \forall (u,v) \in \overset{\rightarrow}{E}(G), \mathcal{H}_{w,x,G}(\mathbf{Z})(u,v) = \max \left(x(v),\max_{\substack{u' \sim v \\ u' \neq u}} \left( w(v,u')-Z(v,u')\right) \right).
    \end{equation*}
    Recall the partial order $\mathbf{Z}_1 \preceq \mathbf{Z}_2$ on functions from $\overset{\rightarrow}{E} \to \mathbb{R}$ to indicate that 
    \begin{align*}
    &\forall u \in V_0, v \in V_1, \, \, Z_1(u,v) \leq Z_2(u,v) \text{ and } Z_2(v,u) \leq Z_1(v,u).
    \end{align*}
    A simple case distinction proved that $\mathcal{H}_{w,x,G}$ is an increasing function for $\preceq$ order, in the sense that if $\mathbf{Z}_1 \preceq \mathbf{Z}_2$, then $\mathcal{H}_{w,x,G}(\mathbf{Z}_1) \preceq \mathcal{H}_{w,x,G}(\mathbf{Z}_2)$.
    This allows us to deduce that if one has for any $t_0 \in \mathbb{N}_0$ that $\mathbf{Z}_{-,t_0} \preceq \mathbf{Z}_{-,t_0+1}$, then applying and iterating $\mathcal{H}_{w,x,G}$ immediately implies that it is true for all $t \geq t_0$.

    The crux of the matter is thus to establish the initial inequality $\mathbf{Z}_{-,0} \preceq \mathbf{Z}_{-,1}=\mathcal{H}_{w,x,G}(\mathbf{Z}_{-,0})$. The operator $\mathcal{H}_{w,x,G}$ does not stay below or above the identity operator for the $\preceq$ order in general. In fact, there is no reason for $\mathcal{H}_{w,x,G}(\mathbf{Z})$ to be even comparable with $\mathbf{Z}$. This is a consequence of the modification that was made (one could have chosen to modify by any $0<\delta\leq \gamma$).

    We will be precise and prove the following:
    \begin{align*}
        &Z_{-,1}(u,v_{2k})=Z_{-,0}(u,v_{2k})-\gamma &&\forall k \in \mathbb{Z}, u \neq v_{2k-1},v_{2k+1}, \\
        &Z_{-,1}=Z_{-,0} &&\text{on all other directed edges}.
    \end{align*}
    Before we embark on this proof, we have, by definition, that for all exterior edges pointing towards the path $(u,v_k)$ with $u \notin \{v_k: k \in \mathbb{Z}\}$, the recursion of $Z_-(u,v_k)$ does not exclude the true maximum value around $v_k$. Hence $Z_-(u,v_k)=w(v_k,n_S(v_k))-Z_-(v_k,n_S(v_k))$, which becomes, after specifying the parity, 
    \begin{align*}
        Z_-(u,v_{2k})&=w(v_{2k},v_{2k-1})-Z_-(v_{2k},v_{2k-1}) ,\\
        Z_-(u,v_{2k+1})&=w(v_{2k+1},v_{2k+2})-Z_-(v_{2k+1},v_{2k+2}).
    \end{align*}
\noindent    
    For the first expression, one has by definition
    \[ Z_{-,1}(u,v_{2k})=\max\left(x(v_{2k}),\ \!\max_{\substack{u' \sim v_{2k} \\ u' \neq u}} \left(  w(v_{2k},u')-Z_{-,0}(v_{2k},u') \right) \right) .
    \]
    The only message that changes in this list compared to $Z_-$ is $Z_{-,0}(v_{2k},v_{2k-1})$ that is not excluded as we chose $u \neq v_{2k-1}$. Let us denote the set of neighbours corresponding to unchanged messages by 
    \[ V_{u,2k}:= \left\{ v \in V(G) : v \sim v_{2k}, v \neq u, v \neq v_{2k+1}  \right\}. \]
    It has changed by increasing by $\gamma$, hence $
    Z_{-,1}(u,v_{2k})$ is equal to
    \begin{align*}
    &\max\left(x(v_{2k}), w(v_{2k},v_{2k-1})-Z_-(v_{2k},v_{2k-1})-\gamma,\ \!\max_{u' \in V_{u,2k}} \left(  w(v_{2k},u')-Z_{-}(v_{2k},u') \right)  \right) \\
    =&\max\left(x(v_{2k}), Z_{-}(u,v_{2k})-\gamma,\ \!\max_{u' \in V_{u,2k}} \left(  w(v_{2k},u')-Z_{-}(v_{2k},u') \right)  \right) \\
    =&\max\left(x(v_{2k}), Z_{-,0}(u,v_{2k})-\gamma,\ \!\max_{u' \in V_{u,2k}} \left(  w(v_{2k},u')-Z_{-}(v_{2k},u') \right)  \right) \\
    \end{align*}
    where the last equality comes from the fact that $u \neq v_{2k+1}$.
    Since $\gamma$ is the gap between the largest value of $w-Z_-$ around $v_{2k}$, none of the other values in the maximum can overtake $Z_-(u,v_{2k})-\gamma$ by definition, hence
    \[ Z_{-,1}(u,v_{2k})=Z_{-,0}(u,v_{2k})-\gamma. \]

    Let us turn to the other edges. On one hand, if $u=v_{2k+1}$, then the same computations apply except that the value of $Z_{-,0}(v_{2k+1},v_{2k})$ has decreased by $\gamma$, hence
    \[ Z_{-,1}(v_{2k+1},v_{2k})=Z_{-}(v_{2k+1},v_{2k})-\gamma=Z_{-,0}(v_{2k+1},v_{2k}).  \]
    On the other hand, if $u=v_{2k-1}$, then we can do an identical reasoning as previously, except the only value that has previously changed in the list compared to $Z_-$ is now excluded, so we immediately get that \[Z_{-,1}(v_{2k-1},v_{2k})=Z_-(v_{2k-1},v_{2k})=Z_{-,0}(v_{2k-1},v_{2k}).\]
    The same applies on an edge $(u,v)$ such that $v \notin \{v_k: k \in \mathbb{Z}\}$. 
    
    The final case to inspect is the case of $Z_{-,1}(u,v_{2k+1})$. As previously, we will split the cases depending on whether $u=v_{2k}$. 
    First, assume that $u \neq v_{2k}$, then
    \[ Z_{-,1}(u,v_{2k+1})=\max\left(x(v_{2+1k}),\ \!\max_{\substack{u' \sim v_{2k+1} \\ u' \neq u}} \left(  w(v_{2k+1},u')-Z_{-,0}(v_{2k+1},u') \right)  \right). 
    \]
    The only value that got modified in the list compared to $Z_-$ is $Z_{-,0}(v_{2k+1},v_{2k})=Z_-(v_{2k+1},v_{2k})-\gamma$. We will once again introduce $V_{u,2k+1}$ to be the set of neighbours corresponding to unchanged messages
    \[V_{u,2k+1} \coloneq \left\{ v \in V(G): v \sim v_{2k+1}, v \neq u, v \neq v_{2k} \right\} . \]
    With this notation, $Z_{-,1}(u,v_{2k+1})$ is hence equal to
    \begin{align*}
    &\max\left(x(v_{2k+1}), w(v_{2k+1},v_{2k})-Z_-(v_{2k+1},v_{2k})+\gamma,\  \!\max_{u' \in V_{u,2k+1}} \left(  w(v_{2k+1},u')-Z_{-}(v_{2k+1},u') \right)  \right). \\
    \end{align*}
    Now, since the largest value of $w-Z$ around $v_{2k+1}$ is achieved by $(v_{2k+1},v_{2k+2})$, we can further argue depending on whether $u= v_{2k+2}$.
    If $u \neq v_{2k+2}$, then the old maximum is still as is in the maximum, and increasing the second maximum, achieved by $(v_{2k+1},v_{2k})$, by $\gamma$ does not modify their order by definition. So the maximum evaluates to $w(v_{2k+1},v_{2k+2})-Z_-(v_{2k+1},v_{2k+2})$, which is equal to $Z_-(u,v_{2k+1})=Z_{-,0}(u,v_{2k+1})$.
    If $u= v_{2k+2}$, then the old maximum is removed from the list. However, we have only increased the second maximum from its old value, so the maximum of the list stripped of its true maximum must still be evaluated at $(v_{2k+1},v_{2k})$. Hence \[Z_{-,1}(v_{2k+2},v_{2k+1})=w(v_{2k+1},v_{2k})-Z_-(v_{2k+1},v_{2k})+\gamma.\]
    However, one has 
    \begin{align*}Z_-(v_{2k+2},v_{2k+1})&=w(v_{2k+1},v_{2k})-Z_-(v_{2k+1},v_{2k}) &&\text{by construction and}   \\ 
    Z_{-,0}(v_{2k+2},v_{2k+1})&=Z_-(v_{2k+2},v_{2k+1})+\gamma &&\text{by definition.}
    \end{align*}
    We thus indeed have
    \[ Z_{-,1}(v_{2k+2},v_{2k+1}) =Z_{-,0}(v_{2k+2},v_{2k+1}).\]
    Ultimately, one has the case where $u=v_{2k}$. The same reasoning applies except no value in the maximum has been modified compared to $Z_-$. We thus have that 
    \[Z_{-,1}(v_{2k},v_{2k+1})=Z_-(v_{2k},v_{2k+1})=Z_{-,0}(v_{2k},v_{2k+1}).\]
    As a conclusion, we have thus indeed shown that $\mathbf{Z}_{-,0} \preceq \mathbf{Z}_{-,1}=\mathcal{H}_{w,x,G}(\mathbf{Z}_{-,0})$ by giving the explicit formula of $\mathbf{Z}_{-,1}$ with respect to $\mathbf{Z}_{-,0}$. The lemma follows by iterating the monotonicity of the operator $\mathcal{H}_{w,x,G}$ for the $\preceq$ order. 
    \end{proof}

    We are now ready to conclude the proof of Proposition~\ref{prop:extremalnoalternate}. Since $\gamma>0$ and by looking at the explicit definition of $\mathbf{Z}_{-,0}$, one naturally has that $ \mathbf{Z}_- \prec \mathbf{Z}_{-,0}$. By Lemma~\ref{lem:monotoneiterates}, we have, by monotone convergence, that the family of messages 
    \[ \mathbf{Z}_{-,\infty} \coloneqq \lim_{t \to \infty} \mathbf{Z}_{-,t}  \] exists, verifies Recursion~\eqref{eq:Zrecursion} and $\mathbf{Z}_{-} \prec \mathbf{Z}_{-,0} \preceq \mathbf{Z}_{-,\infty} $.

    We have thus constructed a family $\mathbf{Z}_{-,\infty}$ of messages satisfying Recursion~\eqref{eq:Zrecursion} that is strictly larger than $\mathbf{Z}_{-}$ around $o$, contradicting the maximality of $\mathbf{Z}_-$.
    \end{proof}
    \begin{remark}
        The proof of Proposition~\ref{prop:extremalnoalternate} is in fact a purely deterministic statement. It implies that on any bipartite graph $(G,w,x,o)$ with a family of messages $\mathbf{Z}$, the following three statements cannot occur simultaneously:
        \begin{enumerate}[label=(\arabic*)]
            \item A positive gap $\alpha(v)>0$ for every vertex $v$ of $G$ .
            \item The family $\mathbf{Z}$ is maximal or minimal for the $\preceq$ order.
            \item There exists an alternating path/cycle between first mutual maximum values and second mutual maximum values.
        \end{enumerate}
        Proposition~\ref{prop:optimalitybipartite1} provides $(1)$.
        The construction of $\mathbf{Z}_S$ supplies $(2)$. Finally, Proposition~\ref{prop:optimalitybipartite2} gives $(3)$ under the condition $\mathbb{MD}\neq \mathbb{MD}_S$.
    \end{remark}
    This concludes the optimality and uniqueness proof of $\mathbb{MD}_S$ in Proposition~\ref{prop:optimalitybipartite}. The random variable $S$, drawn uniformly in $\{-,+\}$, is completely independent from $(\mathbb{G},w,x,o)$, so an immediate conclusion, by just sampling two independent $S$ and $S'$ uniformly in $\{-,+\}$, is that one must have $\mathbb{MD}_+=\mathbb{MD}_-$ almost surely.
    Note that the current optimality proof only rules out other unimodular optimal monomer-dimer configurations. To obtain almost sure uniqueness, one needs to show that $\mathbf{Z}_+=\mathbf{Z}_-$. Is it true in general that $\mathbb{MD}_+=\mathbb{MD}_-$ implies $\mathbf{Z}_+=\mathbf{Z}_-$? We do not know the answer to this question. The next subsection is dedicated to proving this statement in the case where the support of $\omega$ is convex and satisfies some minimality condition.
    A similar program when $(\mathbb{G},o)$ is a UBGW tree, where the uniqueness in distribution of the matching was used to reconstruct the uniqueness in distribution of the message variable, was carried out in Section 5 of \cite{enriquez2024optimalunimodularmatching}.
    \subsection{Equality of extremal messages in the case of convex edge-weight distributions}
    This section is dedicated to proving that $\mathbb{MD}_+=\mathbb{MD}_-$ implies $\mathbf{Z}_+=\mathbf{Z}_-$ under convex support and a minimum condition on the weight distributions. The goal is thus to establish the following.
    \begin{prop}\label{prop:Zuniqueness}
    Assume the following conditions on weight distributions $\omega,\xi$:
    \begin{enumerate}[label=(\roman*)]
        \item The support $\mathrm{supp}(\omega)$ is convex and $\omega$ has positive Lebesgue density everywhere. 
        \item For $\xi$, either assume that $\xi=\delta_x$ for some given constant $x$ or assume that the support $\mathrm{supp}(\xi)$ is convex, lower bounded and $\xi$ has positive Lebesgue density everywhere on the support.
        \item The extremities of the supports satisfy the inequality
        \[ \inf(\mathrm{supp}(\omega)) \leq  \sup( \mathrm{supp} (\xi))+\min(\mathrm{supp}(\xi)).\]
    \end{enumerate}
    Then almost surely, $\mathbf{Z}_+=\mathbf{Z}_-$.
    \end{prop}
    The idea behind the minimum condition is that we need at least one local surgery where we are guaranteed to have $Z_+=Z_-$ locally. This can be achieved around a vertex $v$ by sending $x(v) \to \max{\mathrm{supp}(\xi)}, $ and $w(v,u) \to \sup(\mathrm{supp}(\xi))+\min(\mathrm{supp}(\xi))$ for $ u \sim v$, which forces both $Z_S(u,v)$ to be equal to $x(v)$. We will then show that the differentials of $Z_+$ and $Z_-$ with respect to local weight changes can be reconstructed
    purely through $\mathbb{MD}_+$ and $\mathbb{MD}_-$ conditionally on the same weights.
    \begin{proof}[Proof of Proposition~\ref{prop:Zuniqueness}]
        
We begin by assuming that $\sup(\mathrm{supp}(\xi))<\infty$, and that $\sup(\mathrm{supp}(\xi))+\min(\mathrm{supp}(\xi))$ belongs to $\mathrm{supp}(\omega$). We will explain the simple adaptations at the end of the proof. 
        Let $v \in V(\mathbb{G})$. For two parameters $(s,t) \in [0,1]$, consider $\tilde{x}[s,t],\tilde{w}[s,t]$ to be announced modifications of $x,w$ so that 
        \begin{align*}
        &\tilde{x}[s,t](v)= (1-s) x(v) + s\max(\mathrm{supp}(\xi)), \\
        &\tilde{x}[s,t](u)=x(u)  &&\text{if } u \neq v,  \\
        &\tilde{w}[s,t](v,u)=(1-t)w(v,u)+t \big( \max(\mathrm{supp}(\xi))+\min(\mathrm{supp}(\xi))\big) &&\text{for } u \sim v , \\
        &\tilde{w}[s,t](v,u)=w(v,u) &&\text{otherwise}.
        \end{align*}
        Let $\mathbf{Z}_+[s,t]$ and $\mathbf{Z}_-[s,t]$ to be the corresponding extremal messages computed with weights $\tilde{x}[s,t]$ and $ \tilde{w}[s,t]$. By hypothesis, for all $(s,t) \in [0,1)^2$, the distribution of $\tilde{w}[s,t]$ and $\tilde{x}[s,t]$ are absolutely continuous with respect to $(w,x)$, so $\mathbf{Z}_{+}[s,t]$ and $\mathbf{Z}_-[s,t]$ are also absolutely continuous with respect to $\mathbf{Z}_+$ and $\mathbf{Z}_-$.
        We deduce, from Proposition~\ref{prop:optimalitybipartite}, that for almost all $(s,t)\in [0,1)^2$, one has that the corresponding matching decisions $\mathbb{MD}_+[s,t]$ and $\mathbb{MD}_-[s,t]$ of $\mathbf{Z}_+[s,t]$ and $\mathbf{Z}_-[s,t]$ agrees. Write $n_{\pm}[s,t]$ to be the corresponding neighbour function of $\mathbb{MD}_{\pm}[s,t]$. Set, for $\sigma \in \{-,+\}$, the quantity
        \[ U_\sigma(v) \coloneqq \max \left( x(v),\  \max_{u \sim v} \left( w(v,u)-Z_\sigma(v,u)\right)\right)= \max \left(x(v),Z_\sigma^L(v,v)\right) . \]
        Similarly, set $U_\sigma[s,t]$ to be the same quantity computed with $\tilde{x}$ and $\tilde{w}$. Our main claim is that the partial derivatives of $U_\sigma[s,t](v)$ with respect to $s$ and $t$ can be simply expressed as a measurable function of $\mathbb{MD}_{\sigma}[s,t]$.
        \begin{claim}
            If $\mathbb{G}$ is finite, for almost all $(s,t) \in [0,1]²$ we have the following.
            \begin{align*}
                 \frac{\partial U_{\sigma}[s,t](v)}{\partial s} &= \bigg(\max(\mathrm{supp}(\xi))-x(v) \bigg)\mathbbm{1}_{n_{\sigma}[s,t](v)=v}.  \\
                 \frac{\partial U_{\sigma}[s,t](v)}{\partial t} &= \bigg(\max(\mathrm{supp}(\xi))+\min(\mathrm{supp}(\xi))  -w\big(v,n_{\sigma}[s,t](v)\big)\bigg)\mathbbm{1}_{n_{\sigma}[s,t](v) \neq v}. \\
                 U_{\sigma}(1,1)&= \max(\mathrm{supp}(\xi)).
            \end{align*}
        \end{claim}
        Note that the implicit assertion is that whenever $v$ is matched, we have
        \[  \frac{\partial Z_\sigma[s,t](v,n_{\sigma}[s,t](v))}{\partial t}=0.\] 
        The reason behind this is that the evaluation path of the winning neighbour $Z_{\sigma}(v,n_{\sigma}(v))$ can never loop back to $v$, or this finite even cycle forms an alternating path with balanced weight, which never happens for i.i.d. chosen weights. This is almost surely true for finite evaluations. One would be tempted to pass this through approximations to deduce that we can lift the finiteness requirement on $\mathbb{G}$, but we do not need to be so precise.
        Recall the finite approximations $\mathbb{G}_{\sigma,H}$ given by Proposition~\ref{prop:finiteapproximations}.
        Define $\mathbf{U}_{\sigma,H}$ to be the mirroring quantity defined on $\mathbb{G}_{\sigma,H}$. Similarly extend the $[s,t]$ surgeries on $\mathbf{Z}_{+,H}^{\mathrm{approx}}, \mathbf{Z}_{-,H}^{\mathrm{approx}}, \mathbf{U}_{+,H}, \mathbf{U}_{-,H}, n_{+,H}, n_{-,H}$. The convergence, which was a deterministic statement, extends to each of these at almost all values of $[s,t]$.  We would like to apply the fundamental theorem of calculus to obtain that one has almost surely, for all $H \in \mathbb{N}$,
        \begin{equation}\label{eq:finitepotentialintegral}
        \begin{aligned}
            U_{\sigma,H}(v)&=U_{\sigma,H}[0,0](v)= U_{\sigma,H}[1,1](v)-\int_{0}^1\left( \frac{\partial U_{\sigma,H}[y,y](v)}{\partial s}+\frac{\partial U_{\sigma,H}[y,y](v)}{\partial t}\right) \mathrm{d}y \\
            &=\max(\mathrm{supp}(\xi))-\int_{0}^1 \mathbb{F}_v(n_{\sigma,H}[y,y])  \mathrm{d}y,
        \end{aligned}
        \end{equation}
        where we set
        \begin{align*}
            \mathbb{F}_v(n(v)) &:= \Big(\max(\mathrm{supp}(\xi))-x(v) \Big)\mathbbm{1}_{n(v)=v} \\
            &+ \Big( \max(\mathrm{supp}(\xi))+\min(\mathrm{supp}(\xi))  -w(v,n(v)) \Big)\mathbbm{1}_{n(v) \neq v}.
        \end{align*}
        However, as we have seen before, discontinuity can appear in the messages when one varies a weight, and is isolated at the threshold where the monomer-dimer decision changes. So $U_{\sigma,H}$ need not be continuous.
        For $t\in [0,1]$, set $\kappa_{\sigma,H,v}(t)$ to be the value that one has to set $x(v)$ to, conditionally on the rest of the weights (with edge weight modifications applied at $t$), for the monomer-dimer flips between $v$ being a monomer and not a monomer. We claim that for almost all $(s,t)\in [0,1]²$
        \[ U_{\sigma,H}[s,t](v)=\max\Big(\tilde{x}[s,t](v),\ \kappa_{\sigma,H,v}(t) \Big). \]
        Indeed, if $\tilde{x}[s,t]$ is above $\kappa_{\sigma,H,v}(t)$, then by definition, $v$ is a monomer in the optimum configuration, and hence $U_{\sigma,H}[s,t](v)=\tilde{x}[s,t](v)$. 
        Else, $v$ is not a monomer and must evaluate to the value of one of its neighbours. In this case, the value of $Z_{\sigma,H}[s,t]^L(v,v)$ cannot depend on $x[s,t](v)$ as the recursion cannot come back to $v$ due to parity reasons, so it is some constant $C$. One still needs to continuously reconnect the values in between the monomer phase and non-monomer phase. To this end, notice that in $\mathbf{Z}_{+\infty}^{H'}$, the dependency of the corresponding truncated quantity $U_{\sigma,H}^{[H']}$ is increasing in $x(v)$ with slope at most $1$. Taking $H'$ to be even or odd and sending it to infinity recovers that $U_{\sigma,H}$ is increasing and $1-$Lipschitz in $x(v)$. More importantly, it is thus continuous, showing that the constant $C$ must be equal to $\kappa_{\sigma,H,v}(t)$.
        Next, we argue that $\kappa_{\sigma,H,t}$ is Lipschitz in $\tilde{w}[s,t](v,u')$ for $ u' \sim v$, as modifying the weights by some quantity $\delta$ induces a gain of at most $\delta$ in any configuration.
        We thus deduce that $U_{\sigma,H}[y,y](v)$ agrees almost everywhere with a Lipschitz function in $s$ and $t$, justifying the application of the Fundamental Theorem of Calculus to $ y \mapsto \max(\tilde{x}[y,y](v),\kappa_{\sigma,H,v}(y))$, as in Formula~\eqref{eq:finitepotentialintegral}.
        
        Since $F_{v}$ is uniformly bounded and we know that $n_{\sigma,H}[y,y] \to n_{\sigma}[y,y]$ as $H \to \infty$ for almost all $y \in [0,1]$, we deduce by bounded convergence theorem as $H \to \infty$ that
        \begin{equation*}
            U_{\sigma}(v)=\max(\mathrm{supp}(\xi))-\int_{0}^1 \mathbb{F}_v(n_{\sigma}[y,y])\mathrm{d}y.
        \end{equation*}
        
        Since $n_{\sigma}[s,t]$ almost surely does not depend on $\sigma$, we deduce that $U_{\sigma}$ almost surely does not depend on $\sigma$, we now denote their common value by $U$. By definition, this implies that
        \[ \max\big(x(v),\ Z_+^L(v,v)\big)=\max\big(x(v),\ Z_-^L(v,v)\big) \] almost surely.
        We have thus shown that, almost surely,  for all $v \in V(\mathbb{G})$, either $Z_+^L(v,v)=Z_-^L(v,v)$ or both are smaller than $x(v)$. Now, we need to reconstruct the messages $\mathbf{Z}_+$ and $\mathbf{Z}_-$ from the quantities $(U(v))_{v \in V(\mathbb{G})}$ and $ \mathbb{MD}_\sigma$. Pick $(u,v)$ as a directed edge. On one hand, notice that $ Z_\sigma (u,v)$ evaluates to $U(v)$ when $(u,v) \notin \mathbb{MD}_\sigma$, as $u$ is not the true maximiser around $v$ and thus not excluded when taking maximums in Recursion~\eqref{eq:Zrecursion}.
        On the other hand, if $(u,v) \in \mathbb{MD}_\sigma$, then we know that $U(v)=w(v,u)-Z_\sigma(v,u)$, and symmetrically, $U(u)=w(u,v)-Z_\sigma(u,v)$. In short, we have that
        \begin{align*}
            Z_\sigma(u,v)&= U(v)\mathbbm{1}_{(u,v) \notin \mathbb{MD}_\sigma} + (w(u,v)-U(u))\mathbbm{1}_{(u,v) \in \mathbb{MD}_\sigma}.
        \end{align*}
        Since $\mathbb{MD}_+=\mathbb{MD}_-$, this expression does not depend on $\sigma$, and hence $\mathbf{Z}_+=\mathbf{Z}_-$.

        Finally, let us remove the assumptions.
        First, by convexity, if $\mathrm{supp}(\omega)$ does not contain $\max(\mathrm{supp}(\xi))+\min(\mathrm{supp}(\xi))$, then the entire support is below $\max(\mathrm{supp}(\xi))+\min(\mathrm{supp}(\xi))$. In this case, the same proof can be applied except that we need not to bother interpolating the edge weights, one can simply fix $t=0$ and only do $s$ surgery. One would still have the same formulas with $U_{\sigma}[1,0]= \max(\mathrm{supp})(\xi)$, and $U_{\sigma}$ can then be directly reconstructed from a straight integral instead of a diagonal one.

        Second, if $\mathrm{supp}(\xi)$ contains some interval of form $(\beta,+\infty)$, then one can cut the interpolation of $\tilde{x}(v)$ to some arbitrary large $K$ instead of $\max(\mathrm{supp}(\xi))$. By picking $K$ to be larger than $\max_{u \sim v}(w(v,u))-\min(\mathrm{supp}(\xi))$, one still recovers $U_{\sigma}[1,0]=K$. A single surgery through $s$ without bothering to touch $t$ leads to the same conclusion. 
        \end{proof}
        \begin{remark}
            Without the convexity and minimality assumption, we would get that $\mathbf{Z}_+$ and $\mathbf{Z}_-$ differ by a constant through all local surgeries within the same connected component of weights. It seems highly unlikely that such a property can be true without this constant being universally zero, but the authors have not managed to find a proper proof of this fact.
            It is also most likely possible to lessen the support hypothesis by considering surgeries on increasingly larger stars, which was implemented in \cite{enriquez2024optimalunimodularmatching} for the uniqueness in distribution of $\mathbf{Z}$ in UBGW trees. Nevertheless, without any assumptions on $\mathbb{G}$, it seems difficult to push this direction to fruition in full generality.
        \end{remark}

\section{Discussion}\label{sec:discussion}

\subsection{Adaptation to flow problems}
It is known that loopy belief propagation functions generally on flow problems for bipartite graphs \cite{Bayatibmatching,salez2011cavity}. Here we explain the problem setting and how the recursion adapts to such problems.

On a weighted finite graph $(G,w)$, additionally consider a capacity function $c \colon V(G) \to \mathbb{N}$. Then the maximum weight flow problem on $(G,w,x,c)$ is to find a subgraph $F$ of $G$ with the same vertex set maximising
\[  \qquad  \qquad \sum_{e \in E(F)}w(e) \qquad   \qquad \text{subject to}\qquad  \forall x \in V(G), \deg_F(x) \leq c(x).  \]
When $c$ is set to be the constant $1$, this reduces to the maximum weight matching problem. When $c$ is set to be a constant $b\geq 1$, this is called a $b-$matching problem.
Denote for any integer $k$ the operator $\overset{[k]}{\max}$ that takes a list and returns the $k^{\mathrm{th}}$ largest element, and $-\infty$ if the list has fewer than $k$ elements.

Then a careful inspection, already present in \cite{enriquez2024optimalunimodularmatching}, reveals that the corresponding recursion reads as
\begin{equation}
    Z(u,v)=\max\big( 0,\ \overset{[c(v)]}{\max} \left( w(v,u')-Z(v,u') \, :\,  u' \sim v, u' \neq u  \right)\big)
\end{equation}
and an edge inclusion criterion that stays exactly the same. The proof can then be rewritten very similarly to the case $c \equiv 1$.

\subsection{Link with other optimisation problems in trees}
While the validity of loopy belief propagation is most likely restricted to flow problems, the usage of \lq\lq ferromagnetic\rq\rq\ extremal messages is a separate argument and can be inspected in the context of other optimisation problems. In general, the non-increasing property of messages in their neighbouring values is a consequence of the fact that the constraint comes from a repulsive condition among neighbours. The more likely an edge is to be a dimer, the more unlikely any of its neighbours can be a dimer.

It turns out, there is one example of a problem where the optimality of this ferromagnetic mixing among unimodular solutions is nearly trivial. Consider unweighted maximum independent sets on leafless unimodular trees. (Note that there is no guarantee that this is the limit of any finite graph; we will come back to this later.)

To be precise, let $(\mathbb{T},o)$ be a leafless unimodular tree.  An independent set is a subset of vertices such that no two vertices are neighbours in the original graph. A random independent set $\mathcal{I}$ is unimodular on $(\mathbb{T},o)$ if $(\mathbb{T},o,\mathbbm{1}_\mathcal{I})$ is unimodular as a decorated graph.

One then seeks to maximise the quantity
\[ \mathbb{P}\left( o \in \mathcal{I} \right) .  \]

While omitting the details (see \cite{gamarnik2003maximum} for a derivation in the vertex-weighted version), the message passing scheme corresponding to this problem can be written as a family $\mathbf{Z}: \overset{\rightarrow}{E}(\mathbb{T}) \to \mathbb{R}$ satisfying
\[ Z(u,v)=\max\left(0,\ 1-\sum_{\substack{u' \sim v, \ u' \neq u}}Z(v,u')\right)  \]
with a decision of the form
\[ \mathcal{I}= \big\{ v \in V(\mathbb{T}): 1 > \sum_{u' \sim v} Z(v,u') \big\}.  \]
Here, it is not very difficult to see that the extremal family of messages will be stationary at values $0$ and $1$ depending on the parity, such that
\[ \mathbf{Z}_+(u,v)=\mathbbm{1}_{d(o,u) \text{ is odd}}\quad \text{and}\quad \mathbf{Z}_-(u,v)=\mathbbm{1}_{d(o,u) \text{ is even}}  .\]
Write the bipartition of $\mathbb{T}$ as $V_+ \sqcup V_-$ with $o \in V_+$. Due to the leafless-ness of $(\mathbb{T},o)$, the corresponding independent set is 
\[ \mathcal{I}_S= V_S,\]
for $S\in \{+,-\}$ chosen uniformly.
It is very easy to see that this indeed forms a unimodular independent set, and that it is furthermore the unique optimal \emph{distribution}.

Naturally, it is known that this optimal distribution on infinite trees can fail to be the limiting measure of maximum independent sets of large finite graphs (see for instance \cite{1RSBIS}). This is one example where the almost sure uniqueness of the optimal unimodular distribution does not hold (as $\mathcal{I}_+ \neq \mathcal{I}_-$, drawing another $S'\in \{+,-\}$ independently produces a coupling with another maximum independent set that is different with positive probability) whereas optimality in distribution holds. Naturally, the uniqueness of the message variables is also not satisfied, as we can clearly observe that $\mathbf{Z}_+= \mathbf{1} -\mathbf{Z}_-$.

Nevertheless, this suggests to us that in cases (usually called \emph{replica symmetric}) where uniqueness of message variables or of solutions is expected to hold, this ferromagnetic mixing of extremal messages has a good chance to be used in order to leverage unimodular/ergodic techniques to rigorously establish the replica symmetric phase.

In a more modest fashion, for cases where this uniqueness fails, this method would provide an upper bound on asymptotic performances. However, as seen for independent sets on $d-$regular graphs, this bound can be almost vacuous: the bound is $1/2$ whereas the true asymptotic ratio is $\frac{2\ln d}{d}$ for large $d$.

\paragraph{Acknowledgements and Funding.} 
Part of this work was carried out during the research visit of both authors to the Erwin Schrödinger International Institute for Mathematics and Physics (ESI) in Vienna, from mid-September to the end of October 2026. The authors gratefully acknowledge ESI’s support. This research was funded in part by the Austrian Science Fund (FWF) [10.55776/F1002]. For the purpose of open access, the authors have applied a CC BY public copyright licence to any Author Accepted Manuscript version arising from this submission.

\paragraph{Statement on AI use} Generative AI (ChatGPT-6 Astra) was used for the proof of Proposition~\ref{prop:extremalnoalternate}. More precisely, the authors could not find a proper way to perform the surgery due to the complexity of precisely tracking backpropagation issues in messages through long cycles, which was however possible to do explicitly in unimodular {\em trees}. After the authors described the methods and provided guidance, ChatGPT-6 Astra came up with the idea of simply iterating belief propagation and using the monotonicity of the iterates to find a solution above $\mathbf{Z}_-$. Finally, the full human-written draft has been subjected to an adversarial review with ChatGPT-6 Astra, which found minor technical details and typos and suggested an improvement for Lemma~\ref{lem:notiesbipartite}; these were then carefully rewritten and implemented by the authors.

\printbibliography

@Article{bordenave2012matchings,
 Author = {Bordenave, Charles and Lelarge, Marc and Salez, Justin},
 Title = {Matchings on infinite graphs},
 FJournal = {Probability Theory and Related Fields},
 Journal = {Probab. Theory Relat. Fields},
 ISSN = {0178-8051},
 Volume = {157},
 Number = {1-2},
 Pages = {183--208},
 Year = {2013},
 Language = {English},
 DOI = {10.1007/s00440-012-0453-0},
 zbMATH = {6223085},
 Zbl = {1278.60018}
}

@INPROCEEDINGS{Karp,
  author={Karp, R. M. and Sipser, M.},
  booktitle={22nd Annual Symposium on Foundations of Computer Science (sfcs 1981)}, 
  title={Maximum matching in sparse random graphs}, 
  year={1981},
  volume={},
  number={},
  pages={364-375},
  doi={10.1109/SFCS.1981.21}}

@Article{gamarnik2003maximum,
 Author = {Gamarnik, David and Nowicki, Tomasz and Swirszcz, Grzegorz},
 Title = {Maximum weight independent sets and matchings in sparse random graphs. {Exact} results using the local weak convergence method},
 FJournal = {Random Structures \& Algorithms},
 Journal = {Random Struct. Algorithms},
 ISSN = {1042-9832},
 Volume = {28},
 Number = {1},
 Pages = {76--106},
 Year = {2006},
 Language = {English},
 DOI = {10.1002/rsa.20072},
 zbMATH = {5015008},
 Zbl = {1094.05050}
}

@article{Aldous1992AsymptoticsIT,
  title={Asymptotics in the random assignment problem},
  author={David J. Aldous},
  journal={Probability Theory and Related Fields},
  year={1992},
  volume={93},
  pages={507-534}
}

@Article{aldous2000zeta2,
 Author = {Aldous, David J.},
 Title = {The {{\(\zeta(2)\)}} limit in the random assignment problem},
 FJournal = {Random Structures \& Algorithms},
 Journal = {Random Struct. Algorithms},
 ISSN = {1042-9832},
 Volume = {18},
 Number = {4},
 Pages = {381--418},
 Year = {2001},
 Language = {English},
 DOI = {10.1002/rsa.1015},
 URL = {escholarship.org/uc/item/1874171h},
 zbMATH = {1655645},
 Zbl = {0993.60018}
}

@Article{aldous2018processes,
 Author = {Aldous, David J. and Lyons, Russell},
 Title = {Processes on unimodular random networks},
 FJournal = {Electronic Journal of Probability},
 Journal = {Electron. J. Probab.},
 ISSN = {1083-6489},
 Volume = {12},
 Pages = {1454--1508},
 Year = {2007},
 Language = {English},
 DOI = {10.1214/EJP.v12-463},
 zbMATH = {5214076},
 Zbl = {1131.60003}
}

@Article{salez2011cavity,
 Author = {Salez, Justin},
 Title = {Weighted enumeration of spanning subgraphs in locally tree-like graphs},
 FJournal = {Random Structures \& Algorithms},
 Journal = {Random Struct. Algorithms},
 ISSN = {1042-9832},
 Volume = {43},
 Number = {3},
 Pages = {377--397},
 Year = {2013},
 Language = {English},
 DOI = {10.1002/rsa.20436},
 URL = {hal.inria.fr/inria-00577234/file/cavity.pdf},
 zbMATH = {6220718},
 Zbl = {1273.05108}
}

@article{Aldous_2005,
   title={A survey of max-type recursive distributional equations},
   volume={15},
   ISSN={1050-5164},
   url={http://dx.doi.org/10.1214/105051605000000142},
   DOI={10.1214/105051605000000142},
   number={2},
   journal={The Annals of Applied Probability},
   publisher={Institute of Mathematical Statistics},
   author={Aldous, David J. and Bandyopadhyay, Antar},
   year={2005},
   month=may }

@Inbook{Aldous2004,
author="Aldous, David
and Steele, J. Michael",
editor="Kesten, Harry",
title="The Objective Method: Probabilistic Combinatorial Optimization and Local Weak Convergence",
bookTitle="Probability on Discrete Structures",
year="2004",
publisher="Springer Berlin Heidelberg",
address="Berlin, Heidelberg",
pages="1--72",
isbn="978-3-662-09444-0",
doi="10.1007/978-3-662-09444-0_1",
url="https://doi.org/10.1007/978-3-662-09444-0_1"
}

@article{enriquez2024optimalunimodularmatching, 
  year     = {2025}, 
  title    = {Optimal unimodular matchings}, 
  author   = {Enriquez, Nathanaël and Liu, Mike and Ménard, Laurent and Perchet, Vianney}, 
  journal  = {Probability Theory and Related Fields}, 
  issn     = {0178-8051}, 
  doi      = {10.1007/s00440-025-01429-x}, 
  pages    = {1--68}
}

@article{BenjaminiSchramm1,
title = "Recurrence of distributional limits of finite planar graphs",
author = "Itai Benjamini and Oded Schramm",
year = "2001",
doi = "10.1214/EJP.v6-96",
language = "English",
volume = "6",
pages = "1--13",
journal = "Electronic Journal of Probability",
issn = "1083-6489",
publisher = "Institute of Mathematical Statistics",
}

@misc{correlationarnab,
      title={Correlation Decay for Maximum Weight Matchings on Sparse Graphs}, 
      author={Wai-Kit Lam and Arnab Sen},
      year={2025},
      eprint={2511.18861},
      archivePrefix={arXiv},
      primaryClass={math.PR},
      url={https://arxiv.org/abs/2511.18861}, 
}

@article{KesavGourabCLTZd,
 author = {Krishnan, Kesav and Ray, Gourab},
 title = {Uniqueness and {CLT} for the ground state of the disordered monomer-dimer model on {{\(\mathbb{Z}^d\)}}},
 fjournal = {IMRN. International Mathematics Research Notices},
 journal = {Int. Math. Res. Not.},
 issn = {1073-7928},
 volume = {2025},
 number = {12},
 pages = {30},
 note = {Id/No rnaf169},
 year = {2025},
 
 doi = {10.1093/imrn/rnaf169},
 zbMATH = {8098278}
}

@article{logisticendogeny,
 author = {Bandyopadhyay, Antar},
 title = {Endogeny for the logistic recursive distributional equation},
 fjournal = {Zeitschrift f{\"u}r Analysis und ihre Anwendungen},
 journal = {Z. Anal. Anwend.},
 issn = {0232-2064},
 volume = {30},
 number = {2},
 pages = {237--251},
 year = {2011},
 
 doi = {10.4171/ZAA/1433},
 zbMATH = {5898732},
 Zbl = {1215.60009}
}

@article{WastlundReplica,
 author = {W{\"a}stlund, Johan},
 title = {Replica symmetry of the minimum matching},
 fjournal = {Annals of Mathematics. Second Series},
 journal = {Ann. Math. (2)},
 issn = {0003-486X},
 volume = {175},
 number = {3},
 pages = {1061--1091},
 year = {2012},
 
 doi = {10.4007/annals.2012.175.3.2},
 zbMATH = {6051267},
 Zbl = {1262.91046}
}

@article{SalezCavitypseudo,
 author = {Salez, Justin},
 title = {The {M{\'e}zard}-{Parisi} equation for matchings in pseudo-dimension {{\(d > 1\)}}},
 fjournal = {Electronic Communications in Probability},
 journal = {Electron. Commun. Probab.},
 issn = {1083-589X},
 volume = {20},
 pages = {7},
 note = {Id/No 13},
 year = {2015},
 }

@article{Godsil,
 author = {Godsil, C. D.},
 title = {Matchings and walks in graphs},
 fjournal = {Journal of Graph Theory},
 journal = {J. Graph Theory},
 issn = {0364-9024},
 volume = {5},
 pages = {285--297},
 year = {1981},
 
 doi = {10.1002/jgt.3190050310},
 zbMATH = {3730187},
 Zbl = {0466.05053}
}

@article{ArnabmonomerDimer,
 author = {Lam, Wai-Kit and Sen, Arnab},
 title = {Central limit theorem in disordered monomer-dimer model},
 fjournal = {Random Structures \& Algorithms},
 journal = {Random Struct. Algorithms},
 issn = {1042-9832},
 volume = {66},
 number = {1},
 pages = {28},
 note = {Id/No e21256},
 year = {2025},
 
 doi = {10.1002/rsa.21256},
 zbMATH = {7984450},
 Zbl = {1583.60129}
}

@misc{UBGWmonomerdimer,
 author = {Mihyun Kang and Mike Liu},
 title = {Uniqueness and locality of the ground state of the disordered {Monomer}-{Dimer} models on independently weighted {Unimodular} {Bienaym{\'e}}-{Galton}-{Watson} trees},
 year = {2026},
 howpublished = {Preprint, {arXiv}:2603.19003 [math.{PR}] (2026)},
 url = {https://arxiv.org/abs/2603.19003},
 arXiv = {arXiv:2603.19003}
}

@article{AlbericiContucci,
 author = {Alberici, Diego and Contucci, Pierluigi},
 title = {Solution of the monomer-dimer model on locally tree-like graphs. {Rigorous} results},
 fjournal = {Communications in Mathematical Physics},
 journal = {Commun. Math. Phys.},
 issn = {0010-3616},
 volume = {331},
 number = {3},
 pages = {975--1003},
 year = {2014},
 
 doi = {10.1007/s00220-014-2080-3},
 zbMATH = {6341596},
 Zbl = {1300.82029}
}

@article{NewmanStein,
 author = {Newman, C. M. and Stein, D. L.},
 title = {Are there incongruent ground states in {2D} {Edwards}-{Anderson} spin glasses?},
 fjournal = {Communications in Mathematical Physics},
 journal = {Commun. Math. Phys.},
 issn = {0010-3616},
 volume = {224},
 number = {1},
 pages = {205--218},
 year = {2001},
 
 doi = {10.1007/PL00005586},
 zbMATH = {1708432},
 Zbl = {1051.82013}
}

@article{SalezShah,
 author = {Salez, Justin and Shah, Devavrat},
 title = {Belief propagation: an asymptotically optimal algorithm for the random assignment problem},
 fjournal = {Mathematics of Operations Research},
 journal = {Math. Oper. Res.},
 issn = {0364-765X},
 volume = {34},
 number = {2},
 pages = {468--480},
 year = {2009},
 
 doi = {10.1287/moor.1090.0380},
 zbMATH = {5881643},
 Zbl = {1230.68183}
}

@article{BayatiShah,
 author = {Bayati, Mohsen and Shah, Devavrat and Sharma, Mayank},
 title = {Max-product for maximum weight matching: convergence, correctness, and {LP} duality},
 fjournal = {IEEE Transactions on Information Theory},
 journal = {IEEE Trans. Inf. Theory},
 issn = {0018-9448},
 volume = {54},
 number = {3},
 pages = {1241--1251},
 year = {2008},
 
 doi = {10.1109/TIT.2007.915695},
 zbMATH = {5516806},
 Zbl = {1311.90161}
}

@article{Bayatibmatching,
 author = {Bayati, Mohsen and Borgs, Christian and Chayes, Jennifer and Zecchina, Riccardo},
 title = {Belief propagation for weighted b-matchings on arbitrary graphs and its relation to linear programs with integer solutions},
 fjournal = {SIAM Journal on Discrete Mathematics},
 journal = {SIAM J. Discrete Math.},
 issn = {0895-4801},
 volume = {25},
 number = {2},
 pages = {989--1011},
 year = {2011},
 
 doi = {10.1137/090753115},
 zbMATH = {5964634},
 Zbl = {1225.68130}
}

@article{1RSBIS,
 author = {Ding, Jian and Sly, Allan and Sun, Nike},
 title = {Maximum independent sets on random regular graphs},
 fjournal = {Acta Mathematica},
 journal = {Acta Math.},
 issn = {0001-5962},
 volume = {217},
 number = {2},
 pages = {263--340},
 year = {2016},
 language = {English},
 doi = {10.1007/s11511-017-0145-9},
 zbMATH = {6786899},
 Zbl = {1371.05261}
}

\appendix
\section*{Appendix}

\section{Outline of the derivation of Corollaries~\ref{coro:bipartitweakcvg} and~\ref{coro:bipartitestrongcvg}}
Here we explain how Corollaries~\ref{coro:bipartitweakcvg} and~\ref{coro:bipartitestrongcvg} are derived from the theorems.
For Corollary~\ref{coro:bipartitweakcvg}, one can refer to \cite{Aldous1992AsymptoticsIT,enriquez2024optimalunimodularmatching}. The idea is to show that any subsequential limit of optimal monomer-dimer configurations $\mathbb{MD}_n$ gives rise to a unimodular monomer-dimer configuration that has exactly the performance of $\mathbb{MD}_{\mathrm{opt}}$. By Theorem~\ref{th:uniquenessMD}, there is only one such configuration, hence identifying the limit.

To this end, for every $n$, define the $V(\mathbb{G}_n)^2$ indexed matrix $Q_{n,H,x}$ which off-diagonal value on $(i,j)$ is set to be \[ \mathbb{P}\left( \overset{\rightarrow}{o} \text{ is a dimer in } \mathbb{MD}_{\mathrm{opt}} \ | \ B_H(\mathbb{G},w,x,o) \simeq B_H(\mathbb{G}_n,w_n,x_n,(i,j)) \right) \mathbbm{1}_{|w(i,j)| \leq x, (i,j) \in E(\mathbb{G}_n)} \]
where the probability is taken through the edge-rooted version of $(\mathbb{G},w,x,o,\mathbb{MD}_{\mathrm{opt}})$, and the diagonal entry is set to one minus the sum of the off-diagonal entries.
The idea is to show that this matrix approaches a symmetric bistochastic matrix as $n \to \infty, H \to \infty$. Then to decompose symmetric bistochastic matrices as a convex combination of $\frac{1}{2} P+P^T$ where $P$ are permutation matrices with corresponding permutation $\sigma_P$, through the Birkhoff-von Neumann Theorem.
Since $\mathbb{G}_n$ has no odd cycles, each $\frac{1}{2}(P+P^T)$ can be thought to represent the random matching that, if $(e_1, \dots, e_{2p})$ is a cycle for $\sigma_P$, takes $e_1,e_3, \dots,e_{2p-1}$ and $e_2, e_4,\dots,e_{2p}$ with equal probability. 
The matrix $Q_{n,H,x}$ thus represents a random matching $\tilde{M}_{n,H,x}$ on $\mathbb{G}_n$ with asymptotically low error. The proof then finishes by showing through martingale arguments that the quantity
\[ \frac{1}{|V(\mathbb{G}_n)|} \left[\frac{1}{2}\sum_{i\neq j \in V_n(\mathbb{G}_n)} w_n(i,j)Q_{n,H,x}(i,j) + \sum_{ i \in V(\mathbb{G}_n)}x_n(i)Q_{n,H,x}(i,i) \right],  \]
which is asymptotically close to $\mathrm{w}(\mathbb{G}_n,w_n,x_n,\tilde{M}_{n,H,x})$, which  approaches $\perfV(\mathbb{G},w,x,o,\mathbb{MD}_{\mathrm{opt}})$ as $n \to \infty, x \to \infty$. 

For Corollary~\ref{coro:bipartitestrongcvg}, one can refer to \cite{UBGWmonomerdimer}. The idea is that, for any fixed $H>0$, the projection of the optimal monomer-dimer configuration $\mathbb{MD}_n$ on the $H$-ball $B_H(\mathbb{G}_n,w_n,x_n,o_n)$ is constructed by removing all vertices at the boundary that are matched to the outside, and thus coincides with some locally defined family of messages $Z_{n,H}$ on the ball. By taking $n \to \infty$ and then $H \to \infty$ through diagonal extraction, this gives that any subsequential local limit of $\mathbb{MD}_n$ must agree with some family of messages $\mathbf{Z}$ on $(\mathbb{G},w,x,o)$. But since there is almost surely only one such family of messages by Theorem~\ref{th:uniquenessZMD}, we find that any subsequential local limit of $\mathbb{MD}_n$ agrees with the configuration provided by $\mathbf{Z}$ on $(\mathbb{G},w,x,o)$, establishing convergence.

\section{Proof of Proposition~\ref{prop:rootchange}}\label{sec:proof_prop:rootchange}
Once again, we will focus on the edge-rooted case, as both are equivalent by switching from a vertex-root to an edge-root and vice versa.

Let us assume that $\overset{\rightarrow}{o}'$ and $\overset{\rightarrow}{o}$ are in the same direction, at an even distance and that $\overset{\rightarrow}{o}'$ is on the right side of $\overset{\rightarrow}{o}$.

By Proposition~\ref{prop:extZprop}, we have that $Z_{+,-}[\overset{\rightarrow}{o}](u,v)$ and $Z_{+,-}[\overset{\rightarrow}{o}'](u,v)$ are the limits
\begin{align*}
    Z_{+,-}[\overset{\rightarrow}{o}](u,v)&=\lim_{H,H' \rightarrow +\infty} Z_{+\infty}^{2H,2H'+1}[T,\overset{\rightarrow}{o}](u,v) \\
    Z_{+,-}[\overset{\rightarrow}{o}'](u,v)&=\lim_{L,L' \rightarrow +\infty} Z_{+\infty}^{2L,2L'+1}[T,\overset{\rightarrow}{o'}](u,v).
\end{align*}

In a similar fashion as before, we will find values of $H,H',L,L'$ that make the messages in $B_{2H,2H'+1}(T,\overset{\rightarrow}{o})$ and $B_{2L,2L'+1}(T,\overset{\rightarrow}{o}')$ compatible in order to do comparisons.

\begin{figure}
    \centering
    \includegraphics[width=0.5\linewidth]{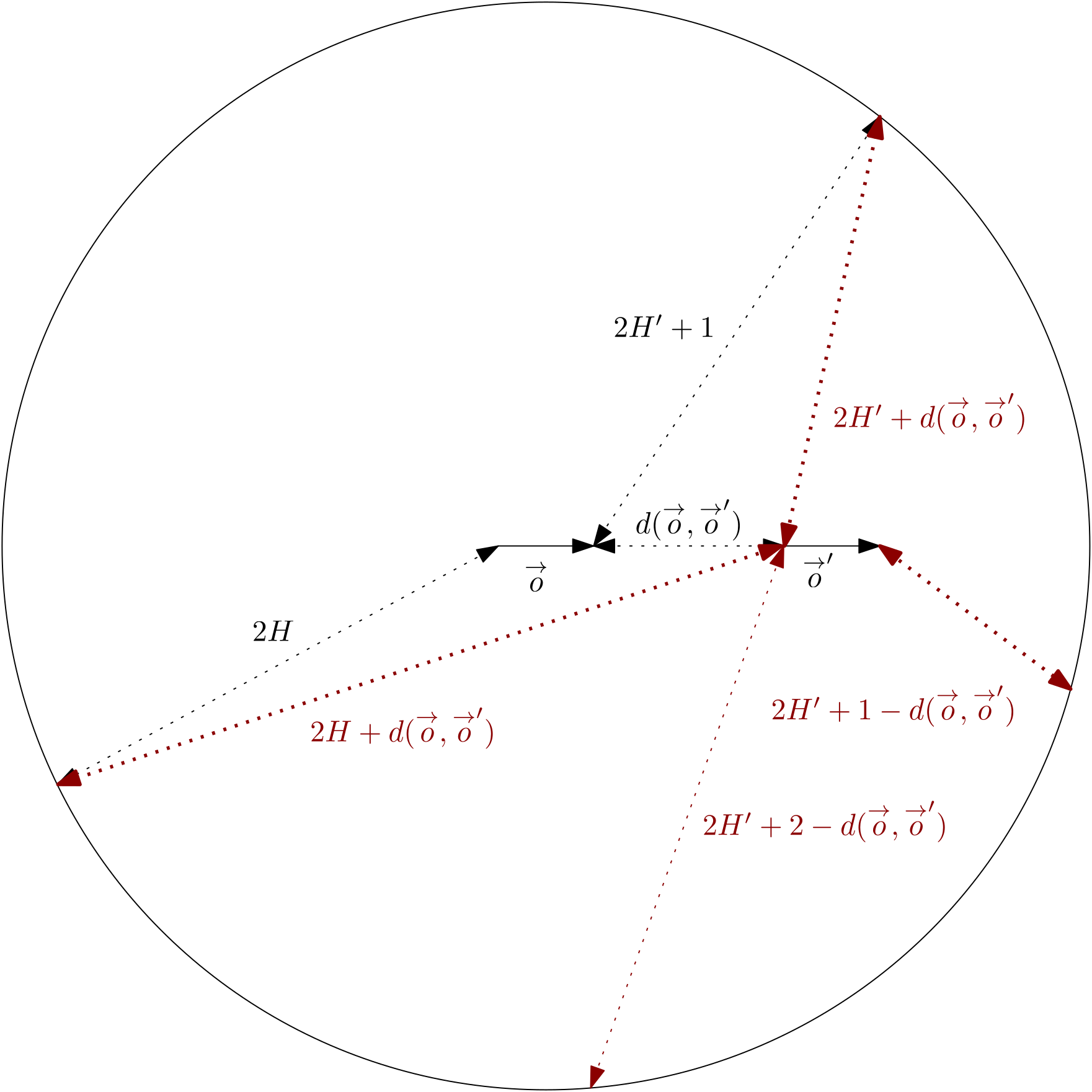}
    \caption{On the figure, we see that every distance on the left of $\overset{\rightarrow}{o}$ to the boundary of $B_{2H,2H'+1}$ is bounded by $2\max(H,H')+2+d(\overset{\rightarrow}{o},\overset{\rightarrow}{o}')$. }
    \label{fig:Distancerootappendix}
\end{figure}

Take $(u,v)$ in $B_{2H,2H'+1}(T,\overset{\rightarrow}{o})$ at even distance from $\overset{\rightarrow}{o}$. We argue that \[B_{2\max(H,H')+2+d(\overset{\rightarrow}{o},\overset{\rightarrow}{o}'),2H'+1-d(\overset{\rightarrow}{o},\overset{\rightarrow}{o}')}(T,\overset{\rightarrow}{o}')\] contains the first ball. See Figure~\ref{fig:Distancerootappendix}.  The parity conditions being respected, we have \[Z_{+\infty}^{2\max(H,H')+2+d(\overset{\rightarrow}{o},\overset{\rightarrow}{o}'),2H'+1-d(\overset{\rightarrow}{o},\overset{\rightarrow}{o}')}[\overset{\rightarrow}{o}'](u,v) \leq Z_{+\infty}^{2H,2H'+1}[\overset{\rightarrow}{o}](u,v).  \]

Taking $H,H'$ to infinity thus yields:
\[  Z_{+,-}[\overset{\rightarrow}{o}'](u,v) \leq Z_{+,-}[\overset{\rightarrow}{o}](u,v).     \]

\begin{figure}
    \centering
    \includegraphics[width=0.5\linewidth]{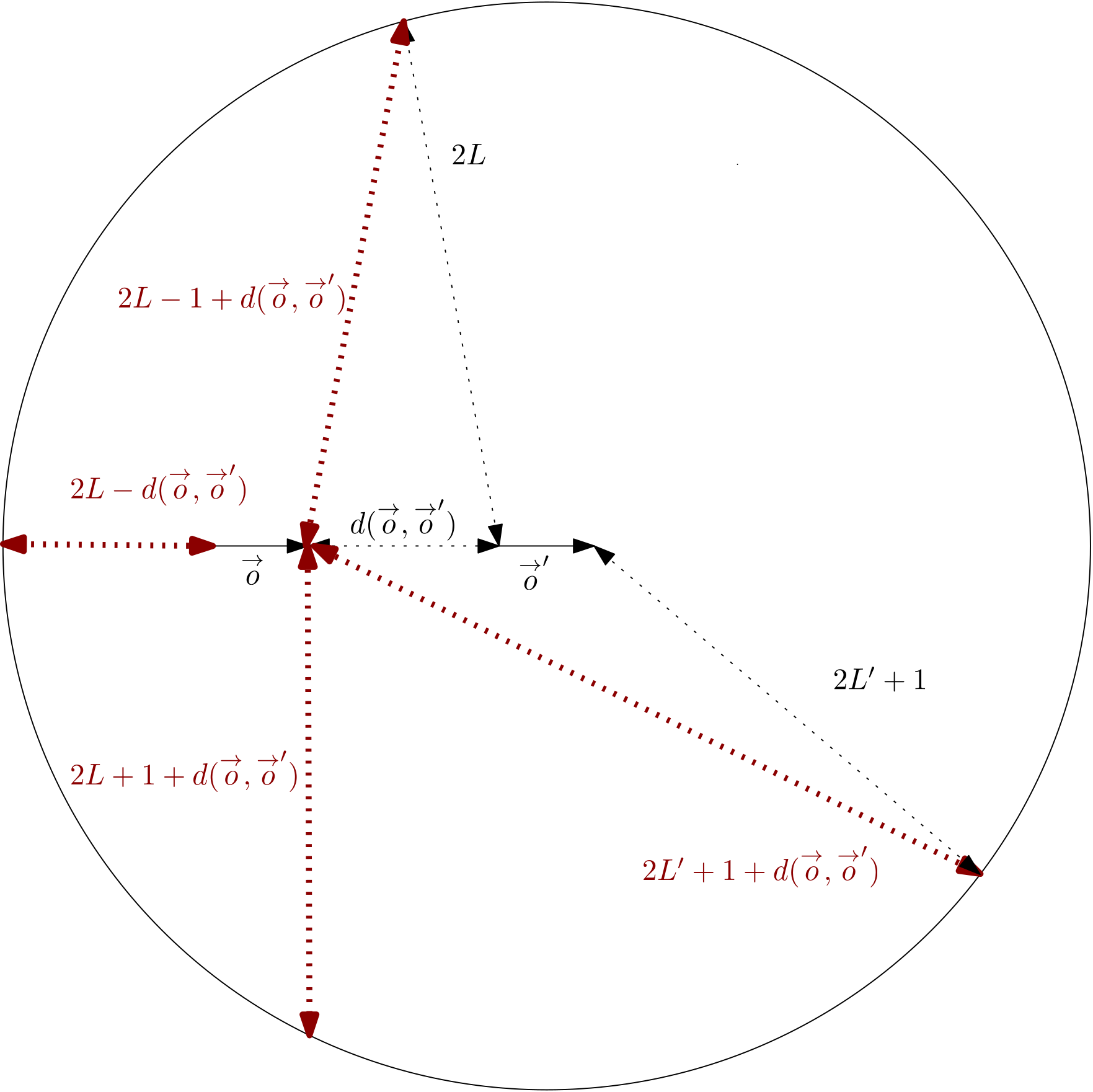}
    \caption{The distance to the right of $\overset{\rightarrow}{o}$ to the boundary of $B_{2L,2L'+1}$ is bounded by $2\max(L,L')+1+d(\overset{\rightarrow}{o},\overset{\rightarrow}{o}')$.}
    \label{fig:Distancerootappendix2}
\end{figure}

A similar argument between $B_{2L,2L'+1}(T,\overset{\rightarrow}{o}')$ and
\[  B_{2L-d(\overset{\rightarrow}{o},\overset{\rightarrow}{o}'),2\max(L,L')+d(\overset{\rightarrow}{o},\overset{\rightarrow}{o}')+1}(T,\overset{\rightarrow}{o}) \] (see Figure~\ref{fig:Distancerootappendix2})  yields

\[ Z_{+\infty}^{2L-d(\overset{\rightarrow}{o},\overset{\rightarrow}{o}'),2\max(L,L')+d(\overset{\rightarrow}{o},\overset{\rightarrow}{o}')+1}[\overset{\rightarrow}{o}](u,v) \leq Z_{+\infty}^{2L,2L+1}[\overset{\rightarrow}{o}](u,v)   . \]
Taking $L,L'$ to infinity gives the reverse inequality:
\[ Z_{+,-}[\overset{\rightarrow}{o}](u,v) \leq Z_{+,-}[\overset{\rightarrow}{o}'](u,v) .\]

As a conclusion, we got that
\[  Z_{+,-}[\overset{\rightarrow}{o}](u,v) = Z_{+,-}[\overset{\rightarrow}{o}'](u,v).  \]

Similar arguments hold for $(u,v)$ taken to be at odd distance from $\overset{\rightarrow}{o}$. It thus holds for every $(u,v)\in\overset{\rightarrow}{E}(T)$.

There are many other cases to consider: when $\overset{\rightarrow}{o}'$ is on the left instead of right, when $d(\overset{\rightarrow}{o},\overset{\rightarrow}{o}')$ is odd, when they point in different directions, and the $(-,+)$ case instead of $(+,-)$. All of these proofs follow similarly, and we will write them all. We will nevertheless provide a case where the parity flips. Note that all of these cases can be solved by looking at Figures~\ref{fig:Distancerootappendix}--\ref{fig:Distancerootappendix2}, as every relevant distance is drawn. We keep a text account of this derivation below.

Consider the case where $\overset{\rightarrow}{o}$ and $\overset{\rightarrow}{o}'$ point towards each other, and that $d(\overset{\rightarrow}{o},\overset{\rightarrow}{o}')$ is even.

Take $(u,v)$ in $B_{2H,2H'+1}(T,\overset{\rightarrow}{o})$ at even distance from $\overset{\rightarrow}{o}$. Since 
\[ B_{2H'+1-d(\overset{\rightarrow}{o},\overset{\rightarrow}{o}'),2\max(H,H')+d(\overset{\rightarrow}{o},\overset{\rightarrow}{o}')}(T,\overset{\rightarrow}{o}')  \] contains $B_{2H,2H'+1}(T,\overset{\rightarrow}{o})$ as a graph, we can once again check parity conditions in order to obtain that:
\[ Z_{+\infty}^{2H'+1-d(\overset{\rightarrow}{o},\overset{\rightarrow}{o}'),2\max(H,H')+d(\overset{\rightarrow}{o},\overset{\rightarrow}{o}')}[\overset{\rightarrow}{o}'](u,v)\leq Z_{+\infty}^{2H,2H'+1}[\overset{\rightarrow}{o}](u,v)   . \]
Taking $H,H'\to +\infty$ gives:
\[ Z_{-,+}[\overset{\rightarrow}{o}'](u,v) \leq Z_{+,-}[\overset{\rightarrow}{o}](u,v) .\]

For the reverse inequality, take $(u,v) \in B_{2H+1,2H'}(T,\overset{\rightarrow}{o}')$. We can use that \[ B_{2H'-d(\overset{\rightarrow}{o},\overset{\rightarrow}{o}'),2\max(H,H')+1+d(\overset{\rightarrow}{o},\overset{\rightarrow}{o}')}(T,\overset{\rightarrow}{o}) \] contains $B_{2H+1,2H'}(T,\overset{\rightarrow}{o}')$ as graph, checking the parity conditions again yields
\[Z_{2H'-d(\overset{\rightarrow}{o},\overset{\rightarrow}{o}'),2\max(H,H')+1+d(\overset{\rightarrow}{o},\overset{\rightarrow}{o}')}[\overset{\rightarrow}{o}](u,v) \leq Z_{+\infty}^{2H+1,2H'}[\overset{\rightarrow}{o}'](u,v).\]
Taking $H,H' \to +\infty$ gives
\[ Z_{+,-}[\overset{\rightarrow}{o}](u,v) \leq Z_{-,+}[\overset{\rightarrow}{o}'](u,v).  \]
We obtained that for any $(u,v)$ at even distance from $\overset{\rightarrow}{o}$, \[Z_{+,-}[\overset{\rightarrow}{o}](u,v)= Z_{-,+}[\overset{\rightarrow}{o}'](u,v).\]
Similar arguments hold once again for $(u,v)$ at an odd distance from $\overset{\rightarrow}{o}$.

\section{Proof of Lemma~\ref{lem:finitenoties}}
    Let $\mathbf Z$ satisfy Recursion~\eqref{eq:Zrecursion}. The goal is to show, by following the ties, that we can close an even cycle of alternating weights, leading to an exceptional linear relation between independent weights.
    As before, extend the graph and messages by setting
    \[
        Z^L(v,v):=\max_{u\sim v}\bigl(w(v,u)-Z(v,u)\bigr) 
        \quad \text{and}\quad
        w^L(v,v):=x(v)+Z^L(v,v),
    \]
    and keeping $w^L=w$ and $Z^L=Z$ on the original edges.
    Suppose that, for some $u_0\in V$,
    \[
        \left|\argmax_{u\sim_L u_0}
        \bigl(w^L(u_0,u)-Z^L(u_0,u)\bigr)\right|\ge2.
    \]
    Choose two distinct maximising options $u_{-1}$ and $u_1$.
    If either option is $u_0$ itself, the corresponding branch
    terminates immediately by choosing $u_{-1}=u_0$ or $u_{1}=u_0$.

    For every non-monomer option, the recursion and the tie
    imply
    \[
        w(u_{\pm 1},u_0)=Z(u_0,u_{\pm 1})+Z(u_0,u_{ \pm 1}).
    \]
    Indeed, by recursion, one has that $Z(u_1,u_0)=\max_{u' \sim u_0, u' \neq u_0} (x(u_0), w(u_0,u')-Z(u_0,u'))$ but the tie at $v$ shows that this maximum is also the value of $w(u_0,u_1)-Z(u_0,u_1)$. 
    First, this implies that $u_1$ and $u_{-1}$ also satisfy the tied maximiser condition. Take, for example, $u_1$.
    One has that $Z(u_0,u_1)=w(u_1,u_0)-Z(u_0,u_1)$, but by recursion, $Z(u_0,u_1)$ is the value of the maximum with $u_0$ excluded, so $u_1$ has another neighbour tied at the same maximal value $w(u_1,u_0)-Z(u_0,u_1)$.
  
    Extend both branches to define two paths $u_t$ and $ u_t'$ of successive ties in both directions $u_0$ and $u_0'$. 
    Both the tie maximiser condition and the equality of edges around the branches thus extend recursively, until the path terminates at a monomer.
    We will now argue depending on whether termination or repetition occurs within the two branches.
    If any vertex is repeated, take $T_1$ and $T_2$ of minimal length such that
    $(u_{T_1},\ldots,u_{T_2})$ forms a simple cycle.
    
    Every edge of this path satisfies 
    \[ Z(u_{t-1},u_{t})= w(u_t,u_{t+1})-Z(u_t,u_{t+1}), \] expanding and iterating this expression on the (necessarily even) cycle until it loops back from $T_1$ to $T_2$ leads to
    \begin{equation}\label{eq:finitegeneric-cycle}
     \sum_{t=T_1}^{T_2-1}(-1)^t w(u_t),u_{t+1}=0 . 
    \end{equation}
    If no such cycle occurs, finiteness of $G$ forces both
    branches to terminate at monomer options, since no infinite simple path can exist. Take $T_1<T_2$ to be the hitting times of monomers on each side; $u_{T_1}, \dots, u_{T_2}$ now form a simple path. Every edge on the path satisfies the tie identity, and at its endpoints
    \[
        Z(u_{T_1+1},u_{T_1})=x(u_{T_1})\quad \text{and}\quad
        Z(u_{T_2-1},u_{T_2})=x(u_{T_2}).
    \]
    At every interior vertex, the two messages pointing
    towards that vertex again agree, as they both evaluate to their respective weight minus outside message. Alternating
    summation thus yields
    \begin{equation}\label{eq:finitegeneric-path}
        \sum_{t=T_1}^{T_2-1}(-1)^t w(u_t,u_{t+1})
        =(-1)^T_1 x(u_{T_1}) +(-1)^{T_2-1}x(u_{T_2}).
    \end{equation}

    For each fixed simple cycle or nonempty simple path,
    the corresponding identity
    \eqref{eq:finitegeneric-cycle} or
    \eqref{eq:finitegeneric-path} has probability zero. Condition on all vertex weights and on all but one of
    the edge weights appearing in the identity, and use
    independence and atomlessness of the remaining edge
    weight. There are only finitely many such paths and
    cycles in $G$. Their union therefore has probability zero.
    Outside this event, no fixed-point family $\mathbf Z$
    can have a maximising tie.

\section{Proof of Proposition~\ref{prop:finitegraphintermediate2}}
    Let $(G,w,x)$ be a finite bipartite weighted graph with $G=(V,E)$.   We will use a probabilistic method to construct a neighbour function $n: V\to V$. Let $(G,\tilde{w}_{\eps},\tilde{x}_{\eps})$ be the random weighted graph which is defined by adding a small perturbation of each weight, draw $(u^E_e)_{e \in E}$ and $(u^V_x)_{x \in V}$ i.i.d. with distribution $\mathcal{U}([0,1])$, then set $\tilde{w}(e)_{\eps}=w(e)+\eps u_e^E$ and $\tilde{x}(v)=x(v)+\eps u_v^V$ for every $e \in E$ and $v \in V$.

    We know that by Corollary~\ref{coro:rootchange} there are at least one family of messages given by $\mathbf{Z}_+$ and $\mathbf{Z}_-$ on $(G,\tilde{w}_{\eps},\tilde{w}_{\eps})$, lifted back from its universal cover. Choose either one of them as $\mathbf{Z}_\eps$ and apply Lemma~\ref{lem:finitenoties} to obtain a neighbour function $n_{\eps}$ satisfying the conditions of Proposition~\ref{prop:finitegraphintermediate1} for $(G,\tilde{w}_{\eps},\tilde{x}_{\eps})$. We can then take $\eps \to 0$.
    
    Use standard compactness arguments to find subsequential limits of $\mathbf{Z}_{\eps}$, because $Z_{\eps}(u,v)$ is always contained in the interval $\big[ x(v),\ \max\big(x(v)+1,\max_{u' \sim v} \left( w(v,u')-x(u')+1\right) \big) \big]$, any of those subsequential limit satisfy Recursion~\eqref{eq:Zrecursion}. Further extract so that $n$ is a subsequential limit of $n_{\eps}$ as $\eps \to 0$. Since for every $\eps>0$ and $v \in V$, we have  
    \[ n_{\eps}(v) = \argmax_{u \sim_L v} \left( \tilde{w}^L_{\eps}(v,u)-Z_\eps^L(v,u) \right), \]
    taking $\eps \to 0$ gives
    \[n(v) \in \argmax_{u \sim_L v} \left(w^L(v,u)-Z^L(v,u) \right) .\]
    
    We have established that there exists at least one such neighbour function $n$ and one family $\mathbf Z$.
    We now treat the second part of the Proposition by modifying $n$ into a distinct second map $n_2$ satisfying the requirements of Proposition~\ref{prop:finitegraphintermediate1}.
    Take the given $v_0 \in V(G)$ such that either 
    \begin{itemize}
        \item $x(v_0)=\max_{u \sim v_0}( w(v_0,u)-Z(v_0,u))$, or
        \item $x(v_0) < \max_{u \sim v_0}(w(v_0,u)-Z(v_0,u))$ and $\argmax_{u \sim v_0}(w(v_0,u)-Z(v_0,u))$ has more than one element.
    \end{itemize}

    We will proceed by following the ties starting from $v_0$ to form an alternating path. If we are in the case $x(v_0)=\max_{u \sim v_0}(w(v_0,u)-Z(v_0,u))$ and $n(v_0)= v_0$, take \[v_1 \in \argmax_{\substack{u \sim v_0 }} \left( w(v_0,u)-Z(v_0,u)\right) , \]
    else, take
    \begin{align*}
    &v_1 \in \argmax_{\substack{u \sim v_0 \\ u \neq n(v_0)}} \left( w(v_0,u)-Z(v_0,u)\right) && \text{ if this results in }W(v_0,v_1)-Z(v_0,v_1)>x(v_0), \\
    &v_1 = v_0. &&\text{otherwise.}
    \end{align*}
    We claim that $v_1$ satisfies the same condition as $v_0$, to see this, evaluate
    \[ Z(v_0,v_1)=\max\Big( x(v_1),\max_{\substack{u' \sim v_0 \\ u' \neq v_0 }} \left(w(v_1,u')-Z(v_1,u') \right)\Big)  \]
    and recall that the choice of $v_1$ entails that
    \[ w(v_0,v_1)-Z(v_0,v_1)=\max\left( x(v_0),\  \max_{u \sim v_0} \big(w(v_0,u)-Z(v_0,u)\big)\right) .\]
    Let us assume that we are in the case of $x(v_0)<\max_{u \sim v_0}(w(v_0,u)-Z(v_0,u))$, then $n(v_0)\neq v_0$ and this further implies that
    $w(v_0,v_1)-Z(v_0,v_1)=w(v_0,n(v_0))-Z(v_0,n(v_0))$.
    If $Z(v_0,v_1)\leq x(v_1)$, then there is nothing to show. Let us thus assume $Z(v_0,v_1)>x(v_1)$ so that there exists $v_2 \neq v_0$ such that $Z(v_0,v_1)=w(v_1,v_2)-Z(v_1,v_2)$.
    On the other hand, we have that $Z(v_1,v_0)=w(v_0,n(v_0))-Z(v_0,n(v_0))$ as the maximum evaluated in the expression of $Z(v_1,v_0)$ does not exclude $n(v_0)$.
    So we have that
    \[ Z(v_1,v_0)=w(v_0,v_1)-Z(v_0,v_1). \]
    Putting everything together, we have thus shown the existence of $v_2 \sim v_1, v_2 \neq v_0$ such that
    \[w(v_1,v_0)-Z(v_1,v_0)=Z(v_0,v_1)=w(v_1,v_2)-Z(v_1,v_2)   .\]
    If $Z(v_0,v_1)=x(v_1)$, then the same proof shows that $x(v_1)=w(v_1,v_0)-Z(v_1,v_0)=Z(v_0,v_1)$.

    We can now define a sequence $(v_k)_{k>0}$ by choosing $v_{-1}=n(v_0)$, $v_1$ as previously done, $v_2=n(v_1)$, $v_3$ from $v_2$ in the same fashion as $v_1$ was chosen from $v_0$, and so on.
    The graph is of course finite, so there are only two possibilities:
    \begin{enumerate}
        \item There exist $0<T_1<T_2$ such that $v_{T_1}=v_{T_2}$ and the map $t \in [T_1,T_2] \to v_t$ is into. Note that $T_2-T_1$ must necessarily be even from the condition that the graph is bipartite.
        \item There exists $T>0$ such that $v_T=v_{T+1}$, which can only happen in the case where $Z(v_T,v_{T+1})=x_T$.
    \end{enumerate}

    In the first event, we claim that $(v_{t})_{t \in [T_1,T_2]}$ is an alternating cycle, because evaluating $Z(v_{T_1},v_{T_1+1})$ along the path leads to
    \begin{align*}
     Z(v_{T_1},v_{T_1+1})&=w(v_{T_1+1},v_{T_1+2})-Z(v_{T_1+1},v_{T_1+2})= \dots  \\
     &= \sum_{l=0}^{T_2-T_1}(-1)^l w(v_{T_1+l},v_{T_1+1+l}) + Z(v_T,v_{T_1+1})
    \end{align*}
    which implies by cancelling out $Z(v_{T_1},v_{T_1+1})$ that
    \[ \sum_{l=0}^{T_2-T_1}(-1)^l w(v_{T_1+l},v_{T_1+1+l})=0.\]
    This precisely means that modifying the map $n$ by setting $n_2=n$ on $V \setminus \{ v_{T_1},\dots, v_{T_2}\}$ and $n_2(v_{t}) \in \{v_{t-1},v_{t+1} \} \setminus \{ n(v_t)\}$ for $t \in [T_1,T_2]$ creates another monomer-dimer configuration with the same weight.

    Now, if we are in the second case, pick $T$ to be minimal.
    We can then proceed on the other side by setting $v_{-1}=n(v_0)$, $v_{-2}$ chosen from $v_{-1}$ as $v_1$ was chosen from $v_0$, $v_{-3}=n(v_{-2})$ and so on.

    Once again, we have two alternatives: if there exist $0<T_1<T_2$ such that $v_{T_1}=v_{T_2}$, then we are in the same case as before, and we can create an alternating cycle.

    It thus remains the case where we obtained $T_+,T_->0$ minimal such that $v_{T_+}=v_{T_+ +1}$ and $v_{-T_-}=v_{-T_- -1}$. Note that $v_{T_+}=v_{-T_-}$ is already covered by the previous case, so we can assume $v_{T_+} \neq v_{T_-}$
    In this case, we assert that the (necessarily injective) path $(v_t)_{t \in [-T_-,T_+]}$ is an alternating path. To this end, start with the equality 

    \[ w(v_0,v_1)-Z(v_0,v_1)=w(v_0,v_{-1})-Z(v_0,v_{-1})  .\]
    We can then evaluate both messages along the path until they reach $v_{T_+}$ and $v_{-T_{-}}$, where we necessarily have $Z(v_{T_+-1},v_{T_+})=x(v_{T_+})$ and $Z(v_{-T_- +1},v_{-T_-})=x(v_{T_-})$.
    In the end, we obtain that
    \[ \sum_{l=0}^{T_+-1} (-1)^l w(v_l,v_{l+1}) + (-1)^{T_+ }x(v_{T_+})=\sum_{l=0}^{T_--1} (-1)^l w(v_{-l},v_{-l-1}) + (-1)^{T_-}x(v_{T_-}). \]
    This means that if we set $n_2=n$ on $V \setminus \{v_t: t\in [-T_-,T_+]\}$ and $n_2(v_t) \in \{ v_{t-1},v_{t+1}\} \setminus \{ n(v_t)\}$ for $t \in [-T_-, T_+]$, we once again obtain another monomer-dimer configuration with equal weight.

\section{Triangle where a neighbour function cannot be constructed}
\begin{figure}[t!]
    \centering
    \includegraphics[width=0.45\linewidth]{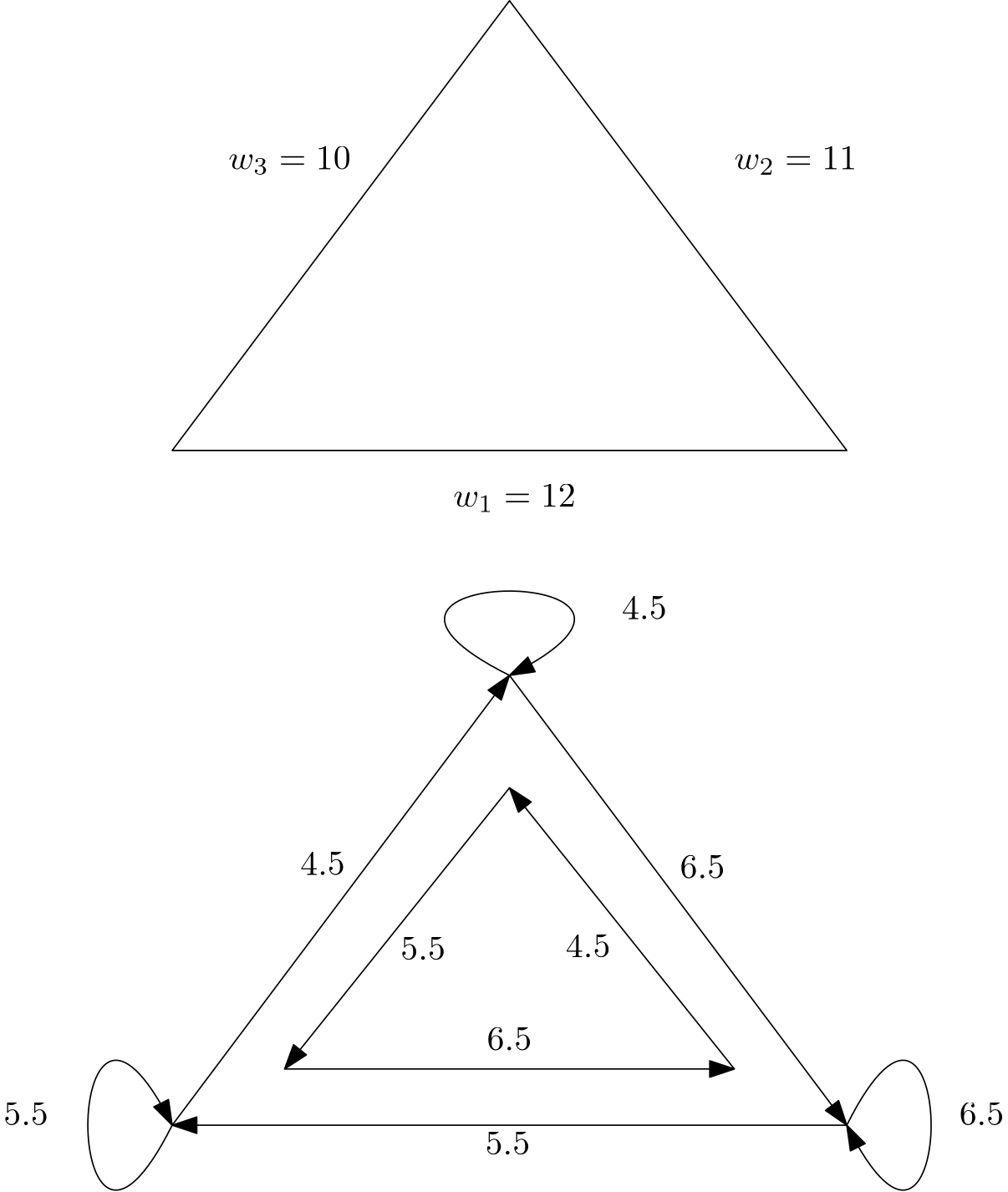}
    \caption{Weighted triangle graph with corresponding messages (including loops)}
    \label{fig:Triangle1}
    \includegraphics[width=0.5\linewidth]{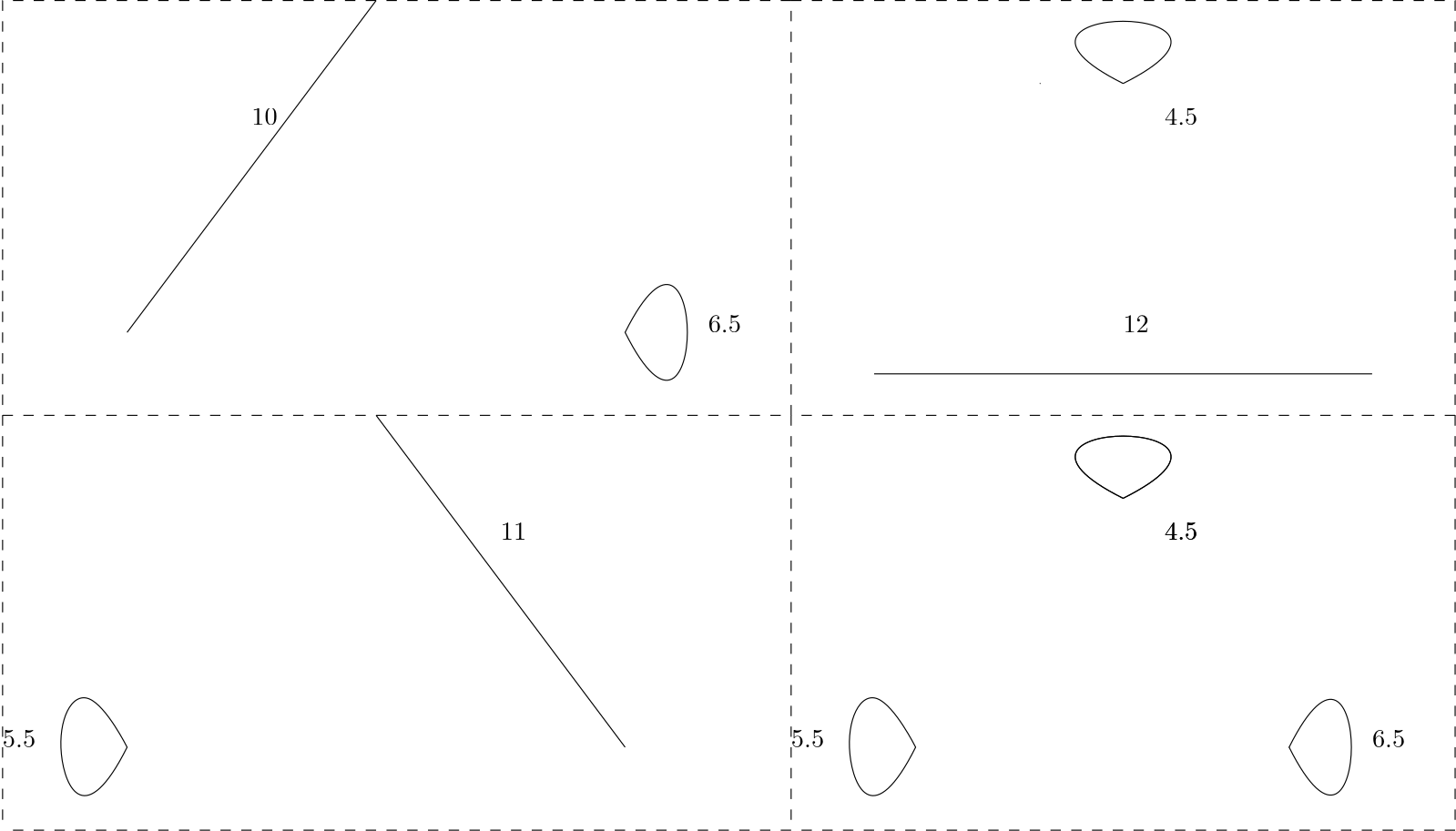}
    \caption{All configurations are tied with loopy weights}
    \label{fig:tiedconfigs}
    \includegraphics[width=0.3\linewidth]{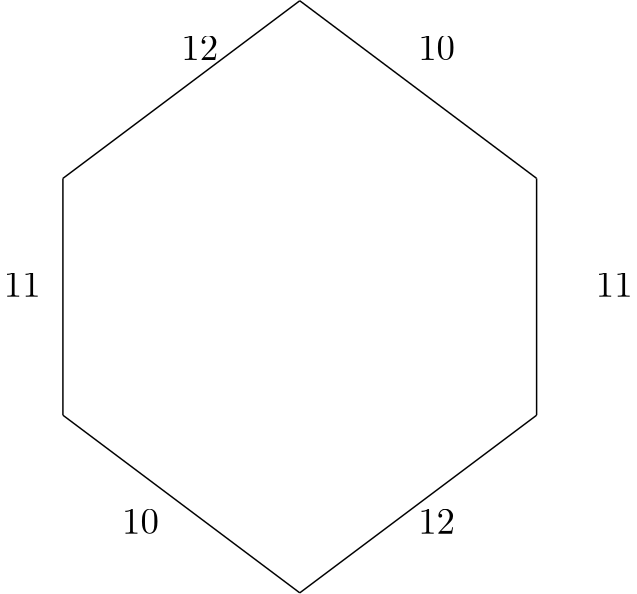}
    \caption{(Bipartite) hexagon sharing the same weighted universal cover as the triangle}
    \label{fig:Hexagon}
\end{figure}
Refer to Figure~\ref{fig:Triangle1} (with zero monomer weights not drawn); the condition $(a)$ from Proposition~\ref{prop:finitegraphintermediate1} would force every vertex to choose one of its neighbours, but one cannot simultaneously satisfy this condition for all three vertices at the same time due to parity constraints. In fact, in the loopy configuration, every monomer-dimer configuration of this triangle is tied at the same total weight of $16.5$, despite there being a unique original monomer-dimer configuration given by the single edge of weight $12$ (see Figure~\ref{fig:tiedconfigs}). The explanation behind this phenomenon resides in the fact that the messages are unable to distinguish between the triangle in Figure~\ref{fig:Triangle1} and the Hexagon in Figure~\ref{fig:Hexagon}, which both share the same weighted universal cover given by an infinite tree with repeated sequential weights of value $10,11,12, \dots$. The messages thus attempt to produce the best monomer-dimer configuration among all the configurations in all graphs represented by the tree. However, the triangle has a best weight of $\frac{12}{3}=4$, while the hexagon has a best weight of $\frac{10+11+12}{6}=5.5>4$ given by either perfect matching of the hexagon. This incidentally explains why we find the condition $Z(u,v)+Z(v,u)=w(u,v)$ tied on every edge of the triangle, despite there being no true ties in its monomer-dimer configuration, as the source of these ties comes from the hexagon instead.
    Another consequence of this result is that among all finite graphs represented by the same weighted universal cover, every bipartite graph has the same maximum weight that is furthermore maximal among all these graphs. A statement that is not explored in this paper but that the authors believe to be true is that the existence in a non-bipartite graph of a neighbour function $n$ satisfying the requirements of Proposition~\ref{prop:finitegraphintermediate1} is tantamount to the maximum weight of the non-bipartite graph being equal to the maximum weight of every bipartite graph sharing the same universal cover as the original graph.

\bigskip

\end{document}